\documentclass[11pt,letterpaper]{amsart}

\ifdefined\XeTeXversion\else
  \usepackage[T1]{fontenc}
  \usepackage[utf8]{inputenc}
  \usepackage{lmodern}
\fi
\usepackage{amsmath,amsthm,amssymb,mathtools,graphicx,microtype}
\ifdefined\pdftexversion
  \AtBeginDocument{{\footnotesize\fontencoding{OT1}\selectfont}}
\fi
\usepackage[
  hidelinks,
  bookmarksopen,
  bookmarksopenlevel=1,
  bookmarksnumbered
]{hyperref}
\hypersetup{
  pdftitle={Smooth approximations of the Yang--Mills flow in higher dimensions},
  pdfauthor={Chak Hoi Chan, Yu Fu and Min-Chun Hong}
}

\calclayout
\numberwithin{equation}{section}
\newtheorem{theorem}{Theorem}[section]
\newtheorem{prop}[theorem]{Proposition}
\newtheorem{lemma}[theorem]{Lemma}
\newtheorem{corollary}[theorem]{Corollary}

\newcommand{\Needspace}[1]{%
  \par
  \begingroup
    \dimen0=#1\relax
    \addpenalty{-150}%
    \vskip\dimen0
    \penalty9999
    \vskip-\dimen0
    \vskip0pt
  \endgroup
}
\newcommand{\papersection}[2]{%
  \Needspace{10\baselineskip}%
  \section{#2}\label{sec:#1}%
}
\newcommand{\papersubsection}[2]{%
  \Needspace{5\baselineskip}%
  \subsection{#2}\label{sec:#1}%
}

\title[Smooth approximations of the Yang--Mills flow in higher dimensions]{%
  Smooth approximations of the Yang--Mills flow in\\higher dimensions}

\author{Chak Hoi Chan}
\address{Department of Mathematics, The University of Queensland,\newline
  \hspace*{\parindent}Brisbane, QLD 4072, Australia}
\email{c.h.chan@uq.edu.au}

\author{Yu Fu}
\address{School of Data Science and Artificial Intelligence,\newline
  \hspace*{\parindent}Dongbei University of Finance and Economics,
  Dalian 116025, P. R. China}
\email{yufu@dufe.edu.cn}

\author{Min-Chun Hong}
\address{Department of Mathematics, The University of Queensland,\newline
  \hspace*{\parindent}Brisbane, QLD 4072, Australia}
\email{hong@maths.uq.edu.au}


\begin{document}

\begin{abstract}
  Let $M$ be a compact Riemannian manifold without boundary of dimension $n\ge4$.
  For fixed $\varepsilon>0$ and an even integer $p>\frac{n}{2}$, we prove global
  existence of smooth solutions to the approximate Yang--Mills flow. Each solution
  converges smoothly to an approximate Yang--Mills connection as
  $t\rightarrow\infty$. As $\varepsilon\rightarrow0$, the approximate flows
  converge smoothly to the Yang--Mills flow with the same initial connection on
  every compact subinterval of its maximal interval of smooth existence. For every
  $W^{1,2}$ initial connection of finite energy, we construct a global weak
  solution of the Yang--Mills flow on the original vector bundle.
\end{abstract}
\maketitle

\papersection{intro}{Introduction}

Let $(M,g)$ be a compact Riemannian manifold without boundary of dimension $n\ge4$,
and let $E\rightarrow M$ be a vector bundle with compact Lie group $G$ as structure
group. For a connection $D_A$, the Yang--Mills functional is defined by
\[
  \mathrm{YM}(A) = \frac12\int_M|F_A|^2\,dV_g,
\]
where $F_A$ is the curvature of $D_A$. A connection $D_A$ is called Yang--Mills if
it satisfies the Yang--Mills equation
\[
  D_A^*F_A = 0.
\]

The Yang--Mills flow suggested by Atiyah and Bott~\cite{AB} has played an important
role in Yang--Mills theory. The Yang--Mills flow in $E$ over $M$ is defined by
\begin{equation}\label{eq:ym-flow}
  \frac{\partial A}{\partial t} = -D_A^*F_A
\end{equation}
with initial condition $A(0)=A_0$, where $D_{A_0}$ is a given connection on $E$.

For holomorphic vector bundles over compact Kähler manifolds,
Donaldson~\cite{Donaldson,Donaldson87} proved global existence of the Yang--Mills
flow starting from a Chern connection. See also Simpson~\cite{Simpson}. Moreover,
Donaldson applied the Yang--Mills flow to relate the existence of a
Hermitian--Einstein connection to the stability of the holomorphic vector bundle. A
holomorphic vector bundle over a compact Kähler manifold admits an irreducible
Hermitian--Einstein connection compatible with its holomorphic structure if and
only if the bundle is stable with respect to the Kähler class. This connection is
unique up to unitary gauge~\cite{Donaldson,Donaldson87,UY}. On four-dimensional
Riemannian manifolds, Struwe~\cite{Struwe} proved existence of a weak solution of
the Yang--Mills flow in $E$. His construction allowed for singularities at finite
time and for a change of vector bundle after a singular time.
Waldron~\cite{Waldron} subsequently ruled out finite-time singularities for smooth
initial data in dimension four. In higher dimensions, the Yang--Mills flow may
develop singularities in finite time, as shown by Naito~\cite{N}. A difficulty is
to continue the flow past a singular time as a weak solution on the original bundle
$E$. For the asymptotic behavior of the Yang--Mills flow, see Hong and
Tian~\cite{HT}.

Similarly to the conformal invariance of the Dirichlet energy of maps in dimension
two, the Yang--Mills functional in dimension four is conformally invariant. There
are therefore many similarities between harmonic maps and Yang--Mills connections.
A fundamental problem on harmonic maps is to establish existence of a smooth
harmonic map representative in a homotopy class of maps from $M$ to $N$. In their
pioneering work~\cite{ES}, Eells and Sampson solved this problem when the sectional
curvature of the compact target manifold $N$ is non-positive by introducing the
heat flow of harmonic maps. To establish existence of minimizing harmonic maps from
a closed surface $\Sigma$, Sacks and Uhlenbeck~\cite{SU} introduced the
$\alpha$-functional, which is now called the Sacks--Uhlenbeck functional, defined
by
\[
  E_\alpha(u) = \int_\Sigma(1+|\nabla u|^2)^\alpha\,dV_\Sigma
\]
for a parameter $\alpha>1$. They proved that, as $\alpha\rightarrow1$, a
subsequence of minimizers $u_\alpha$ of $E_\alpha$ with bounded energy converges
smoothly to a harmonic map $u_\infty$ away from at most finitely many points.
Moreover, a blow-up phenomenon occurs around the singularities, giving rise to
harmonic two-spheres. Later, Hong and Yin~\cite{HY} investigated an $\alpha$-flow
for the Sacks--Uhlenbeck functional on Riemannian surfaces and used it to prove
existence of a weak solution to the harmonic map flow. In higher dimensions,
Uhlenbeck~\cite{UMorse} introduced a perturbation of the Dirichlet energy functional of maps $u:M\rightarrow N$ of the
form
\begin{equation}\label{eq:harmonic}
  E_\varepsilon(u)
    = \int_M\left(\frac12|\nabla u|^2+ \frac{\varepsilon}{2n}|\nabla u|^{2n}\right)dV_g
\end{equation}
for a parameter $\varepsilon>0$. Uhlenbeck~\cite{UMorse} used this method to
reprove the Eells--Sampson theorem~\cite{ES} when the sectional curvature of the
target manifold $N$ is non-positive. A similar approximation to~\eqref{eq:harmonic}
was re-employed by Giaquinta, Hong and Yin~\cite{GHY} to prove existence and
partial regularity of a minimizer of the relaxed functional for the Dirichlet
energy when the target manifold $N$ is homogeneous.

Motivated by the Sacks--Uhlenbeck $\alpha$-functional, Hong, Tian and
Yin~\cite{HTY} introduced the Yang--Mills $\alpha$-functional in four dimensions
\[
  \mathrm{YM}_\alpha(A) = \int_M (1+|F_A|^2)^\alpha\,dV_g
\]
for a parameter $\alpha>1$. Furthermore, Hong, Tian and Yin~\cite{HTY} introduced
the Yang--Mills $\alpha$-flow
\[
  \frac{\partial A}{\partial t} = -D_A^*F_A+ (\alpha-1)\frac{*(d|F_A|^2\wedge *F_A)}{1+|F_A|^2}
\]
with initial condition $A(0)=A_0$. It was proved in~\cite[Theorem 1.2]{HTY} that,
as $\alpha\rightarrow1$, a subsequence converges smoothly in local gauges away from
a closed singular set to a solution of the Yang--Mills flow on the limiting bundle.
As an application of the $\alpha$-flow, the minimizing result of
Sedlacek~\cite{Sedlacek} was improved. For the energy identity for Yang--Mills
$\alpha$-connections, see~\cite{HS}.

In this paper, we consider a smooth approximation of the Yang--Mills flow.
Throughout the paper we assume that
\[
  n \ge 4,\qquad p > \frac{n}{2},\qquad p\text{ an even integer}.
\]
Following Uhlenbeck's method for harmonic maps~\cite{UMorse}, we perturb the
Yang--Mills functional by setting
\begin{equation}\label{eq:energy}
  \mathrm{YM}_\varepsilon(A)
    = \int_M\left(\frac12|F_A|^2+\frac{\varepsilon}{p}|F_A|^p\right)dV_g,
\end{equation}
where $\varepsilon>0$. A connection $D_A$ is called an approximate Yang--Mills
connection if it is a critical point of the Yang--Mills approximation
functional~\eqref{eq:energy}, that is, if
\begin{equation}\label{eq:stationary}
  D_A^*\!\left[(1+\varepsilon|F_A|^{p-2})F_A\right] = 0.
\end{equation}

For a parameter $\varepsilon>0$, we introduce an approximation of the Yang--Mills
flow by
\begin{equation}\label{eq:app}
  \frac{\partial A}{\partial t} = -D_A^*\!\left[(1+\varepsilon|F_A|^{p-2})F_A\right]
\end{equation}
with initial condition $A(0)=A_0$, where $D_{A_0}$ is a given connection in $E$
over $M$.

Let $P$ be the principal $G$-bundle associated with $E$ and write
$\mathfrak g_P=\operatorname{ad}P$. We fix a faithful unitary representation of $G$
and a positive definite $\operatorname{Ad}(G)$-invariant inner product on
$\mathfrak g$. We denote by $D_A$ the covariant exterior derivative, by $D_A^*$ its
formal adjoint, and by $\nabla_A$ the covariant derivative induced by $A$ and the
Levi--Civita connection. All the flows considered below are in temporal gauge
unless otherwise stated.

We first prove the global existence of a smooth solution to the approximate
Yang--Mills flow.

\Needspace{5\baselineskip}
\begin{theorem}\label{thm:global}
  Let $E$ be a vector bundle over $M$ with a compact structure group $G$. For each
  $\varepsilon>0$, there is a unique global smooth solution $A_\varepsilon$ of the
  approximate Yang--Mills flow~\eqref{eq:app} on $M\times[0,\infty)$ in temporal
  gauge with prescribed smooth initial value $A_0$.
\end{theorem}

For the proof of Theorem~\ref{thm:global}, local existence follows from Donaldson's
method using the DeTurck trick~\cite{DK}. Let $T_{\max}$ be the maximal time of
smooth existence. To prove global existence, we compute a variant of the Bochner
formula for the curvature $F_A$. Using Moser's iteration, we obtain an a priori
bound for $|F_A|$. To prove Hölder continuity of the curvature in a local gauge, we
apply our gauge-fixing argument in ~\cite{CCH} and \cite{CH} on a small coordinate ball
$U$. We obtain a gauge transformation $S$ such that $a=S^*A$ and
$s=S^{-1}\frac{\partial S}{\partial t}$ satisfy the equivalent flow
\[
  \frac{\partial a}{\partial t} = -D_a^*\!\left[(1+\varepsilon|F_a|^{p-2})F_a\right]+D_a s
    \qquad\text{in } U\times[0,T_{\max}),
\]
with the Coulomb gauge conditions
\[
  d_g^*a = 0\quad\text{in }U,\qquad a\cdot\nu = 0\quad\text{on }\partial U.
\]
Here $\nu$ is the outward unit normal to $\partial U$. We normalize $s$ by
\[
  \int_U s(x,t)\,dV_g(x) = 0 \qquad\text{for all }t\in[0,T_{\max}).
\]
Motivated by the work of DiBenedetto and Friedman~\cite{DF} on nonlinear parabolic
systems, we prove a reverse Hölder inequality for $\nabla F_a$ in this gauge.
Combining the resulting higher integrability with the Bochner inequality, we find a
radius at which the mean oscillation of $F_a$ is small. The decay of this
oscillation gives the Hölder estimate needed to continue the flow.

The following theorem describes the long-time behavior of the approximate
Yang--Mills flow.

\Needspace{5\baselineskip}
\begin{theorem}\label{thm:long}
  Let $A(t)$ be a global smooth solution to the approximate Yang--Mills
  flow~\eqref{eq:app}. Then, as $t\rightarrow\infty$, $A(t)$ converges smoothly in
  the original temporal gauge to a connection $A_\infty$
  satisfying~\eqref{eq:stationary}. Moreover, $\mathrm{YM}_\varepsilon(A(t))$
  decreases to $\mathrm{YM}_\varepsilon(A_\infty)$ and
  \[
    \int_0^\infty\left\|\frac{\partial A}{\partial t}(t)\right\|_{L^2(M)}\,dt < \infty.
  \]
\end{theorem}
More precisely, the convergence in Theorem~\ref{thm:long} has the following rates.
There exists $\theta\in(0,1/2]$ such that, if $\theta<1/2$, then for all large $t$
and each $k\ge0$,
\begin{equation}\label{eq:rates}
  \begin{aligned}
    \mathrm{YM}_\varepsilon(A(t))-\mathrm{YM}_\varepsilon(A_\infty)
    & \le C(1+t)^{-1/(1-2\theta)}, \\
    \|A(t)-A_\infty\|_{C^k(A_*)}
    & \le C_k(1+t)^{-\theta/(1-2\theta)}.
  \end{aligned}
\end{equation}
Here $A_*$ is a fixed smooth reference connection. The norm in $C^k(A_*)$ is
defined using the spatial covariant derivatives of orders zero through $k$ induced
by $A_*$ and $g$. If $\theta=1/2$, both quantities decay exponentially.

We next study the limit as $\varepsilon\rightarrow0$. We first compare the two
flows on compact subintervals of the maximal interval of smooth existence of the
Yang--Mills flow.

\Needspace{5\baselineskip}
\begin{theorem}\label{thm:comparison}
  Let $A(t)$ be the smooth solution of the Yang--Mills flow~\eqref{eq:ym-flow} with
  smooth initial connection $A_0$, and let $T_*$ be its maximal time of smooth
  existence. For each $0<T<T_*$ and each
  integer $r\ge0$, there exist $\varepsilon_{r,T}>0$ and $C_{r,T}<\infty$ such that
  the smooth solution $A_\varepsilon$ of~\eqref{eq:app} with the same initial
  connection exists on $M\times[0,T]$ for all sufficiently small $\varepsilon>0$
  and satisfies
  {\postdisplaypenalty=10000
    \begin{equation}\label{eq:comparison}
      \|A_\varepsilon-A\|_{C^r(M\times[0,T])} \le C_{r,T}\varepsilon
        \qquad (0 < \varepsilon < \varepsilon_{r,T}).
    \end{equation}
    Thus, in the common temporal gauge, $A_\varepsilon$ converges to $A$ in
    $C^\infty_{\mathrm{loc}}(M\times[0,T_*))$ as $\varepsilon\rightarrow0$.
  }
\end{theorem}

\medskip

In higher dimensions, a central question is whether the Yang--Mills flow admits a
global weak solution on the original bundle for every $W^{1,2}$ initial connection
of finite energy. We answer this question in Theorem~\ref{thm:weak}.

By a weak solution, we mean a family of connections $A(t)$ in temporal gauge with
the following properties. For every finite $T>0$, we have
\[
  \begin{aligned}
    A-A_0 & \in W^{1,2}(0,T;L^2(M)),
             \quad \frac{\partial A}{\partial t}\in L^2(0,\infty;L^2(M)), \\
    F_A   & \in L^\infty(0,\infty;L^2(M)) \cap C_{\mathrm w}([0,\infty);L^2(M)),
  \end{aligned}
\]
where $C_{\mathrm w}$ denotes weak continuity in time. At each $t\ge0$, the weakly
continuous representative of $F_A$ agrees with the distributional curvature
$F_{A(t)}$. For every smooth adjoint-valued spatial one-form $\varphi$ compactly
supported in $M\times(0,\infty)$, we have
\begin{equation}\label{eq:weak-form}
  \int_0^\infty\!\!\int_M \left( \left\langle\frac{\partial A}{\partial t},\varphi\right\rangle
    +\langle F_A,D_A\varphi\rangle \right)\,dV_g\,dt = 0.
\end{equation}
The connection and its curvature attain their initial values strongly in $L^2(M)$,
and
\begin{equation}\label{eq:weak-energy}
  \mathrm{YM}(A(t)) +\int_0^t\left\|\frac{\partial A}{\partial s}(s)\right\|_{L^2(M)}^2\,ds
    \le \mathrm{YM}(A_0),\qquad t \ge 0.
\end{equation}
The spatial Bianchi identity $D_AF_A=0$ also holds in the sense of distributions.

With the same reference connection $A_*$, a $W^{1,2}$ connection $A_0$ is of the
form $A_0=A_*+a_0$ with $a_0\in W^{1,2}(M;T^*M\otimes\mathfrak g_P)$. For a
connection $A=A_*+a$ with $a\in L^2(M)$, its curvature is defined in the sense of
distributions by
\[
  F_A = F_{A_*}+D_{A_*}a+a\wedge a.
\]
Here $(a\wedge a)_{ij}=[a_i,a_j]$, so the quadratic term belongs to $L^1(M)$. We
say that $A$ has finite energy if $F_A\in L^2(M)$. When $n=4$, the Sobolev
embedding $W^{1,2}\hookrightarrow L^4$ gives finite energy for every $W^{1,2}$
connection. When $n>4$, we assume finite energy separately.

\Needspace{5\baselineskip}
\begin{theorem}\label{thm:weak}
  Let $A_0 \in W^{1,2}(M)$ be a connection with $F_{A_0}\in L^2(M)$. Then there exists a
  global weak solution of the Yang-Mills flow on the original bundle with initial
  value $A_0$.
\end{theorem}

To prove Theorem~\ref{thm:weak}, we first use truncation and smoothing to
approximate $A_0$ by smooth connections $A_{0,j}$ such that
\[
  A_{0,j}-A_0 \rightarrow 0\quad\text{in }W^{1,2}(M),\qquad F_{A_{0,j}} \rightarrow F_{A_0}
    \quad\text{in }L^2(M).
\]
We choose $\varepsilon_j\rightarrow0$ so that
$\varepsilon_j\|F_{A_{0,j}}\|_{L^p(M)}^p\rightarrow0$. Let $A_j$ be the
corresponding solutions given by Theorem~\ref{thm:global}. The energy identity and
Lemma~\ref{lem:moments} give a subsequence along which $A_j$ and $F_{A_j}$ converge
weakly to $A$ and $F$, respectively. The main difficulty is to show that $F=F_A$.
On a coordinate ball $D$, we use parallel transport along line segments to put
$A_j$ in radial gauge centered at $y\in D$. In this gauge the connection form $B_j$
and its curvature $\widetilde F_j$ satisfy
\[
  (B_j)_i(t,x,y) = \int_0^1 s\sum_{k = 1}^n(x^k-y^k) (\widetilde F_j)_{ki}(t,y+s(x-y),y)\,ds.
\]
The key point is to integrate over both $x$ and $y$. The compactness of the
parallel transports and Lemma~\ref{lem:segments} then give a further subsequence
along which $B_j$ converges strongly in $L^2((0,T)\times D\times D)$ for every
$T>0$. We can thus pass to the limit in $B_j\wedge B_j$. The same estimates show
that the perturbation term tends to zero. Returning to the original temporal gauge,
we obtain $F=F_A$, the weak equation~\eqref{eq:weak-form} and the Bianchi identity.
Finally, weak lower semicontinuity gives the energy
inequality~\eqref{eq:weak-energy}.

The paper is organized as follows. In Section~\ref{sec:local}, we prove local
existence and uniqueness for the approximate Yang--Mills flow and use Moser's
iteration to bound the curvature. In Section~\ref{sec:global}, we use this
curvature bound to obtain Hölder estimates for $F_a$ in local Coulomb gauges and to
extend the flow for all time. In Section~\ref{sec:long}, for fixed $\varepsilon>0$,
we establish smooth convergence to an approximate Yang--Mills connection as
$t\rightarrow\infty$ and give the rates of convergence. In
Section~\ref{sec:comparison}, we show that $A_\varepsilon$ converges to the
Yang--Mills flow with the same initial connection at the rate $O(\varepsilon)$ on
each compact interval of smooth existence. In Section~\ref{sec:compact}, we let
$\varepsilon\rightarrow0$ to construct global weak solutions with finite-energy
$W^{1,2}$ initial data.

\papersection{local}{Local existence and curvature estimates}

\papersubsection{local-1}{Local existence of the approximate Yang--Mills flow}
Let $A_0$ be a smooth connection on $E$. Write $\bar A(t)=A_0+a(t)$ and
$\bar D(t)=D_{\bar A(t)}=D_{A_0}+a(t)$. Then
\[
  F_{\bar A(t)} = F_{A_0}+D_{A_0}a(t)+a(t)\wedge a(t).
\]
Following~\cite{Struwe}, we consider the equivalent flow
\begin{equation}\label{eq:deturck}
  \frac{\partial\bar D}{\partial t}
    = -\bar D^*\!\left[(1+\varepsilon|F_{\bar A}|^{p-2})F_{\bar A}\right]
    -\bar D\!\left[(1+\varepsilon|F_{\bar A}|^{p-2})\bar D^*a\right]
\end{equation}
with $a(0)=0$.

By the theory of parabolic equations~\cite{Amann}, there is a unique smooth
solution of~\eqref{eq:deturck} with smooth initial connection $A_0$ on
$M\times[0,t_1]$ for some $t_1>0$. On the other hand, by the theory of ordinary
differential equations there is a unique solution to the following initial value
problem
\begin{equation}\label{eq:gauge-ode-local}
  \frac{\partial S}{\partial t} = -S\circ\bigl((1+\varepsilon|F_{\bar A}|^{p-2})\bar D^*a\bigr)
    \quad\text{in }M\times[0,t_1],
\end{equation}
with initial value $S(0)=\operatorname{Id}$. Set $D_A=S\circ\bar D\circ S^{-1}$.
Using~\eqref{eq:deturck}, \eqref{eq:gauge-ode-local} and gauge covariance, we get
\[
  \begin{aligned}
    \frac{\partial D_A}{\partial t}
    & = S\frac{\partial\bar D}{\partial t}S^{-1}
       -D_A\!\left(\frac{\partial S}{\partial t}S^{-1}\right) \\
    & = -S\bar D^*\!\left[(1+\varepsilon|F_{\bar A}|^{p-2})F_{\bar A}\right]S^{-1}
       -S\bar D\!\left[(1+\varepsilon|F_{\bar A}|^{p-2})\bar D^*a\right]S^{-1} \\
    & \quad+D_A\!\left(S\bigl((1+\varepsilon|F_{\bar A}|^{p-2})\bar D^*a\bigr)S^{-1}\right) \\
    & = -D_A^*\!\left[(1+\varepsilon|F_A|^{p-2})F_A\right].
  \end{aligned}
\]
This shows that $D_A=(S^{-1})^*\bar D$ satisfies the approximate Yang--Mills flow
with $A(0)=A_0$ on $M\times[0,t_1]$ for some $t_1>0$.

Next, we remark that the smooth solution of the approximate Yang--Mills flow is
unique. In fact, let $A(t)$ be a smooth solution of the approximate Yang--Mills
flow with $A(0)=A_0$. Consider the following second-order parabolic system
\[
  \frac{\partial S}{\partial t} = -S\circ\bigl((1+\varepsilon|F_A|^{p-2})\bar D^*a\bigr)
\]
with $S(0)=\operatorname{Id}$, where $\bar A=S^*A$, $\bar D=D_{\bar A}$ and
$a=\bar A-A_0$. Since the linearized system at $t=0$ is uniformly parabolic, the
theory of parabolic equations gives a unique local smooth solution. Then $\bar D$
satisfies the equivalent approximate Yang--Mills flow~\eqref{eq:deturck}. By the
uniqueness of solutions to~\eqref{eq:deturck} and~\eqref{eq:gauge-ode-local}, the
smooth solution of the approximate Yang--Mills flow with initial value $A_0$ is
unique.

We denote the maximal time of smooth existence by $T_{\max}$.

\papersubsection{basic-energy}{Preliminary estimates}
We first prove the standard energy identity.

\Needspace{5\baselineskip}
\begin{lemma}\label{lem:energy}
  Let $A(t)$ be a smooth solution to the approximate Yang--Mills flow in
  $M\times[0,T)$ with initial value $A(0)=A_0$. Then for each $0<t<T$, we have
  \begin{equation}\label{eq:dissipation}
    \begin{aligned}
      & \int_M\left(\frac12|F_{A(t)}|^2+\frac{\varepsilon}{p}|F_{A(t)}|^p\right)dV_g
         +\int_0^t\!\!\int_M\left|\frac{\partial A}{\partial s}\right|^2dV_g\,ds \\
      & \qquad = \int_M\left(\frac12|F_{A_0}|^2+\frac{\varepsilon}{p}|F_{A_0}|^p\right)dV_g.
    \end{aligned}
  \end{equation}
\end{lemma}

\begin{proof}
  Note that
  $\frac{\partial F_A}{\partial t}=D_A\left(\frac{\partial A}{\partial t}\right)$.
  Multiplying~\eqref{eq:app} by $\frac{\partial A}{\partial t}$ and integrating by
  parts, we have
  {\postdisplaypenalty=10000
    \[
      \begin{aligned}
        \frac d{dt}\int_M\left(\frac12|F_A|^2+\frac{\varepsilon}{p}|F_A|^p\right)dV_g
        & = \int_M\left\langle(1+\varepsilon|F_A|^{p-2})F_A,
           \frac{\partial F_A}{\partial t}\right\rangle dV_g \\
        & = \int_M\left\langle D_A^*\bigl((1+\varepsilon|F_A|^{p-2})F_A\bigr),
           \frac{\partial A}{\partial t}\right\rangle dV_g \\
        & = -\int_M\left|\frac{\partial A}{\partial t}\right|^2dV_g.
      \end{aligned}
    \]
  }
  Then~\eqref{eq:dissipation} follows by integrating over $[0,t]$.
\end{proof}

It follows from Lemma~\ref{lem:energy} and Hölder's inequality that
\[
  \begin{aligned}
    \int_{B_R(x)}|F_{A(t)}|^{n/2}\,dV_g
    & \le \left(\int_{B_R(x)}|F_{A(t)}|^p\,dV_g\right)^{n/(2p)}
       \operatorname{Vol}_g(B_R(x))^{1-n/(2p)} \\
    & \le CR^{n(1-n/(2p))}
       \left(\frac{p\,\mathrm{YM}_\varepsilon(A_0)}{\varepsilon}\right)^{n/(2p)}.
  \end{aligned}
\]

For each $x_0\in M$, let $\{e_i\}_{i=1}^n$ be a normal orthonormal frame at $x_0$
and let $\{\omega_i\}_{i=1}^n$ be the dual coframe. Write $F_{ij}=F_A(e_i,e_j)$. We
compute the following Bochner formula.

\Needspace{5\baselineskip}
\begin{lemma}[Bochner formula]\label{lem:bochner}
  Let $A(t)$ be a smooth solution of the approximate Yang--Mills
  flow~\eqref{eq:app} with curvature $F_A$. Then we have
  \begin{equation}\label{eq:bochner-ineq}
    \begin{aligned}
      & \frac{\partial |F_A|^2}{\partial t}-\operatorname{div}_g(B\nabla |F_A|^2)
         +2(1+\varepsilon|F_A|^{p-2})|\nabla_A F_A|^2
         +\frac{\varepsilon(p-2)}2 |F_A|^{p-4}\bigl|\nabla |F_A|^2\bigr|^2 \\
      & \qquad \le C(1+\varepsilon|F_A|^{p-2})|F_A|^2(|\mathrm{Rm}|+|F_A|)
    \end{aligned}
  \end{equation}
  for a constant $C>0$, where $\mathrm{Rm}$ denotes the Riemann curvature of $g$
  and the matrix $B$ is defined by
  \[
    B_{ki} = (1+\varepsilon|F_A|^{p-2})\delta_{ki}
      +\varepsilon(p-2)|F_A|^{p-4}\sum_j\langle F_{ij},F_{kj}\rangle.
  \]
\end{lemma}

\begin{proof}
  In this frame, we write
  \[
    F_A = \frac12\sum_{i,j = 1}^n F_{ij}\,\omega_i\wedge\omega_j,
  \]
  where at the center of the normal frame
  $F_{ij}=\frac{\partial A_j}{\partial x^i}-\frac{\partial A_i}{\partial x^j}+[A_i,A_j]$.
  The Bianchi identity $D_AF_A=0$ implies that
  \begin{equation}\label{eq:bianchi-components}
    \nabla_{A,k}F_{ij} = \nabla_{A,i}F_{kj}-\nabla_{A,j}F_{ki}.
  \end{equation}
  In an orthonormal frame, we have $|F_A|^2=\frac12\sum_{i,j}|F_{ij}|^2$.
  Using~\eqref{eq:bianchi-components}, we get
  \begin{equation}\label{eq:trace-bianchi}
    \begin{aligned}
      \nabla_k|F_A|^2
      & = \sum_{i,j}\langle\nabla_{A,k}F_{ij},F_{ij}\rangle \\
      & = \sum_{i,j}\langle\nabla_{A,i}F_{kj},F_{ij}\rangle
         -\sum_{i,j}\langle\nabla_{A,j}F_{ki},F_{ij}\rangle \\
      & = \sum_{i,j}\langle\nabla_{A,i}F_{kj},F_{ij}\rangle
         -\sum_{i,j}\langle\nabla_{A,i}F_{kj},F_{ji}\rangle
         = 2\sum_{i,j}\langle\nabla_{A,i}F_{kj},F_{ij}\rangle.
    \end{aligned}
  \end{equation}
  Similarly, we have
  \begin{equation}\label{eq:bianchi-gradient}
    2|\nabla_A F_A|^2 = \sum_{i,j,k}|\nabla_{A,k}F_{ij}|^2
      = 2\sum_{i,j,k}\langle\nabla_{A,i}F_{kj},\nabla_{A,k}F_{ij}\rangle.
  \end{equation}
  From the approximate flow equation~\eqref{eq:app}, we have
  \begin{equation}\label{eq:flow-components}
    \left(\frac{\partial A}{\partial t}\right)_j
      = \sum_{k = 1}^n\nabla_{A,k}\bigl((1+\varepsilon|F_A|^{p-2})F_{kj}\bigr).
  \end{equation}
  Using~\eqref{eq:flow-components} and the Ricci identity, we have
  \begin{equation}\label{eq:ricci}
    \begin{aligned}
      \frac{\partial}{\partial t}|F_A|^2
      & = 2\left\langle D_A\!\left(\frac{\partial A}{\partial t}\right),F_A\right\rangle
         = 2\sum_{i,j}\left\langle\nabla_{A,i}\left(\frac{\partial A}{\partial t}\right)_j,
         F_{ij}\right\rangle \\
      & = 2\sum_{i,j,k}\left\langle\nabla_{A,i}\nabla_{A,k}
         \bigl[(1+\varepsilon|F_A|^{p-2})F_{kj}\bigr],F_{ij}\right\rangle \\
      & = 2\sum_{i,j,k}\left\langle\nabla_{A,k}\nabla_{A,i}
         \bigl[(1+\varepsilon|F_A|^{p-2})F_{kj}\bigr],F_{ij}\right\rangle \\
      & \quad+(1+\varepsilon|F_A|^{p-2})\bigl(F_A\# F_A\# F_A+\mathrm{Rm}\# F_A\# F_A\bigr) \\
      & = 2\sum_{i,j,k}\nabla_k\left\langle\nabla_{A,i}
         \bigl[(1+\varepsilon|F_A|^{p-2})F_{kj}\bigr],F_{ij}\right\rangle \\
      & \quad-2\sum_{i,j,k}\left\langle\nabla_{A,i}
         \bigl[(1+\varepsilon|F_A|^{p-2})F_{kj}\bigr],\nabla_{A,k}F_{ij}\right\rangle \\
      & \quad+(1+\varepsilon|F_A|^{p-2})\bigl(F_A\# F_A\# F_A+\mathrm{Rm}\# F_A\# F_A\bigr),
    \end{aligned}
  \end{equation}
  where $\#$ denotes multilinear maps.

  Using~\eqref{eq:trace-bianchi} and~\eqref{eq:bianchi-gradient}, we obtain
  \begin{equation}\label{eq:gradient-pairing}
    \begin{aligned}
      & 2\sum_{i,j,k}\left\langle\nabla_{A,i}
         \bigl[(1+\varepsilon|F_A|^{p-2})F_{kj}\bigr], \nabla_{A,k}F_{ij}\right\rangle \\
      & = 2(1+\varepsilon|F_A|^{p-2}) \sum_{i,j,k}\langle\nabla_{A,i}F_{kj},
         \nabla_{A,k}F_{ij}\rangle \\
      & \quad+\varepsilon(p-2)|F_A|^{p-4}\sum_{i,j,k}\nabla_i|F_A|^2 \langle F_{kj},
         \nabla_{A,k}F_{ij}\rangle \\
      & = 2(1+\varepsilon|F_A|^{p-2})|\nabla_AF_A|^2
         +\frac{\varepsilon(p-2)}2 |F_A|^{p-4}\bigl|\nabla |F_A|^2\bigr|^2
    \end{aligned}
  \end{equation}
  and
  \begin{equation}\label{eq:scalar-flux}
    \begin{aligned}
      & 2\sum_{i,j}\left\langle\nabla_{A,i}\bigl[(1+\varepsilon|F_A|^{p-2})F_{kj}\bigr],
         F_{ij}\right\rangle \\
      & = 2(1+\varepsilon|F_A|^{p-2})\sum_{i,j}\langle\nabla_{A,i}F_{kj},F_{ij}\rangle
         +\varepsilon(p-2)|F_A|^{p-4}\sum_{i,j}\nabla_i|F_A|^2\langle F_{kj},F_{ij}\rangle \\
      & = (1+\varepsilon|F_A|^{p-2})\nabla_k|F_A|^2
         + \varepsilon(p-2)|F_A|^{p-4}\sum_{i,j}\langle F_{ij},F_{kj}\rangle\nabla_i|F_A|^2 \\
      & = \sum_i B_{ki}\nabla_i|F_A|^2,
    \end{aligned}
  \end{equation}
  where $B_{ki}$ are the matrix coefficients.
  Substituting~\eqref{eq:gradient-pairing} and~\eqref{eq:scalar-flux}
  into~\eqref{eq:ricci}, we obtain
  {\postdisplaypenalty=10000
    \begin{equation}\label{eq:bochner}
      \begin{aligned}
        & \frac{\partial |F_A|^2}{\partial t}-\operatorname{div}_g(B\nabla|F_A|^2)
           +2(1+\varepsilon|F_A|^{p-2})|\nabla_A F_A|^2
           +\frac{\varepsilon(p-2)}2|F_A|^{p-4}\bigl|\nabla|F_A|^2\bigr|^2 \\
        & \qquad = (1+\varepsilon|F_A|^{p-2})(F_A\# F_A\# F_A+\mathrm{Rm}\# F_A\# F_A).
      \end{aligned}
    \end{equation}
  }
  This yields the desired inequality.
\end{proof}

Modifying Moser's iteration technique in~\cite{CCH} (see also~\cite{FR}), we can
bound the curvature~$F_A$.

\Needspace{5\baselineskip}
\begin{lemma}\label{lem:curvature}
  Let $A$ be a smooth solution to the approximate Yang--Mills flow~\eqref{eq:app}.
  Then there exists a positive constant $K_\varepsilon$, depending on $(M,g)$, the
  structure group and its inner product, $p$, $\varepsilon$ and $A_0$, such that
  \[
    \sup_{M\times[0,T_{\max})}|F_A| \le K_\varepsilon.
  \]
\end{lemma}

\begin{proof}
  We set $f(x,t)=(1+|F_A(x,t)|^2)^{1/2}\ge1$. Using Lemma~\ref{lem:energy}, we have
  \begin{equation}\label{eq:vp}
    \sup_{0 \le t < T_{\max}}\int_M f^p\,dV_g
      \le 2^{p/2-1}\left(|M|+\frac{p\,\mathrm{YM}_\varepsilon(A_0)}{\varepsilon}\right).
  \end{equation}
  From Lemma~\ref{lem:bochner}, we get
  \begin{equation}\label{eq:moser-start}
    \begin{aligned}
      & \frac{\partial |F_A|^2}{\partial t}-\operatorname{div}_g(B\nabla|F_A|^2)
         +2(1+\varepsilon|F_A|^{p-2})|\nabla_A F_A|^2
         +\frac{\varepsilon(p-2)}2|F_A|^{p-4}\bigl|\nabla|F_A|^2\bigr|^2 \\
      & \qquad \le C(1+\varepsilon|F_A|^{p-2})|F_A|^2(|\mathrm{Rm}|+|F_A|) \le Cf^{p+1}.
    \end{aligned}
  \end{equation}
  Fix $0<R_*<\min\{1,\operatorname{inj}_g(M)\}$, where $\operatorname{inj}_g(M)$ is
  the injectivity radius of $(M,g)$. For $0<\rho<R\le R_*$ and $R^2<t_0<T_{\max}$,
  put $Q_R(x_0,t_0)=B_R(x_0)\times(t_0-R^2,t_0]$. Let $0\le\eta\le1$ be a smooth
  cut-off function satisfying
  \[
    \begin{gathered}
      \eta = 1\quad\text{on }Q_\rho(x_0,t_0),
        \qquad \operatorname{supp}\eta \subset Q_R(x_0,t_0), \\
      |\nabla\eta| \le \frac{C}{R-\rho},
        \qquad \left|\frac{\partial\eta}{\partial t}\right| \le \frac{C}{(R-\rho)^2}.
    \end{gathered}
  \]
 Set $h=1+\varepsilon|F_A|^{p-2}$, we have
  \[
    hI \le B \le (p-1)hI,\qquad c_{\varepsilon,p}f^{p-2} \le h \le C_{\varepsilon,p}f^{p-2}.
  \]
  Let $q\ge2$. Multiplying~\eqref{eq:moser-start} by $\frac q2 f^{q-2}\eta^2$ and
  using integration by parts and Young's inequality, we get
  \begin{equation}\label{eq:moser-cutoff}
    \begin{aligned}
      & \frac d{dt}\int_M\eta^2 f^q\,dV_g
         + \frac{q(q-1)}2\int_M\eta^2(1+\varepsilon|F_A|^{p-2})f^{q-2}|\nabla f|^2\,dV_g \\
      & \qquad \le Cq\int_M\eta^2 f^{q+p-1}\,dV_g
         + C\int_M\left(|\nabla\eta|^2
         +\eta\left|\frac{\partial\eta}{\partial t}\right|\right) f^{q+p-2}\,dV_g.
    \end{aligned}
  \end{equation}
  Note that
  \begin{equation}\label{eq:gradient-of-product}
    \left|\nabla\big(\eta f^{(q+p-2)/2}\big)\right|^2 \le 2 f^{q+p-2}|\nabla\eta|^2
      + \frac{(q+p-2)^2}{2}\eta^2 f^{q+p-4}|\nabla f|^2.
  \end{equation}
  Combining~\eqref{eq:moser-cutoff} and~\eqref{eq:gradient-of-product} and using
  $q(q-1)/(q+p-2)^2\ge2/p^2$, we obtain, for some $c_*>0$ independent of $q$,
  \begin{equation}\label{eq:moser-energy}
    \begin{aligned}
      & \frac d{dt}\int_M\eta^2 f^q\,dV_g+ c_*\int_M|\nabla(\eta f^{(q+p-2)/2})|^2\,dV_g \\
      & \qquad \le Cq\int_M f\big(\eta f^{(q+p-2)/2}\big)^2\,dV_g
         + C\int_M\left(|\nabla\eta|^2
         +\eta\left|\frac{\partial\eta}{\partial t}\right|\right)f^{q+p-2}\,dV_g.
    \end{aligned}
  \end{equation}
  Using Hölder's and Sobolev's inequalities with $\vartheta=n/(2p)<1$, we have
  \begin{equation}\label{eq:moser-interpolation}
    \begin{aligned}
      & \int_M f(\eta f^{(q+p-2)/2})^2\,dV_g \\
      & \le \left(\int_M f^p\,dV_g\right)^{1/p}
         \left(\int_M\eta^{2p/(p-1)}f^{p(q+p-2)/(p-1)}\,dV_g\right)^{(p-1)/p} \\
      & \le C\left[\int_M\left(1+\frac p{2\varepsilon}|F_{A_0}|^2
         +|F_{A_0}|^p\right)dV_g\right]^{1/p} \left(\int_M\eta^2f^{q+p-2}\,
         dV_g\right)^{1-\vartheta} \\
      & \qquad\times \left(\int_M\eta^{2n/(n-2)}f^{n(q+p-2)/(n-2)}\,
         dV_g\right)^{(n-2)\vartheta/n} \\
      & \le C\left[\int_M\left(1+\frac p{2\varepsilon}|F_{A_0}|^2
         +|F_{A_0}|^p\right)dV_g\right]^{1/p} \left(\int_M\eta^2f^{q+p-2}\,
         dV_g\right)^{1-\vartheta} \\
      & \qquad\times \left[\int_M|\nabla(\eta f^{(q+p-2)/2})|^2\,dV_g
         + \int_M\eta^2 f^{q+p-2}\,dV_g\right]^\vartheta.
    \end{aligned}
  \end{equation}
  Here we used~\eqref{eq:vp} and
  $1/(2p/(p-1))=(1-\vartheta)/2+\vartheta(n-2)/(2n)$.

  Applying Young's inequality to~\eqref{eq:moser-interpolation} with
  $\gamma=1/(1-\vartheta)=2p/(2p-n)$, we have
  \begin{equation}\label{eq:moser-absorption}
    \begin{aligned}
      Cq\int_M f(\eta f^{(q+p-2)/2})^2\,dV_g
      & \le \frac{c_*}2\int_M|\nabla(\eta f^{(q+p-2)/2})|^2\,dV_g \\
      & \quad+C(1+q^\gamma)\int_M\eta^2 f^{q+p-2}\,dV_g.
    \end{aligned}
  \end{equation}

  When $p=n$, we have $\vartheta=1/2$ and $\gamma=2$.

  Combining~\eqref{eq:moser-energy} and~\eqref{eq:moser-absorption} and integrating
  over time, we get
  \[
    \begin{aligned}
      & \sup_{t_0-R^2 < t \le t_0}\int_M\eta^2 f^q\,dV_g
         +\int_{t_0-R^2}^{t_0}\!\!\int_M \left(|\nabla(\eta f^{(q+p-2)/2})|^2
         +\eta^2 f^{q+p-2}\right)dV_g\,dt \\
      & \qquad \le C\left(1+q^\gamma+\frac1{(R-\rho)^2}\right) \int_{t_0-R^2}^{t_0}\!\!
         \int_{B_R(x_0)}f^{q+p-2}\,dV_g\,dt.
    \end{aligned}
  \]
  Applying Hölder's and Sobolev's inequalities, we get
  \[
    \begin{aligned}
      & \int_{t_0-R^2}^{t_0}\!\!\int_M \eta^{2+4/n}f^{q+p-2+2q/n}\,dV_g\,dt \\
      & \le C\left(\sup_{t_0-R^2 < t \le t_0}\int_M\eta^2 f^q\,dV_g\right)^{2/n} \\
      & \qquad\times\int_{t_0-R^2}^{t_0}\!\!\int_M \left(|\nabla(\eta f^{(q+p-2)/2})|^2
         +\eta^2 f^{q+p-2}\right)dV_g\,dt \\
      & \le \left[C\left(1+q^\gamma+\frac1{(R-\rho)^2}\right) \int_{t_0-R^2}^{t_0}\!\!
         \int_{B_R(x_0)} f^{q+p-2}\,dV_g\,dt\right]^{1+2/n}.
    \end{aligned}
  \]
  Since $\eta=1$ on $Q_\rho(x_0,t_0)$, we have
  \begin{equation}\label{eq:moser-step}
    \int_{Q_\rho} f^{q+p-2+2q/n}\,dV_g\,dt
      \le \left[C\left(1+q^\gamma+\frac1{(R-\rho)^2}\right) \int_{Q_R} f^{q+p-2}\,
      dV_g\,dt\right]^{1+2/n}.
  \end{equation}
  We can now apply Moser's iteration. We set
  \[
    \begin{gathered}
      \theta = 1+\frac2n,\qquad q_j = 2\theta^j,\qquad p_j = p-2+2\theta^j,\qquad p_0 = p, \\
      p_j+\frac{2q_j}{n} = p_{j+1},\qquad R_j = \frac R2+\frac R{2^{j+1}},
    \end{gathered}
  \]
  and let
  \begin{equation}\label{eq:moser-integral}
    I_j = \int_{t_0-R_j^2}^{t_0}\!\!\int_{B_{R_j}(x_0)}f^{p_j}\,dV_g\,dt.
  \end{equation}
  Combining~\eqref{eq:moser-step} and~\eqref{eq:moser-integral}, we obtain
  \begin{equation}\label{eq:iteration}
    I_{j+1} \le \left[C\left(q_j^\gamma+\frac{4^j}{R^2}+1\right)I_j\right]^\theta.
  \end{equation}
  Since
  \[
    \sum_{j = 0}^\infty\theta^{-j} = \frac{n+2}{2},
      \qquad \sum_{j = 0}^\infty j\theta^{-j} = \frac{n(n+2)}4,
      \qquad p_j\theta^{-j} \rightarrow 2,
  \]
  taking $b=\max\{4,\theta^\gamma\}$ and iterating~\eqref{eq:iteration} yields
  \[
    \begin{aligned}
      & \left[\int_{Q_{\frac{1+2^{-k}}2R}(x_0,t_0)} (1+|F_A|^2)^{(1+2/n)^k+(p-2)/2}\,
         dV_g\,dt\right]^{(1+2/n)^{-k}} \\
      & \le \left(\frac{C}{R^2}\right)^{\sum_{j = 0}^{k-1}\theta^{-j}}
         b^{\sum_{j = 0}^{k-1}j\theta^{-j}} \int_{Q_R(x_0,t_0)}(1+|F_A|^2)^{p/2}\,dV_g\,dt \\
      & \le \frac C{R^{n+2}}\int_{Q_R(x_0,t_0)}(1+|F_A|^2)^{p/2}\,dV_g\,dt.
    \end{aligned}
  \]
  Taking $k\rightarrow\infty$ and using $Q_{R/2}\subset Q_{R_k}$, we obtain
  \begin{equation}\label{eq:local-maximum}
    \sup_{Q_{R/2}(x_0,t_0)}(1+|F_A|^2)
      \le \frac C{R^{n+2}}\int_{t_0-R^2}^{t_0}\!\!\int_{B_R(x_0)} (1+|F_A|^2)^{p/2}\,dV_g\,dt.
  \end{equation}
  Choose $\tau>0$ in the interval of local existence and fix $0<R\le R_*$ with
  $R^2<\tau$. Applying~\eqref{eq:vp} and~\eqref{eq:local-maximum} at each
  $\tau\le t_0<T_{\max}$ and using smoothness on $[0,\tau]$, we have
  \begin{equation}\label{eq:curvature-bound}
    \begin{aligned}
      \sup_{M\times[0,T_{\max})}|F_A|
      & \le K_\varepsilon, \\
      K_\varepsilon
      & = \max\left\{1,\ \sup_{M\times[0,\tau]}|F_A|,
         \ \left[CR^{-n}\left(|M|
         +\frac{p\,\mathrm{YM}_\varepsilon(A_0)}{\varepsilon}\right)\right]^{1/2}\right\}.
    \end{aligned}
  \end{equation}
  We note that the constants may depend on $A_0,p,\varepsilon$ and the fixed
  geometry, and are independent of the upper time of the interval.
\end{proof}

\papersection{global}{Global existence of the approximate Yang--Mills flow}

\papersubsection{gauges}{Application of the parabolic gauge-fixing theorem}
Let $U=B_R(x_*)\subset M$ be a normal coordinate ball with $R<1$. By
Lemma~\ref{lem:curvature}, we have
\[
  \|F_{A(t)}\|_{L^{n/2}(U)} \le CK_\varepsilon R^2.
\]

Choosing $R$ sufficiently small, we apply Uhlenbeck's gauge-fixing
theorem~\cite{Uhlenbeck} at each time. We use the time-dependent Coulomb gauges
constructed in the proof of~\cite[Theorem 1.1]{CCH}, with the mean-zero
normalization of~\cite[Lemma 3.1]{CH}. This construction uses only the smooth
dependence of $A(t)$ on time and the uniform smallness of the curvature in
$L^{n/2}(U)$. Thus, we obtain a smooth gauge transformation $S$ on
$U\times[0,T_{\max})$ such that $a(t)=S(\cdot,t)^*A(t)$ satisfies
\begin{equation}\label{eq:coulomb-local}
  d_g^*a = 0\quad\text{in }U,\qquad a\cdot\nu = 0\quad\text{on }\partial U,
\end{equation}
and
\begin{equation}\label{eq:small-gauge}
  \|a\|_{L^n(U)}+\|\nabla a\|_{L^{n/2}(U)}+R^{-1}\|a\|_{L^{n/2}(U)} \le C\|F_a\|_{L^{n/2}(U)}.
\end{equation}

In this section, we write $F=F_a=S^{-1}F_A S$ in the local gauge. The derivative
$\nabla$ acts by the Levi--Civita connection on tensor indices and by ordinary
differentiation on the Lie algebra components. It follows from~\eqref{eq:app} that
\begin{equation}\label{eq:gauge-system}
  \frac{\partial a}{\partial t} = -D_a^*\left[(1+\varepsilon|F|^{p-2})F\right]+D_a s
\end{equation}
in $U\times[0,T_{\max})$, where $s=S^{-1}\frac{\partial S}{\partial t}$ satisfies
\begin{equation}\label{eq:zero-mean}
  \int_U s(x,t)\,dV_g(x) = 0.
\end{equation}

We justify the smooth choice of $S$. For a $\mathfrak g$-valued one-form $w$,
define $\mathcal P_U w$ by $\int_U\mathcal P_U w\,dV_g=0$ and
\[
  \int_U\langle d(\mathcal P_U w),d\phi\rangle\,dV_g
  =\int_U\langle w,d\phi\rangle\,dV_g
  \qquad\text{for all }\phi\in C^\infty(\overline U;\mathfrak g).
\]
Thus $\mathcal P_U w=0$ is equivalent to~\eqref{eq:coulomb-local} for $w$.
Let $b(t)$ denote the connection form in the fixed Uhlenbeck gauge at $t_0$. On mean-zero
$C^{k,\gamma}$ functions, $k\ge2$, $0<\gamma<1$, the linearization of
$\mathcal P_U((\exp u)^*b(t))=0$ in $u$ at $(0,t_0)$ is
$u\mapsto u+\mathcal P_U[b(t_0),u]$. The second term is compact since
$\mathcal P_U:C^{k,\gamma}\rightarrow C^{k+1,\gamma}$ is bounded by Neumann
regularity. For $u$ in the kernel, the Sobolev--Poincaré inequality gives
\[
  \|du\|_{L^2(U)}^2
  =-\int_U\langle[b(t_0),u],du\rangle\,dV_g
  \le C\|b(t_0)\|_{L^n(U)}\|du\|_{L^2(U)}^2.
\]
By~\eqref{eq:small-gauge} the linearization is invertible for small $R$.
The implicit function theorem gives local Coulomb gauges depending smoothly
on time, with connection forms still small in $L^n(U)$.

For two such forms, the transition function satisfies $dH=Ha_2-a_1H$.
If $\overline H$ is its matrix average, then $\overline H a_2-a_1\overline H$
is orthogonal to $dH$ in $L^2(U)$ by~\eqref{eq:coulomb-local}. Hence
\[
  \|dH\|_{L^2(U)}^2
  \le C\bigl(\|a_1\|_{L^n(U)}+\|a_2\|_{L^n(U)}\bigr)\|dH\|_{L^2(U)}^2
\]
by the same Sobolev--Poincaré inequality, uniformly in $R$ by rescaling.
Thus $H$ is spatially constant, so~\eqref{eq:small-gauge} holds at each time.
Replacing $S(x,t)$ by $S(x,t)S(x_*,t)^{-1}$ makes the local gauges agree
on overlaps and for all $k$, giving a smooth gauge $S_0$.
Finally, $S=S_0h(t)$ satisfies~\eqref{eq:zero-mean} if
\[
  \frac{dh}{dt}
  =-\left(\frac1{\operatorname{Vol}_g(U)}
      \int_U S_0^{-1}\frac{\partial S_0}{\partial t}\,dV_g\right)h,
  \qquad h(0)=\operatorname{Id}.
\]

Using Gaffney's inequality with the normal boundary condition (see, e.g.,
\cite{CH}), we get
\begin{equation}\label{eq:gaffney}
  \|\nabla a\|_{L^{3n/4}(U)}+\frac1R\|a\|_{L^{3n/4}(U)} \le C\|da\|_{L^{3n/4}(U)}.
\end{equation}
Combining~\eqref{eq:gaffney} with Sobolev's inequality, we obtain
\begin{equation}\label{eq:sobolev-gauge}
  \begin{aligned}
    \|a\|_{L^{3n}(U)} &
                         \le C\left(\|\nabla a\|_{L^{3n/4}(U)}
                         +\frac1R\|a\|_{L^{3n/4}(U)}\right) \\
                      & \le C\|da\|_{L^{3n/4}(U)}.
  \end{aligned}
\end{equation}
Using Hölder's inequality, we have
\begin{equation}\label{eq:quadratic-gauge}
  \|a\wedge a\|_{L^{3n/4}(U)} \le C\|a\|_{L^n(U)}\|a\|_{L^{3n}(U)}.
\end{equation}
Combining~\eqref{eq:sobolev-gauge} and~\eqref{eq:quadratic-gauge} and choosing $R$
sufficiently small in~\eqref{eq:small-gauge}, we obtain
\begin{equation}\label{eq:gauge-integrability}
  \|a\|_{L^{3n}(U)} \le C\|F\|_{L^{3n/4}(U)} \le C.
\end{equation}
Similarly, using Gaffney's inequality and~\eqref{eq:gauge-integrability}, we have
\[
  \begin{aligned}
    \|a\|_{W^{1,3n/2}(U)} & \le C\|da\|_{L^{3n/2}(U)} \\
                          & \le C\left(\|F\|_{L^{3n/2}(U)}+\|a\|_{L^{3n}(U)}^2\right) \le C.
  \end{aligned}
\]
Using the Sobolev embedding theorem yields
\begin{equation}\label{eq:a-bound}
  \|a\|_{L^\infty(U)} \le C\|a\|_{W^{1,3n/2}(U)} \le C.
\end{equation}
Applying Gaffney's inequality once more gives a uniform $W^{1,q}(U)$ bound for
every fixed $1<q<\infty$.

In order to bound $s$, we use a bootstrapping argument on smaller balls
$U'\Subset U$. By~\eqref{eq:coulomb-local}, we have
\begin{equation}\label{eq:orthogonality}
  \int_U\left\langle\frac{\partial a}{\partial t},d\alpha\right\rangle dV_g = 0
\end{equation}
for every smooth $\mathfrak g$-valued function $\alpha$ on $\overline U$.
Substituting~\eqref{eq:gauge-system} into~\eqref{eq:orthogonality} and integrating
by parts, we obtain
\begin{equation}\label{eq:neumann-identity}
  \begin{aligned}
    & \int_U\sum_j\langle\nabla_js+[a_j,s],\nabla_j\alpha\rangle\,dV_g \\
    & = -\int_U\sum_{k,j}\left\langle\nabla_k
       \big[(1+\varepsilon|F|^{p-2})F_{kj}\big], \nabla_j\alpha\right\rangle dV_g \\
    & \quad-\int_U\sum_{k,j}\langle(1+\varepsilon|F|^{p-2})[a_k,F_{kj}],
       \nabla_j\alpha\rangle\,dV_g \\
    & = \int_U\sum_{k,j}\langle(1+\varepsilon|F|^{p-2})F_{kj},
       \nabla_k\nabla_j\alpha\rangle\,dV_g \\
    & \quad-\int_{\partial U}\sum_{k,j}\nu^k\langle(1+\varepsilon|F|^{p-2})F_{kj},
       \nabla_j\alpha\rangle\,dS_g \\
    & \quad-\int_U\sum_{k,j}\langle(1+\varepsilon|F|^{p-2})[a_k,F_{kj}],
       \nabla_j\alpha\rangle\,dV_g.
  \end{aligned}
\end{equation}
Let $\alpha$ be the smooth solution to the elliptic system with Neumann boundary
condition
\[
  d_g^*d\alpha = s\quad\text{in }U,\qquad \frac{\partial\alpha}{\partial\nu} = 0
    \quad\text{on }\partial U,\qquad \int_U\alpha\,dV_g = 0.
\]
This system is solvable preciselyby the mean-zero condition~\eqref{eq:zero-mean} on
$s$. The elliptic $L^2$ estimate gives us
\begin{equation}\label{eq:neumann-estimate}
  \|\alpha\|_{H^2(U)} \le C\bigl(\|s\|_{L^2(U)}+\|\alpha\|_{L^2(U)}\bigr).
\end{equation}
Using the Neumann boundary condition, integration by parts and Poincaré's
inequality yield
\begin{equation}\label{eq:neumann-poincare}
  \|d\alpha\|_{L^2(U)}^2 = \int_U\langle s,\alpha\rangle\,dV_g
    \le \|s\|_{L^2(U)}\|\alpha\|_{L^2(U)} \le C\|s\|_{L^2(U)}\|d\alpha\|_{L^2(U)}.
\end{equation}
Combining~\eqref{eq:neumann-estimate} and~\eqref{eq:neumann-poincare} and applying
Poincaré's inequality, we obtain
\begin{equation}\label{eq:neumann-H2}
  \|\alpha\|_{H^2(U)} \le C\|s\|_{L^2(U)}.
\end{equation}
It follows from the Sobolev embedding and the trace theorem that
\begin{equation}\label{eq:neumann-trace}
  \|\nabla\alpha\|_{L^2(U)} +\|\nabla\alpha\|_{L^{2n/(n-2)}(U)}
    +\|\nabla\alpha\|_{L^2(\partial U)} \le C\|s\|_{L^2(U)}.
\end{equation}
Using Hölder's inequality and~\eqref{eq:neumann-trace}, we have
\begin{equation}\label{eq:commutator-estimate}
  \begin{aligned}
    \left|\int_U\sum_j\langle [a_j,s],\nabla_j\alpha\rangle\,dV_g\right|
    & \le C\|a\|_{L^n(U)}\|s\|_{L^2(U)} \|\nabla\alpha\|_{L^{2n/(n-2)}(U)} \\
    & \le C\|a\|_{L^n(U)}\|s\|_{L^2(U)}^2.
  \end{aligned}
\end{equation}
Combining~\eqref{eq:neumann-identity}, \eqref{eq:neumann-H2},
\eqref{eq:neumann-trace} and~\eqref{eq:commutator-estimate} and integrating by
parts, we get
\[
  \begin{aligned}
    \|s\|_{L^2(U)}^2
    & \le C(1+\varepsilon K_\varepsilon^{p-2})K_\varepsilon \left(\|a\|_{L^2(U)}
       +|\partial U|^{1/2}\right)\|s\|_{L^2(U)} \\
    & \quad+C\|a\|_{L^n(U)}\|s\|_{L^2(U)}^2.
  \end{aligned}
\]
Choosing $R$ sufficiently small in~\eqref{eq:small-gauge} and absorbing the last
term, we get
\begin{equation}\label{eq:temporal-L2}
  \|s\|_{L^2(U)}
    \le C(1+\varepsilon K_\varepsilon^{p-2})K_\varepsilon \left(\|a\|_{L^2(U)}
    +|\partial U|^{1/2}\right) \le C.
\end{equation}
Combining~\eqref{eq:coulomb-local} and~\eqref{eq:gauge-system}, we obtain
\begin{equation}\label{eq:temporal-equation}
  -\sum_j\nabla_j\nabla_j s
    = \sum_j\nabla_j\left((1+\varepsilon|F|^{p-2})\sum_k[a_k,F_{kj}]+[a_j,s]\right)
\end{equation}
at the center of a normal orthonormal frame. Let $U_1\Subset U_2\Subset U$ and
$1<q<\infty$. It follows from Lemma~\ref{lem:curvature}, \eqref{eq:a-bound} and the
interior Calderón--Zygmund estimate for~\eqref{eq:temporal-equation} that
\begin{equation}\label{eq:temporal-interior}
  \begin{aligned}
    \|s\|_{W^{1,q}(U_1)}
    & \le C\left(\|s\|_{L^q(U_2)}
       +\left\|\left((1+\varepsilon|F|^{p-2})\sum_k[a_k,F_{kj}]+[a_j,s]\right)_j \right
       \|_{L^q(U_2)}\right) \\
    & \le C(q,U_1,U_2)(1+\|s\|_{L^q(U_2)}).
  \end{aligned}
\end{equation}

Starting with $q_1=2$, combining~\eqref{eq:temporal-L2}
and~\eqref{eq:temporal-interior} gives a $W^{1,q_1}(U_1)$ estimate for $s$. Now set
\[
  \frac1{q_{j+1}} = \frac1{q_j}-\frac1n \quad(q_j < n),\qquad q_j = \frac{2n}{n-2(j-1)}.
\]
The Sobolev embedding allows us to apply~\eqref{eq:temporal-interior} iteratively
on nested balls. Only finitely many iterations are required. For odd $n$, the
iteration reaches $2n$. For even $n$, the iteration reaches $q_{n/2}=n$ and then
stops. Since $W^{1,n}$ embeds into $L^\ell$ for every finite $\ell$, we choose
$\ell=2n$ and apply~\eqref{eq:temporal-interior} once more. Morrey's embedding then
gives an interior $L^\infty$ bound. In either case we get
\begin{equation}\label{eq:s-bound}
  \sup_{0 \le t < T_{\max}}\|s(t)\|_{L^\infty(U')} \le C(U')
\end{equation}
for all $U'\Subset U$. For simplicity, we fix $U=B_R(x_*)$ and $U'=B_r(x_*)$ with
$0<r<R$.

\papersubsection{holder}{Hölder continuity of the curvature}
We shall prove Hölder continuity of $F_a$ by estimating its mean oscillation on
backward parabolic cylinders. As in the partial regularity theory of Giaquinta and
Struwe~\cite{GS}, we first establish higher integrability of the spatial gradient
and a decay estimate under a smallness assumption. We then use the scalar Bochner
inequality to verify this assumption at every point.

Since
$\frac{\partial F_a}{\partial t}=D_a\left(\frac{\partial a}{\partial t}\right)$, we
have
\begin{equation}\label{eq:curvature-equation}
  \frac{\partial F}{\partial t} = -D_aD_a^*\bigl((1+\varepsilon|F|^{p-2})F\bigr)+[F,s]
    \quad\text{in }U\times[0,T_{\max}).
\end{equation}
Expanding the Bianchi identity $D_aF=0$, we get
\begin{equation}\label{eq:bianchi-local}
  \nabla_iF_{jk}+\nabla_jF_{ki}+\nabla_kF_{ij} +[a_i,F_{jk}]+[a_j,F_{ki}]+[a_k,F_{ij}] = 0.
\end{equation}
Expanding the terms in~\eqref{eq:curvature-equation} at the center of a normal
orthonormal frame yields
{\setlength{\jot}{5pt}
  \begin{equation}\label{eq:curv-components}
    \begin{aligned}
      & \frac{\partial F_{ij}}{\partial t}
         -\sum_k\nabla_i\nabla_k\big[(1+\varepsilon|F|^{p-2})F_{kj}\big]
         +\sum_k\nabla_j\nabla_k\big[(1+\varepsilon|F|^{p-2})F_{ki}\big] \\
      & = \sum_k\nabla_i\big[(1+\varepsilon|F|^{p-2})[a_k,F_{kj}]\big]
         -\sum_k\nabla_j\big[(1+\varepsilon|F|^{p-2})[a_k,F_{ki}]\big] \\
      & \quad+\sum_k\big[a_i,\nabla_k((1+\varepsilon|F|^{p-2})F_{kj})\big]
         -\sum_k\big[a_j,\nabla_k((1+\varepsilon|F|^{p-2})F_{ki})\big] \\
      & \quad+(1+\varepsilon|F|^{p-2})\sum_k \big([a_i,[a_k,F_{kj}]]-[a_j,[a_k,F_{ki}]]\big)
         -[s,F_{ij}].
    \end{aligned}
  \end{equation}
}
In a normal orthonormal frame, using the bounds on $F,a$ and $s$ from
Section~\ref{sec:gauges}, we estimate the one-form $\mathsf P$ and the two-form
$\mathsf Q$ as follows
\begin{equation}\label{eq:source-P}
  |\mathsf{P}|
    = \left[\sum_j\left|(1+\varepsilon|F|^{p-2})\sum_k[a_k,F_{kj}]\right|^2\right]^{1/2} \le C
\end{equation}
and
\begin{equation}\label{eq:source-Q}
  \begin{aligned}
    |\mathsf{Q}|
    & = \left(\sum_{i < j}|\mathsf{Q}_{ij}|^2\right)^{1/2} \le C(1+|\nabla F|), \\
    \mathsf{Q}_{ij}
    & = \sum_k\left([a_i,\nabla_k((1+\varepsilon|F|^{p-2})F_{kj})]
       -[a_j,\nabla_k((1+\varepsilon|F|^{p-2})F_{ki})]\right) \\
    & \quad+(1+\varepsilon|F|^{p-2})\sum_k \big([a_i,[a_k,F_{kj}]]
       -[a_j,[a_k,F_{ki}]]\big)-[s,F_{ij}]
  \end{aligned}
\end{equation}
in $U'\times[0,T_{\max})$. For simplicity, we combine~\eqref{eq:curv-components},
\eqref{eq:source-P} and~\eqref{eq:source-Q} to
rewrite~\eqref{eq:curvature-equation} in the form
\begin{equation}\label{eq:local-equations}
  \frac{\partial F}{\partial t}+dd_g^*\big[(1+\varepsilon|F|^{p-2})F\big]
    = d\mathsf{P}+\mathsf{Q}
\end{equation}
in $U'\times[0,T_{\max})$, with
\[
  \mathsf{P}_j = (1+\varepsilon|F|^{p-2})\sum_k[a_k,F_{kj}],\qquad |\mathsf{P}| \le C
    \quad\text{and}\quad |\mathsf{Q}| \le C(1+|\nabla F|).
\]
We note that
\[
  \mathsf{Q} = -[a\wedge d_g^*((1+\varepsilon|F|^{p-2})F)]+[a\wedge \mathsf{P}]+[F,s].
\]

Motivated by the local energy estimates of DiBenedetto and Friedman~\cite{DF} for
nonlinear parabolic systems, we derive a Caccioppoli inequality for $F$. We work in
the fixed coordinate chart on $U$. Here $B_\rho(x_0)$ denotes a coordinate ball and
$Q_\rho(z_0)=B_\rho(x_0)\times(t_0-\rho^2,t_0]$, where $z_0=(x_0,t_0)$. We always
take the indicated cylinders in $U'\times[0,T_{\max})$. We use $|\,\cdot\,|_0$ for
the Euclidean norm of the component arrays. By uniform equivalence of the
coordinate and metric norms, we may enlarge $K_\varepsilon$ by a fixed factor so
that every componentwise average $V$ of $F$ used below satisfies
$|V|_g\le K_\varepsilon$ throughout $U'$. We set
$\Lambda=1+\varepsilon(p-1)K_\varepsilon^{p-2}$. For a $\mathfrak g$-valued
two-form $Z$, set
\[
  J_{\varepsilon,p}(Z) = (1+\varepsilon|Z|_g^{p-2})Z.
\]

\Needspace{5\baselineskip}
\begin{lemma}[Caccioppoli inequality]\label{lem:cacc}
  Let $V$ be a time-independent $\mathfrak g$-valued two-form with constant
  coordinate coefficients and $|V|_g\le K_\varepsilon$. Let
  $0<\rho_1<\rho_2\le r\le1$ and $Q_{\rho_2}(z_0)\subset U'\times[0,T_{\max})$.
  Then
  \begin{equation}\label{eq:cacc}
    \begin{aligned}
      & \sup_{t_0-\rho_1^2 < t \le t_0}\int_{B_{\rho_1}(x_0)}|F(x,t)-V|^2\,dV_g
         +\int_{t_0-\rho_1^2}^{t_0}\!\!\int_{B_{\rho_1}(x_0)}|\nabla F|^2\,dV_g\,dt \\
      & \qquad \le \frac C{(\rho_2-\rho_1)^2} \int_{t_0-\rho_2^2}^{t_0}\!\!
         \int_{B_{\rho_2}(x_0)}|F-V|^2\,dV_g\,dt
         +C\operatorname{Vol}_g(B_{\rho_2}(x_0))\rho_2^2.
    \end{aligned}
  \end{equation}
\end{lemma}

\begin{proof}
  We have the convexity estimates
  \begin{equation}\label{eq:convexity}
    \begin{aligned}
      \frac12|F-V|^2
      & \le \frac12|F-V|^2+\frac{\varepsilon}{p}\big(|F|^p-|V|^p\big)
         -\varepsilon|V|^{p-2}\langle V,F-V\rangle \\
      & \le \frac12\big(1+\varepsilon(p-1)K_\varepsilon^{p-2}\big)|F-V|^2,
    \end{aligned}
  \end{equation}
  \begin{equation}\label{eq:flux-lipschitz}
    \left|(1+\varepsilon|F|^{p-2})F-(1+\varepsilon|V|^{p-2})V\right|
      \le \big(1+\varepsilon(p-1)K_\varepsilon^{p-2}\big)|F-V|.
  \end{equation}
  Since $V$ has constant coordinate coefficients, the Bianchi
  identity~\eqref{eq:bianchi-local} implies
  \begin{equation}\label{eq:closure}
    (d(F-V))_{ijk} = -[a_i,F_{jk}]-[a_j,F_{ki}]-[a_k,F_{ij}].
  \end{equation}
  This implies that $|d(F-V)|\le C$. Although $dV=0$, in general $\nabla V$ and
  $d_g^*J_{\varepsilon,p}(V)$ need not vanish. Both are bounded by the fixed metric
  and $K_\varepsilon$.

  Let $\eta\in C_c^\infty(B_{\rho_2}(x_0))$ be a cut-off function and $\chi$ a
  nondecreasing function in time satisfying
  \[
    \begin{gathered}
      0 \le \eta,\chi \le 1,\qquad \eta = 1\ \text{on }B_{\rho_1},
        \qquad |\nabla\eta| \le \frac C{\rho_2-\rho_1}, \\
      \chi(t_0-\rho_2^2) = 0,\qquad \chi = 1\ \text{on }[t_0-\rho_1^2,t_0],
        \qquad 0 \le \chi' \le \frac C{\rho_2^2-\rho_1^2}.
    \end{gathered}
  \]
  Here $\iota_{\nabla\eta}$ denotes contraction with the vector field $\nabla\eta$,
  and $\otimes$ denotes the tensor product.

  Since $V$ is independent of time, we have
  \begin{equation}\label{eq:flux-primitive}
    \begin{aligned}
      & \left\langle\frac{\partial F}{\partial t},(1+\varepsilon|F|^{p-2})F
         -(1+\varepsilon|V|^{p-2})V\right\rangle \\
      & = \left\langle\frac{\partial F}{\partial t},F-V\right\rangle
         +\varepsilon|F|^{p-2}\left\langle F,\frac{\partial F}{\partial t}\right\rangle
         -\varepsilon|V|^{p-2}\left\langle V,\frac{\partial F}{\partial t}\right\rangle \\
      & = \frac{\partial}{\partial t} \left[\frac12|F-V|^2+\frac\varepsilon p(|F|^p-|V|^p)
         -\varepsilon|V|^{p-2}\langle V,F-V\rangle\right].
    \end{aligned}
  \end{equation}
  Integrating~\eqref{eq:local-equations} against
  \[
    \chi(t)\eta(x)^2\big[(1+\varepsilon|F|^{p-2})F-(1+\varepsilon|V|^{p-2})V\big],
  \]
  and using integration by parts, we obtain the following identities. Put
  $t_-=t_0-\rho_2^2$ and $Y=J_{\varepsilon,p}(F)-J_{\varepsilon,p}(V)$. For
  $t_-<\tau\le t_0$, it follows from~\eqref{eq:flux-primitive} and $\chi(t_-)=0$
  that
  \begin{equation}\label{eq:temporal-test}
    \begin{aligned}
      & \int_{t_-}^\tau\!\!\int_{B_{\rho_2}}\chi\eta^2\left\langle
         \frac{\partial F}{\partial t},Y\right\rangle dV_g\,dt \\
      & = \chi(\tau)\int_{B_{\rho_2}}\eta^2 \left[\frac12|F(\tau)-V|^2
         +\frac{\varepsilon}{p}\bigl(|F(\tau)|^p-|V|^p\bigr)
         -\varepsilon|V|^{p-2}\langle V,F(\tau)-V\rangle\right]dV_g \\
      & \quad-\int_{t_-}^\tau\!\!\int_{B_{\rho_2}}\chi'\eta^2 \left[\frac12|F-V|^2
         +\frac{\varepsilon}{p}\bigl(|F|^p-|V|^p\bigr) -\varepsilon|V|^{p-2}\langle V,F
         -V\rangle\right]dV_g\,dt.
    \end{aligned}
  \end{equation}
  Since $d_g^*(\eta^2Y)=\eta^2d_g^*Y-2\eta\iota_{\nabla\eta}Y$, we have
  \begin{equation}\label{eq:spatial-test}
    \begin{aligned}
      & \int_{B_{\rho_2}}\langle dd_g^*J_{\varepsilon,p}(F),\chi\eta^2Y\rangle\,dV_g \\
      & = \chi\int_{B_{\rho_2}}\eta^2\langle d_g^*J_{\varepsilon,p}(F),d_g^*Y\rangle\,dV_g
         -2\chi\int_{B_{\rho_2}}\eta\langle d_g^*J_{\varepsilon,p}(F),
         \iota_{\nabla\eta}Y\rangle\,dV_g
    \end{aligned}
  \end{equation}
  and
  \begin{equation}\label{eq:source-test}
    \begin{aligned}
      & \int_{B_{\rho_2}}\langle d\mathsf{P}+\mathsf{Q},\chi\eta^2Y\rangle\,dV_g \\
      & = \chi\int_{B_{\rho_2}}\eta^2\langle \mathsf{P},d_g^*Y\rangle\,dV_g
         -2\chi\int_{B_{\rho_2}}\eta\langle \mathsf{P},\iota_{\nabla\eta}Y\rangle\,dV_g
         +\chi\int_{B_{\rho_2}}\eta^2\langle \mathsf{Q},Y\rangle\,dV_g.
    \end{aligned}
  \end{equation}
  Combining~\eqref{eq:temporal-test}, \eqref{eq:spatial-test}
  and~\eqref{eq:source-test}, we get
  \begin{equation}\label{eq:tested-equation}
    \begin{aligned}
      & \chi(\tau)\int_{B_{\rho_2}}\eta^2 \left[\frac12|F(\tau)-V|^2
         +\frac{\varepsilon}{p}\bigl(|F(\tau)|^p-|V|^p\bigr)
         -\varepsilon|V|^{p-2}\langle V,F(\tau)-V\rangle\right]dV_g \\
      & \quad+\int_{t_-}^\tau\!\!\int_{B_{\rho_2}}\chi\eta^2|d_g^*Y|^2\,dV_g\,dt \\
      & = \int_{t_-}^\tau\!\!\int_{B_{\rho_2}}\chi'\eta^2 \left[\frac12|F-V|^2
         +\frac{\varepsilon}{p}\bigl(|F|^p-|V|^p\bigr) -\varepsilon|V|^{p-2}\langle V,F
         -V\rangle\right]dV_g\,dt \\
      & \quad+2\int_{t_-}^\tau\!\!\int_{B_{\rho_2}}\chi\eta \langle d_g^*J_{\varepsilon,p}(F)
         -\mathsf{P},\iota_{\nabla\eta}Y\rangle\,dV_g\,dt \\
      & \quad+\int_{t_-}^\tau\!\!\int_{B_{\rho_2}}\chi\eta^2 \langle \mathsf{P}
         -d_g^*J_{\varepsilon,p}(V),d_g^*Y\rangle\,dV_g\,dt \\
      & \quad+\int_{t_-}^\tau\!\!\int_{B_{\rho_2}}\chi\eta^2\langle \mathsf{Q},
         Y\rangle\,dV_g\,dt.
    \end{aligned}
  \end{equation}
  Applying~\eqref{eq:convexity}, we have
  \begin{equation}\label{eq:cutoff-time}
    \begin{aligned}
      & \left|\int_{t_-}^\tau\!\!\int_{B_{\rho_2}}\chi'\eta^2 \left[\frac12|F-V|^2
         +\frac{\varepsilon}{p}\bigl(|F|^p-|V|^p\bigr) -\varepsilon|V|^{p-2}\langle V,F
         -V\rangle\right]dV_g\,dt\right| \\
      & \qquad \le \frac{\Lambda}{2}\int_{t_-}^\tau\!\!\int_{B_{\rho_2}} |\chi'|\eta^2|F
         -V|^2\,dV_g\,dt.
    \end{aligned}
  \end{equation}
  Combining~\eqref{eq:tested-equation} with~\eqref{eq:cutoff-time},
  using~\eqref{eq:convexity} on the left and applying~\eqref{eq:flux-lipschitz} and
  Young's inequality on the right, we obtain, for any $\delta>0$,
  \begin{equation}\label{eq:mixed-energy}
    \begin{aligned}
      & \frac{\chi(\tau)}2\int_{B_{\rho_2}}\eta^2|F(\tau)-V|^2\,dV_g
         +\frac12\int_{t_-}^\tau\!\!\int_{B_{\rho_2}}\chi\eta^2|d_g^*Y|^2\,dV_g\,dt \\
      & \le \delta\int_{t_-}^\tau\!\!\int_{B_{\rho_2}}\chi\eta^2|\nabla F|^2\,dV_g\,dt \\
      & \quad+C_\delta\int_{t_-}^\tau\!\!\int_{B_{\rho_2}} (|\chi'|\eta^2
         +\chi|\nabla\eta|^2+\chi\eta^2)|F-V|^2\,dV_g\,dt
         +C_\delta\int_{t_-}^\tau\!\!\int_{B_{\rho_2}}\chi\eta^2\,dV_g\,dt.
    \end{aligned}
  \end{equation}
  Here we used $d_g^*J_{\varepsilon,p}(F)=d_g^*Y+d_g^*J_{\varepsilon,p}(V)$ and
  $|\mathsf{P}|+|d_g^*J_{\varepsilon,p}(V)|\le C$.

  The spatial term in~\eqref{eq:mixed-energy} controls only $d_g^*Y$. To estimate
  the full gradient of $F$, we use the Bianchi identity~\eqref{eq:closure} to
  control $d(F-V)$ and apply the Weitzenböck formula
  \begin{equation}\label{eq:weitzenbock}
    dd_g^*+d_g^*d = \nabla^*\nabla+\mathcal R_2,\qquad |\mathcal R_2| \le C|\mathrm{Rm}|.
  \end{equation}

  Using~\eqref{eq:weitzenbock} and integration by parts, we have
  \begin{equation}\label{eq:local-hodge}
    \begin{aligned}
      & \int_{B_{\rho_2}}\eta^2\langle\nabla Y,\nabla(F-V)\rangle\,dV_g \\
      & = \int_{B_{\rho_2}}\eta^2\langle d_g^*Y,d_g^*(F-V)\rangle\,dV_g
         +\int_{B_{\rho_2}}\eta^2\langle dY,d(F-V)\rangle\,dV_g \\
      & \quad+2\int_{B_{\rho_2}}\eta\langle dY,d\eta\wedge(F-V)\rangle\,dV_g \\
      & \quad-2\int_{B_{\rho_2}}\eta\langle d_g^*Y,\iota_{\nabla\eta}(F-V)\rangle\,dV_g \\
      & \quad-2\int_{B_{\rho_2}}\eta\langle\nabla Y,d\eta\otimes(F-V)\rangle\,dV_g
         -\int_{B_{\rho_2}}\eta^2\langle\mathcal R_2Y,F-V\rangle\,dV_g.
    \end{aligned}
  \end{equation}
  Since $\nabla Y=DJ_{\varepsilon,p}(F)\nabla F-DJ_{\varepsilon,p}(V)\nabla V$,
  using Young's inequality, we estimate
  \begin{equation}\label{eq:coercivity}
    \begin{aligned}
      \langle\nabla Y,\nabla(F-V)\rangle
      & \ge |\nabla F|^2-2\Lambda|\nabla F||\nabla V|+|\nabla V|^2 \\
      & \ge \frac12|\nabla F|^2-2\Lambda^2|\nabla V|^2 \ge \frac12|\nabla F|^2-C.
    \end{aligned}
  \end{equation}
  Also, we have the derivative bounds
  \begin{equation}\label{eq:first-derivatives}
    \begin{gathered}
      |\nabla Y| \le \Lambda(|\nabla F|+|\nabla V|) \le C(|\nabla F|+1), \\
      |d_g^*(F-V)| \le C(|\nabla F|+1),\qquad |d(F-V)| \le C.
    \end{gathered}
  \end{equation}
  Using~\eqref{eq:closure}, \eqref{eq:first-derivatives} and Young's inequality, we
  get
  \begin{equation}\label{eq:young-hodge}
    \begin{aligned}
      \eta^2|\langle d_g^*Y,d_g^*(F-V)\rangle|
      & \le \gamma\eta^2|\nabla F|^2+C_\gamma\eta^2|d_g^*Y|^2+C_\gamma\eta^2, \\
      \eta^2|\langle dY,d(F-V)\rangle|
      & \le C\eta^2(|\nabla F|+1) \le \gamma\eta^2|\nabla F|^2+C_\gamma\eta^2.
    \end{aligned}
  \end{equation}
  Each term containing $d\eta$ is bounded by
  $\gamma\eta^2|\nabla F|^2+C_\gamma|\nabla\eta|^2|F-V|^2+C_\gamma\eta^2$.
  Moreover, we estimate the Riemannian curvature term by
  \begin{equation}\label{eq:riemann-term}
    \eta^2|\langle\mathcal R_2Y,F-V\rangle| \le C\eta^2|F-V|^2.
  \end{equation}
  Combining~\eqref{eq:local-hodge}, \eqref{eq:coercivity}, \eqref{eq:young-hodge}
  and~\eqref{eq:riemann-term}, and choosing $\gamma$ sufficiently small, we get
  \begin{equation}\label{eq:hodge}
    \begin{aligned}
      \int_{B_{\rho_2}}\eta^2|\nabla F|^2\,dV_g
      & \le C_H\int_{B_{\rho_2}}\eta^2|d_g^*Y|^2\,dV_g \\
      & \quad+C_H\int_{B_{\rho_2}}\left(|\nabla\eta|^2+\eta^2\right)|F-V|^2\,dV_g
         +C_H\int_{B_{\rho_2}}\eta^2\,dV_g.
    \end{aligned}
  \end{equation}
  Multiplying~\eqref{eq:hodge} by $\chi$ and integrating in time, we may take
  $\delta C_H\le1/4$ in~\eqref{eq:mixed-energy}. Combining the two estimates yields
  \begin{equation}\label{eq:absorbed-energy}
    \begin{aligned}
      & \frac{\chi(\tau)}2\int_{B_{\rho_2}}\eta^2|F(\tau)-V|^2\,dV_g
         +\frac14\int_{t_-}^\tau\!\!\int_{B_{\rho_2}}\chi\eta^2|d_g^*Y|^2\,dV_g\,dt \\
      & \le C\int_{t_-}^\tau\!\!\int_{B_{\rho_2}} (|\chi'|\eta^2+\chi|\nabla\eta|^2
         +\chi\eta^2)|F-V|^2\,dV_g\,dt
         +C\int_{t_-}^\tau\!\!\int_{B_{\rho_2}}\chi\eta^2\,dV_g\,dt.
    \end{aligned}
  \end{equation}
  Finally, taking the supremum in $\tau$ for the first term
  in~\eqref{eq:absorbed-energy}, taking $\tau=t_0$ for the second, and
  applying~\eqref{eq:hodge}, we obtain~\eqref{eq:cacc}.
\end{proof}

To obtain the reverse Hölder inequality, we subtract a weighted spatial mean as in
the proof of~\cite[Lemma B.4]{ABM}. The equation controls the variation of this
mean in time. The spatial Sobolev--Poincaré inequality then applies to the
difference on each time slice. Here we consider the average of each coefficient of
$F$ in the chosen chart and bundle trivialization. We write
$|Q_\rho|_g=\rho^2\operatorname{Vol}_g(B_\rho)$.

\Needspace{5\baselineskip}
\begin{lemma}\label{lem:poincare}
  Let $0<\rho\le r$ and $Q_\rho(z_0)\subset U'\times[0,T_{\max})$. Let
  $0\le\omega_\rho\in C_c^\infty(B_\rho(x_0))$ satisfy
  \[
    \int_{B_\rho(x_0)}\omega_\rho\,dV_g = 1,\qquad |\omega_\rho| \le C\rho^{-n},
      \qquad |\nabla\omega_\rho| \le C\rho^{-n-1}.
  \]
  We set
  \[
    F_\rho^\omega(t) = \int_{B_\rho(x_0)}\omega_\rho(x)F(x,t)\,dV_g(x),
      \qquad V_\rho = \frac1{\rho^2}\int_{t_0-\rho^2}^{t_0} F_\rho^\omega(t)\,dt.
  \]
  Then we have the estimates
  \begin{equation}\label{eq:poincare}
    \frac1{|Q_\rho|_g}\int_{Q_\rho}|F-V_\rho|_0^2\,dV_g\,dt
      \le C\rho^2\frac1{|Q_\rho|_g}\int_{Q_\rho}(|\nabla F|^2+1)\,dV_g\,dt,
  \end{equation}
  \begin{equation}\label{eq:psbi}
    \begin{aligned}
      & \frac1{\rho^2|Q_\rho|_g}\int_{Q_\rho}|F(x,t)-F_\rho^\omega(t)|_0^2\,dV_g\,dt \\
      & \le C\left[ \frac1{\rho^2}\sup_{t_0-\rho^2 < s \le t_0}
         \frac1{\operatorname{Vol}_g(B_\rho)}\int_{B_\rho}|F(x,s)
         -F_\rho^\omega(s)|_0^2\,dV_g(x) \right]^{2/(n+2)} \\
      & \qquad\times\frac1{|Q_\rho|_g}\int_{Q_\rho}(|\nabla F|^2+1)^{n/(n+2)}\,dV_g\,dt.
    \end{aligned}
  \end{equation}
\end{lemma}

\begin{proof}
  Multiplying~\eqref{eq:local-equations} componentwise by $\omega_\rho$ and
  integrating by parts, we get
  \begin{equation}\label{eq:derivative-of-mean}
    \left|\frac{d}{dt}\int_{B_\rho(x_0)}\omega_\rho(x)F(x,t)\,dV_g(x)\right|_0
      \le \frac C{\rho\operatorname{Vol}_g(B_\rho)} \int_{B_\rho(x_0)}(|\nabla F|+1)\,dV_g.
  \end{equation}
  Indeed,
  $|d_g^*J_{\varepsilon,p}(F)|+|\mathsf{P}|+|\mathsf{Q}|\le C(1+|\nabla F|)$. Since
  $V_\rho$ is the time average of $F_\rho^\omega$, \eqref{eq:derivative-of-mean}
  and Hölder's inequality imply that
  \begin{equation}\label{eq:weighted}
    \begin{aligned}
      \sup_{t_0-\rho^2 < t \le t_0}|F_\rho^\omega(t)-V_\rho|_0
      & \le \frac C{\rho\operatorname{Vol}_g(B_\rho)} \int_{Q_\rho}(|\nabla F|+1)\,dV_g\,dt \\
      & \le C\rho\left[\frac1{|Q_\rho|_g} \int_{Q_\rho}(|\nabla F|^2+1)^{n/(n+2)}\,
         dV_g\,dt\right]^{(n+2)/(2n)}.
    \end{aligned}
  \end{equation}
  Similarly, we have
  \begin{equation}\label{eq:time-oscillation}
    \sup_{t_0-\rho^2 < t \le t_0}|F_\rho^\omega(t)-V_\rho|_0^2
      \le \frac C{\operatorname{Vol}_g(B_\rho)}\int_{Q_\rho}(|\nabla F|^2+1)\,dV_g\,dt.
  \end{equation}
  By the Cauchy--Schwarz and Poincaré inequalities, we obtain
  \begin{equation}\label{eq:spatial-poincare}
    \begin{aligned}
      & \frac1{\operatorname{Vol}_g(B_\rho)}\int_{B_\rho} |F(x,t)
         -F_\rho^\omega(t)|_0^2\,dV_g(x) \\
      & \le \frac C{\operatorname{Vol}_g(B_\rho)}\int_{B_\rho} \left|F(x,t)
         -\frac1{\operatorname{Vol}_g(B_\rho)} \int_{B_\rho}F(y,t)\,
         dV_g(y)\right|_0^2\,dV_g(x) \\
      & \le \frac{C\rho^2}{\operatorname{Vol}_g(B_\rho)} \int_{B_\rho}(|\nabla F|^2+1)\,dV_g.
    \end{aligned}
  \end{equation}
  Here $\left|\frac{\partial F}{\partial x}\right|_0\le C(|\nabla F|+|F|)$ and
  $|F|\le K_\varepsilon$. Decomposing
  $F-V_\rho=(F-F_\rho^\omega)+(F_\rho^\omega-V_\rho)$ and integrating in time,
  \eqref{eq:poincare} follows from~\eqref{eq:time-oscillation}
  and~\eqref{eq:spatial-poincare}.

  Similarly, using the Sobolev--Poincaré inequality with exponent $2n/(n+2)$ yields
  \begin{equation}\label{eq:spatial-sobolev}
    \begin{aligned}
      & \left[\frac1{\operatorname{Vol}_g(B_\rho)} \int_{B_\rho}|F(x,t)
         -F_\rho^\omega(t)|_0^2\,dV_g(x)\right]^{1/2} \\
      & \le C\left[\frac1{\operatorname{Vol}_g(B_\rho)} \int_{B_\rho}\left|F(x,t)
         -\frac1{\operatorname{Vol}_g(B_\rho)} \int_{B_\rho}F(y,t)\,dV_g(y)\right|_0^2\,
         dV_g(x)\right]^{1/2} \\
      & \le C\rho\left[\frac1{\operatorname{Vol}_g(B_\rho)} \int_{B_\rho}(|\nabla F|^2
         +1)^{n/(n+2)}\,dV_g\right]^{(n+2)/(2n)}.
    \end{aligned}
  \end{equation}
  Let $L(t)$ denote the average in the first pair of brackets
  in~\eqref{eq:spatial-sobolev} and write
  \[
    L(t) = L(t)^{2/(n+2)}L(t)^{n/(n+2)}.
  \]
  Taking the supremum in time in the first factor,
  applying~\eqref{eq:spatial-sobolev} to the second and averaging in time, we
  obtain~\eqref{eq:psbi}.
\end{proof}

For linear elliptic equations, the higher integrability of the gradient is due to
Meyers~\cite[Theorem 2]{Meyers}. Meyers and Elcrat~\cite{ME} used a reverse Hölder
inequality for nonlinear elliptic systems. Following the parabolic argument of
Giaquinta and Struwe~\cite[Theorem 2.1]{GS}, we combine Lemmas~\ref{lem:cacc}
and~\ref{lem:poincare}.

\begin{lemma}[Reverse Hölder inequality]\label{lem:reverse}
  Let $a(t)$ be a smooth solution of the equivalent approximate Yang--Mills
  flow~\eqref{eq:gauge-system}
  satisfying~\eqref{eq:coulomb-local}--\eqref{eq:zero-mean} and the bounds of
  Section~\ref{sec:gauges}. Let $0<\rho\le r$ and
  $Q_\rho(z_0)\subset U'\times[0,T_{\max})$. For every $0<\theta\le1$, there exists
  a constant $C_\theta$ such that
  \begin{equation}\label{eq:rh}
    \begin{aligned}
      & \frac1{|Q_{\rho/4}|_g}\int_{Q_{\rho/4}}(|\nabla F|^2+1)\,dV_g\,dt
         \le \frac{\theta}{|Q_\rho|_g}\int_{Q_\rho}(|\nabla F|^2+1)\,dV_g\,dt \\
      & \qquad{}+C_\theta\left[\frac1{|Q_\rho|_g} \int_{Q_\rho}(|\nabla F|^2
         +1)^{n/(n+2)}\,dV_g\,dt\right]^{(n+2)/n}.
    \end{aligned}
  \end{equation}
\end{lemma}

\begin{proof}
  Using Young's inequality, \eqref{eq:psbi} and~\eqref{eq:weighted}, we get
  \begin{equation}\label{eq:young-poincare}
    \begin{aligned}
      & \frac1{\rho^2|Q_\rho|_g}\int_{Q_\rho}|F-V_\rho|_0^2\,dV_g\,dt \\
      & \le \frac{\eta}{\rho^2}\sup_{t_0-\rho^2 < s \le t_0}
         \frac1{\operatorname{Vol}_g(B_\rho)}\int_{B_\rho}|F(x,s)
         -F_\rho^\omega(s)|_0^2\,dV_g(x) \\
      & \quad+C\eta^{-2/n}\left[\frac1{|Q_\rho|_g} \int_{Q_\rho}(|\nabla F|^2
         +1)^{n/(n+2)}\,dV_g\,dt\right]^{(n+2)/n}
    \end{aligned}
  \end{equation}
  for $0<\eta\le1$. We denote the ordinary space-time average with respect to
  $dV_g\,dt$ by
  \[
    F_{\rho,g}^{\mathrm{ord}}(z_0)
      = \frac1{\rho^2\operatorname{Vol}_g(B_\rho)} \int_{t_0-\rho^2}^{t_0}\!\!
      \int_{B_\rho(x_0)} F(y,s)\,dV_g(y)\,ds.
  \]
  Omitting the center $z_0$ from the notation and subtracting
  $F_{\rho,g}^{\mathrm{ord}}$ from both terms in the difference, we obtain by the
  Cauchy--Schwarz inequality
  \begin{equation}\label{eq:mean-comparison}
    \begin{aligned}
      & \frac1{\operatorname{Vol}_g(B_{\rho/2})} \int_{B_{\rho/2}}|F(x,t)
         -F_{\rho/2}^\omega(t)|_0^2\,dV_g(x) \\
      & \qquad \le \frac C{\operatorname{Vol}_g(B_{\rho/2})} \int_{B_{\rho/2}}|F(x,t)
         -F_{\rho,g}^{\mathrm{ord}}|_0^2\,dV_g(x).
    \end{aligned}
  \end{equation}
  Applying~\eqref{eq:mean-comparison} and Lemma~\ref{lem:cacc} with inner radius
  $\rho/2$, outer radius $\rho$ and $V=F_{\rho,g}^{\mathrm{ord}}$, we obtain
  \begin{equation}\label{eq:oscillation-supremum}
    \begin{aligned}
      & \frac1{\rho^2}\sup_{t_0-\rho^2/4 < t \le t_0}
         \frac1{\operatorname{Vol}_g(B_{\rho/2})} \int_{B_{\rho/2}}|F(x,t)
         -F_{\rho/2}^\omega(t)|_0^2\,dV_g(x) \\
      & \le \frac C{\rho^2|Q_\rho|_g}\int_{Q_\rho}|F
         -F_{\rho,g}^{\mathrm{ord}}|_0^2\,dV_g\,dt+C \\
      & \le \frac C{\rho^2|Q_\rho|_g}\int_{Q_\rho}|F-V_\rho|_0^2\,dV_g\,dt+C
         \le \frac C{|Q_\rho|_g}\int_{Q_\rho}(|\nabla F|^2+1)\,dV_g\,dt.
    \end{aligned}
  \end{equation}
  Here we used the minimizing property of the component average with respect to
  $dV_g\,dt$ and~\eqref{eq:poincare}. Combining~\eqref{eq:young-poincare} at radius
  $\rho/2$ with~\eqref{eq:oscillation-supremum}, we obtain
  \begin{equation}\label{eq:reverse-preliminary}
    \begin{aligned}
      & \frac1{\rho^2|Q_{\rho/2}|_g}\int_{Q_{\rho/2}}|F-V_{\rho/2}|_0^2\,dV_g\,dt \\
      & \quad \le \frac{C\eta}{|Q_\rho|_g}\int_{Q_\rho}(|\nabla F|^2+1)\,dV_g\,dt \\
      & \qquad+C_\eta\left[\frac1{|Q_\rho|_g} \int_{Q_\rho}(|\nabla F|^2+1)^{n/(n+2)}\,
         dV_g\,dt\right]^{(n+2)/n}.
    \end{aligned}
  \end{equation}
  Applying Lemma~\ref{lem:cacc} once more with radii $\rho/4,\rho/2$ and
  $V=V_{\rho/2}$, we obtain
  \[
    \frac1{|Q_{\rho/4}|_g}\int_{Q_{\rho/4}}(|\nabla F|^2+1)\,dV_g\,dt
      \le \frac C{\rho^2|Q_{\rho/2}|_g}\int_{Q_{\rho/2}}|F-V_{\rho/2}|_0^2\,dV_g\,dt+C.
  \]
  Substituting~\eqref{eq:reverse-preliminary} and choosing $\eta>0$ sufficiently
  small, we obtain~\eqref{eq:rh}.
\end{proof}

We now use the self-improvement of reverse Hölder inequalities due to
Gehring~\cite{Gehring}. The term with coefficient $\theta$ in~\eqref{eq:rh}
involves the full gradient energy on the larger cylinder. Such a term is allowed in
the version of the lemma proved for cubes by Giaquinta and Modica~\cite[Proposition
5.1]{GM}.

\Needspace{5\baselineskip}
\begin{corollary}\label{cor:gehring}
  Let $a(t)$ be as in Lemma~\ref{lem:reverse}. Then there exists $\delta>0$ such
  that, whenever $0<\rho\le r$ and $Q_\rho(z_0)\subset U'\times[0,T_{\max})$, we
  have
  \[
    \left[\frac1{|Q_{\rho/4}(z_0)|_g} \int_{Q_{\rho/4}(z_0)} (|\nabla F|^2
      +1)^{1+\delta}\,dV_g\,dt\right]^{1/(1+\delta)}
      \le \frac C{|Q_\rho(z_0)|_g} \int_{Q_\rho(z_0)} (|\nabla F|^2+1)\,dV_g\,dt.
  \]
\end{corollary}

\begin{proof}
  For $z\in Q_{\rho/4}(z_0)$ and $0<h\le\rho/8$, we have
  $Q_{4h}(z)\subset Q_\rho(z_0)$. Thus~\eqref{eq:rh} holds on all the required
  cylinders. Since $dV_g$ and $dx$ are uniformly comparable and the smallness
  threshold for $\theta$ is independent of $C_\theta$, we may choose $\theta$
  sufficiently small. Applying the parabolic Gehring lemma of Armstrong, Bordas and
  Mourrat~\cite[Appendix B, Lemma B.5]{ABM} to $|\nabla F|^2+1$ with lower exponent
  $n/(n+2)$ gives the desired estimate.
\end{proof}

\Needspace{5\baselineskip}
\begin{corollary}\label{cor:normalized}
  Let $0<2\rho\le r$ and $Q_{2\rho}(z_0)\subset U'\times[0,T_{\max})$. Then
  \begin{equation}\label{eq:scale-energy}
    \rho^{-n}\int_{t_0-\rho^2}^{t_0}\!\!\int_{B_\rho(x_0)} (|\nabla F|^2+1)\,dV_g\,dt
      \le C(K_\varepsilon^2+\rho^2) \le C_{\mathrm{energy}},
  \end{equation}
  where $C_{\mathrm{energy}}=C(K_\varepsilon^2+1)$ is independent of $\rho$ and
  $z_0$.
\end{corollary}

\begin{proof}
  Applying Lemma~\ref{lem:cacc} with $V=0$, inner radius $\rho$ and outer radius
  $2\rho$, we obtain
  {\postdisplaypenalty=10000
    \[
      \begin{aligned}
        \int_{Q_\rho}|\nabla F|^2\,dV_g\,dt
        & \le \frac C{\rho^2}\int_{Q_{2\rho}}|F|^2\,dV_g\,dt
           +C(4\rho^2)\operatorname{Vol}_g(B_{2\rho}) \\
        & \le CK_\varepsilon^2\rho^n+C\rho^{n+2}.
      \end{aligned}
    \]
  }
  Adding $|Q_\rho|_g\le C\rho^{n+2}$ and dividing by $\rho^n$
  yields~\eqref{eq:scale-energy}.
\end{proof}

For $z_0=(x_0,t_0)$ and $Q_\rho(z_0)\subset U'\times[0,T_{\max})$, define the
curvature excess by
\[
  \Phi(z_0,\rho) = \frac{1}{|Q_\rho(z_0)|_g}\int_{Q_\rho(z_0)} |F
    -F_{\rho,g}^{\mathrm{ord}}(z_0)|_0^2\,dV_g\,dt.
\]
To prove decay of the excess, we follow the blow-up argument of Giaquinta and
Giusti~\cite[Lemma 8]{GG}. We subtract the mean and rescale the oscillation to
obtain a linear system with constant coefficients in the limit. The additional term
$\rho^{2\alpha}$ in the normalization ensures that the lower-order terms tend to
zero.

\Needspace{5\baselineskip}
\begin{lemma}\label{lem:excess}
  Fix $0<\beta<\alpha<1$. There exist $\theta\in(0,1/4)$ and $\epsilon_*>0$ such
  that, if $Q_\rho(z_0)\subset U'\times[0,T_{\max})$ and
  $\Phi(z_0,\rho)+\rho^{2\alpha}<\epsilon_*$, then
  {\postdisplaypenalty=10000
    \begin{equation}\label{eq:excess}
      \Phi(z_0,\theta\rho) \le \frac12\theta^{2\beta}\big(\Phi(z_0,\rho)+\rho^{2\alpha}\big).
    \end{equation}
  }
  The constants are uniform over the indicated cylinders of the fixed flow in the
  chosen gauge.
\end{lemma}

\begin{proof}
  We argue by contradiction. Let $C_*$ be the uniform constant in the interior
  estimate below. Fix $\theta\in(0,1/4)$ so small that
  \[
    C_*\theta^2 < \frac14\theta^{2\beta},\qquad \theta^{2\alpha} \le \frac12\theta^{2\beta}.
  \]
  If the assertion is false, there exists a sequence of points $z_j=(x_j,t_j)$ and
  radii $\rho_j$ such that, on setting
  \[
    V_j = F_{\rho_j,g}^{\mathrm{ord}}(z_j),
      \qquad \lambda_j^2 = \Phi(z_j,\rho_j)+\rho_j^{2\alpha},
  \]
  we have
  \begin{equation}\label{eq:failed-decay}
    0 < \lambda_j^2 < \frac1j,\qquad \Phi(z_j,\theta\rho_j) > \frac12\theta^{2\beta}\lambda_j^2.
  \end{equation}
  Moreover, we define
  \[
    w_j(y,\tau) = \frac{F(x_j+\rho_j y,t_j+\rho_j^2\tau)-V_j}{\lambda_j},
      \qquad (y,\tau)\in B_1(0)\times(-1,0).
  \]
  In the rescaled variables, we write $Q_\varrho=B_\varrho(0)\times(-\varrho^2,0)$
  for $0<\varrho\le1$. Since $\lambda_j\ge\rho_j^\alpha$, we have
  \begin{equation}\label{eq:scaling-factors}
    \rho_j \rightarrow 0,\qquad \frac{\rho_j}{\lambda_j} \le \rho_j^{1-\alpha} \rightarrow 0,
      \qquad \frac{\rho_j^2}{\lambda_j} \le \rho_j^{2-\alpha} \rightarrow 0.
  \end{equation}
  Let $g_j(y)=g(x_j+\rho_jy)$ be the rescaled metric coefficients. Passing to a
  subsequence, we get
  \begin{equation}\label{eq:limit-metric}
    V_j \rightarrow V,\qquad x_j \rightarrow x_\infty,
      \qquad g_j \rightarrow \bar g = g(x_\infty)
      \quad\text{in }C^k_{\mathrm{loc}}(B_1) \ \text{for every }k.
  \end{equation}
  By a change of variables, we have
  \begin{equation}\label{eq:normalized-excess}
    \begin{aligned}
      & \frac1{\operatorname{Vol}_{g_j}(B_1)} \int_{-1}^0\!\!\int_{B_1}|w_j|_0^2\,
         dV_{g_j}\,d\tau \\
      & = \frac1{\lambda_j^2\operatorname{Vol}_{g_j}(B_1)} \int_{-1}^0\!\!\int_{B_1}|F(x_j
         +\rho_jy,t_j+\rho_j^2\tau)-V_j|_0^2\,dV_{g_j}\,d\tau \\
      & = \frac1{\lambda_j^2\rho_j^2\operatorname{Vol}_g(B_{\rho_j}(x_j))}
         \int_{t_j-\rho_j^2}^{t_j}\!\!\int_{B_{\rho_j}(x_j)}|F-V_j|_0^2\,dV_g\,dt \\
      & = \frac{\Phi(z_j,\rho_j)}{\lambda_j^2} = 1-\frac{\rho_j^{2\alpha}}{\lambda_j^2} \le 1.
    \end{aligned}
  \end{equation}

  For each $0<\varrho<1$, applying Lemma~\ref{lem:cacc} with $V=V_j$ and radii
  $\varrho\rho_j,\rho_j$, changing variables and dividing by $\lambda_j^2\rho_j^n$,
  we get
  \begin{equation}\label{eq:scaled-energy}
    \begin{aligned}
      & \operatorname*{ess\,sup}_{-\varrho^2 < \tau < 0}\int_{B_\varrho}|w_j|_0^2\,dy
         +\int_{-\varrho^2}^0\!\!\int_{B_\varrho}|\nabla_y w_j|_0^2\,dy\,d\tau \\
      & \qquad \le C_\varrho\left(1+\frac{\rho_j^2}{\lambda_j^2}\right) \le 2C_\varrho
    \end{aligned}
  \end{equation}
  for sufficiently large $j$. Here $\nabla_y$ denotes component differentiation.
  The bounded Christoffel terms in
  $\left|\frac{\partial F}{\partial x}\right|_0\le C(|\nabla F|+1)$ contribute at
  most $C\rho_j^2/\lambda_j^2$.

  We set $J_{\varepsilon,p}^{g_j}(Z)=(1+\varepsilon|Z|_{g_j}^{p-2})Z$ and
  \[
    \mathbf Z_j = \frac{(1+\varepsilon|V_j+\lambda_jw_j|_{g_j}^{p-2})(V_j+\lambda_jw_j)
      -(1+\varepsilon|V_j|_{g_j}^{p-2})V_j}{\lambda_j}.
  \]
  Then we have
  \begin{equation}\label{eq:normalized-flux}
    |\mathbf Z_j| \le C|w_j|,
      \qquad |\nabla_y\mathbf Z_j| \le C\bigl(|\nabla_yw_j|+\rho_j|w_j|\bigr).
  \end{equation}
  Indeed, the estimates follow from the chain rule and the mean value theorem,
  since $J_{\varepsilon,p}$ has bounded first and second derivatives in the given
  range and $\left|\frac{\partial g_j}{\partial y}\right|\le C\rho_j$. The rescaled
  equation is
  \begin{equation}\label{eq:rescaled-equation}
    \begin{aligned}
      \frac{\partial w_j}{\partial\tau}+d_y d_{g_j}^*\mathbf Z_j
      & = d_y\mathbf P_j+\mathbf N_j, \\
      \mathbf P_j
      & = \frac{\rho_j}{\lambda_j}\mathsf{P}(x_j+\rho_jy,t_j+\rho_j^2\tau)
         -\frac1{\lambda_j}d_{g_j}^*J_{\varepsilon,p}^{g_j}(V_j), \\
      \mathbf N_j
      & = \frac{\rho_j^2}{\lambda_j}\mathsf{Q}(x_j+\rho_jy,t_j+\rho_j^2\tau).
    \end{aligned}
  \end{equation}

  Since $V_j$ has constant coordinate coefficients, $d_yV_j=0$ and
  $|d_{g_j}^*J_{\varepsilon,p}^{g_j}(V_j)|\le C\rho_j$. The rescaled bounds,
  \eqref{eq:scaling-factors} and~\eqref{eq:scaled-energy} give us
  \begin{equation}\label{eq:rescaled-sources}
    \begin{gathered}
      |\mathbf P_j| \le C\frac{\rho_j}{\lambda_j} \rightarrow 0, \\
      |\mathbf N_j| \le C\left(\rho_j|\nabla_yw_j|+\frac{\rho_j^2}{\lambda_j}\right),
        \qquad \mathbf N_j \rightarrow 0\quad\text{in }L^2(Q_\varrho), \\
      |d_yw_j| = \frac{\rho_j}{\lambda_j}|d_x F(x_j+\rho_j y,t_j+\rho_j^2\tau)|
        \le C\frac{\rho_j}{\lambda_j} \rightarrow 0.
    \end{gathered}
  \end{equation}
  From~\eqref{eq:normalized-flux}, we have
  \begin{equation}\label{eq:rescaled-codifferential}
    \|d_{g_j}^*\mathbf Z_j\|_{L^2(B_\varrho)}
      \le C\left(\|\nabla_yw_j\|_{L^2(B_\varrho)}+\|w_j\|_{L^2(B_\varrho)}\right).
  \end{equation}
  Using~\eqref{eq:scaled-energy}, we have
  \begin{equation}\label{eq:rescaled-spatial-bound}
    \begin{aligned}
      \|w_j\|_{L^2((-\varrho^2,0);H^1(B_\varrho))}^2
      & = \int_{-\varrho^2}^0\!\!\int_{B_\varrho}(|w_j|_0^2+|\nabla_yw_j|_0^2)\,dy\,d\tau \\
      & \le \varrho^2\operatorname*{ess\,sup}_{-\varrho^2 < \tau < 0}
         \int_{B_\varrho}|w_j|_0^2\,dy
         +\int_{-\varrho^2}^0\!\!\int_{B_\varrho}|\nabla_y w_j|_0^2\,dy\,d\tau \le C_\varrho.
    \end{aligned}
  \end{equation}
  Multiplying~\eqref{eq:rescaled-equation} against $\varphi\in H_0^1(B_\varrho)$,
  integrating by parts and taking the supremum over
  $\|\varphi\|_{H_0^1(B_\varrho)}\le1$, we obtain
  \begin{equation}\label{eq:rescaled-time-bound}
    \left\|\frac{\partial w_j}{\partial\tau}\right\|_{L^2((-\varrho^2,0);H^{-1}(B_\varrho))}
      \le C_\varrho.
  \end{equation}

  Since $H^1(B_\varrho)\Subset L^2(B_\varrho)\hookrightarrow H^{-1}(B_\varrho)$,
  \eqref{eq:rescaled-spatial-bound}, \eqref{eq:rescaled-time-bound} and the
  compactness theorem in~\cite[Corollary 4]{Simon} give us, after a diagonal
  extraction,
  \begin{equation}\label{eq:strong-convergence}
    \begin{aligned}
      w_j         & \rightarrow w
        && \text{strongly in }L^2(B_\varrho\times(-\varrho^2,0)), \\
      \nabla_yw_j & \rightharpoonup \nabla_yw
        && \text{weakly in }L^2(B_\varrho\times(-\varrho^2,0))
    \end{aligned}
  \end{equation}
  for every $0<\varrho<1$. For $\mathfrak g$-valued two-forms $\eta$, define the
  constant positive definite operator
  \[
    \mathbf C_0[\eta] = (1+\varepsilon|V|_{\bar g}^{p-2})\eta
      +\varepsilon(p-2)|V|_{\bar g}^{p-4}\langle V,\eta\rangle_{\bar g}V.
  \]
  By the mean value formula, we have, with
  $Z_{j,\vartheta}=V_j+\vartheta\lambda_jw_j$,
  \[
    \begin{aligned}
      \mathbf A_j(y,\tau)[\eta]
      & = \int_0^1\left[(1+\varepsilon|Z_{j,\vartheta}|_{g_j}^{p-2})\eta
         +\varepsilon(p-2)|Z_{j,\vartheta}|_{g_j}^{p-4} \langle Z_{j,\vartheta},
         \eta\rangle_{g_j} Z_{j,\vartheta}\right]d\vartheta, \\
      \mathbf Z_j(y,\tau)
      & = \mathbf A_j(y,\tau)[w_j(y,\tau)].
    \end{aligned}
  \]
  The operators $\mathbf A_j$ are uniformly bounded and
  $\lambda_j w_j\rightarrow 0$ in $L^2(Q_\varrho)$. By~\eqref{eq:limit-metric} and
  the continuity of the derivative of $J_{\varepsilon,p}^g(Z)$ with respect to $Z$,
  after passing to a further subsequence, we obtain
  $\mathbf A_j\rightarrow\mathbf C_0$ almost everywhere. We have the strong
  convergence
  \begin{equation}\label{eq:linear-flux}
    \mathbf Z_j-\mathbf C_0 w = \mathbf A_j(w_j-w)+(\mathbf A_j-\mathbf C_0)w \rightarrow 0
      \quad\text{in }L^2(Q_\varrho).
  \end{equation}
  This follows from~\eqref{eq:strong-convergence} and the dominated convergence
  theorem. For a compactly supported smooth test two-form $\varphi$,
  \eqref{eq:rescaled-equation}, \eqref{eq:rescaled-sources} and integration by
  parts twice yield
  \[
    -\iint\left\langle w_j,\frac{\partial\varphi}{\partial\tau}\right\rangle_{g_j}\,
      dV_{g_j}\,d\tau +\iint\langle \mathbf Z_j,d_y d_{g_j}^*\varphi\rangle_{g_j}\,
      dV_{g_j}\,d\tau = o(1)
  \]
  \nopagebreak
  as $j\rightarrow\infty$. Passing to the limit by~\eqref{eq:limit-metric},
  \eqref{eq:strong-convergence} and~\eqref{eq:linear-flux}, and using the last line
  of~\eqref{eq:rescaled-sources}, we obtain
  \[
    \frac{\partial w}{\partial\tau}+d_y d_{\bar g}^*(\mathbf C_0 w) = 0,\qquad d_yw = 0
      \quad\text{in }B_1\times(-1,0).
  \]
  Since $d_yw=0$, we may add $\mu d_{\bar g}^*d_yw$ to the first equation. As
  $I\le\mathbf C_0\le\Lambda I$, the resulting system is uniformly parabolic for
  $\mu=1+\Lambda^2/2$.

  After a constant change of frame, we apply~\cite[Lemma 4.2]{DZ} to backward
  mollifications of $w$ on smaller cylinders and let the mollification radius tend
  to zero and the top times approach zero. Writing $w_\theta^{\mathrm{ord}}$ for
  the mean of $w$ on $Q_\theta$ with respect to $dy\,d\tau$, we obtain
  from~\eqref{eq:normalized-excess}
  \[
    \frac1{\theta^2\operatorname{Vol}(B_\theta)} \int_{-\theta^2}^0\!\!\int_{B_\theta}|w
      -w_\theta^{\mathrm{ord}}|_0^2\,dy\,d\tau
      \le C\theta^2\frac4{\operatorname{Vol}(B_{1/2})} \int_{-1/4}^0\!\!
      \int_{B_{1/2}}|w|_0^2\,dy\,d\tau \le C_*\theta^2.
  \]
  Define the mean of $w_j$ on the smaller rescaled cylinder by
  \[
    w_{j,\theta,g_j}^{\mathrm{ord}}
      = \frac1{\theta^2\operatorname{Vol}_{g_j}(B_\theta)} \int_{-\theta^2}^0\!\!
      \int_{B_\theta}w_j\,dV_{g_j}\,d\tau.
  \]
  From~\eqref{eq:failed-decay}, a change of variables gives us
  \[
    \begin{aligned}
      \frac{\Phi(z_j,\theta\rho_j)}{\lambda_j^2}
      & = \frac1{\theta^2\operatorname{Vol}_{g_j}(B_\theta)} \int_{-\theta^2}^0\!\!
         \int_{B_\theta}|w_j-w_{j,\theta,g_j}^{\mathrm{ord}}|_0^2\,dV_{g_j}\,d\tau \\
      & > \frac12\theta^{2\beta}.
    \end{aligned}
  \]
  By the strong convergence in~\eqref{eq:strong-convergence} and the uniform
  convergence of the volume densities, we obtain
  {\postdisplaypenalty=10000
    \[
      \frac1{\theta^2\operatorname{Vol}(B_\theta)} \int_{-\theta^2}^0\!\!\int_{B_\theta}|w
        -w_\theta^{\mathrm{ord}}|_0^2\,dy\,d\tau \ge \frac12\theta^{2\beta}.
    \]
  }
  This contradicts the choice of $\theta$.
\end{proof}

We iterate the estimate as in~\cite[Lemma 9]{GG}, keeping the radius term at each
step. Under the assumptions of Lemma~\ref{lem:excess}, it follows
from~\eqref{eq:excess} and the choice of $\theta$ that
\[
  \begin{aligned}
    \Phi(z_0,\theta\rho)+(\theta\rho)^{2\alpha}
    & \le \frac12\theta^{2\beta}\big(\Phi(z_0,\rho)+\rho^{2\alpha}\big)
       +\theta^{2\alpha}\rho^{2\alpha} \\
    & \le \frac12\theta^{2\beta}\big(\Phi(z_0,\rho)+\rho^{2\alpha}\big)
       +\frac12\theta^{2\beta}\rho^{2\alpha} \\
    & \le \theta^{2\beta}\big(\Phi(z_0,\rho)+\rho^{2\alpha}\big) < \epsilon_*.
  \end{aligned}
\]
This allows us to iterate the estimate over the smaller radii
$\rho_k=\theta^k\rho$, which yields
\[
  \begin{aligned}
    \Phi(z_0,\rho_k)
    & \le \Phi(z_0,\rho_k)+\rho_k^{2\alpha} \\
    & \le \theta^{2k\beta}\big(\Phi(z_0,\rho)+\rho^{2\alpha}\big)
       = \left(\frac{\rho_k}{\rho}\right)^{2\beta}\big(\Phi(z_0,\rho)+\rho^{2\alpha}\big).
  \end{aligned}
\]
For $0<\varrho\le\rho$, choose $k$ such that
$\theta^{k+1}\rho<\varrho\le\theta^k\rho$. By the minimizing property of the mean
and the preceding estimate, we obtain
\begin{equation}\label{eq:iterated}
  \begin{aligned}
    \Phi(z_0,\varrho)
    & = \frac1{|Q_\varrho(z_0)|_g}\int_{Q_\varrho(z_0)} |F
       -F_{\varrho,g}^{\mathrm{ord}}(z_0)|_0^2\,dV_g\,dt \\
    & \le \frac1{|Q_\varrho(z_0)|_g}\int_{Q_\varrho(z_0)} |F
       -F_{\rho_k,g}^{\mathrm{ord}}(z_0)|_0^2\,dV_g\,dt \\
    & \le \frac{|Q_{\rho_k}(z_0)|_g}{|Q_\varrho(z_0)|_g}\Phi(z_0,\rho_k)
       \le C_\theta\left(\frac{\varrho}{\rho}\right)^{2\beta} \big(\Phi(z_0,\rho)
       +\rho^{2\alpha}\big).
  \end{aligned}
\end{equation}

To apply~\eqref{eq:iterated}, we must verify the smallness hypothesis of
Lemma~\ref{lem:excess} at some radius about each point. It is essential to bound
these radii from below independently of the center.

\Needspace{5\baselineskip}

\begin{theorem}\label{thm:holder}
  Let $A(t)$ be a smooth solution of the approximate Yang--Mills flow. Suppose
  $F_a,a$ and $s$ are uniformly bounded in $U'\times[0,T_{\max})$ as in
  Section~\ref{sec:gauges}. Fix $0<\beta<1$ and $0<t_1<T_{\max}$. Then there exists
  a finite constant $C$ such that
  {\postdisplaypenalty=10000
    \begin{equation}\label{eq:holder}
      |F(x,t)-F(y,t')|_0 \le C\big(|x-y|+|t-t'|^{1/2}\big)^\beta
    \end{equation}
  }
  for all $(x,t),(y,t')\in B_{r/2}(x_*)\times(t_1,T_{\max})$.
\end{theorem}

\begin{proof}
  As in Lemma~\ref{lem:bochner}, using $|\nabla F|^2\le2|\nabla_a F|^2+C|a|^2|F|^2$
  in~\eqref{eq:bochner-ineq}, we have constants $\nu_0,C_B>0$ such that
  \[
    \frac{\partial}{\partial t}|F|_g^2-\operatorname{div}_g(B\nabla_g|F|_g^2)
      +\nu_0|\nabla F|_g^2 \le C_B
  \]
  in $U'\times[0,T_{\max})$, where
  $B_{ki}=(1+\varepsilon|F|^{p-2})\delta_{ki}
    +\varepsilon(p-2)|F|^{p-4}\sum_j\langle F_{ij},F_{kj}\rangle$
  in an orthonormal frame. In particular
  $I\le B\le(1+\varepsilon(p-1)K_\varepsilon^{p-2})I$.

  Fix $z_0=(x_0,t_0)$ in the stated region and choose $\beta<\alpha<1$. Take a
  fixed dilation factor $\mathfrak a\ge8$ and choose $\rho_0>0$ so small that
  $2\mathfrak a\rho_0<\min\{r/2,\sqrt{t_1},1\}$ and
  $(\rho_0/2)^{2\alpha}\le\epsilon_*/4$. Here $\epsilon_*$ is the constant in
  Lemma~\ref{lem:excess}. Define $\psi(x,t)=|F(x,t)|_g^2+(C_B+\nu_0)(t_0-t)$. It
  follows that
  \begin{equation}\label{eq:entropy}
    \begin{gathered}
      \frac{\partial\psi}{\partial t}-\operatorname{div}_g(B\nabla_g\psi)
        +\nu_0(|\nabla F|_g^2+1) \le 0, \\
      0 \le \psi \le K_\varepsilon^2+(C_B+\nu_0)\rho_0^2 \quad\text{in }Q_{\rho_0}(z_0).
    \end{gathered}
  \end{equation}

  We adapt the argument of Trokhimtchouk~\cite[Lemma 4.2]{Trokh} to obtain a
  uniform lower bound for the starting radius using only backward cylinders. The
  decrease in the supremum of $\psi$ controls the normalized integral of
  $\nu_0(|\nabla F|_g^2+1)$ over an earlier interior cylinder. We use higher
  integrability to estimate the integral over the remaining boundary layer. By
  Corollary~\ref{cor:gehring}, for every $0<\rho\le\rho_0$ we have
  \begin{equation}\label{eq:higher-integrability}
    \begin{aligned}
      & \left[\frac1{\rho^2\operatorname{Vol}_g(B_\rho)} \int_{Q_\rho}(|\nabla F|^2
         +1)^{1+\delta}\,dV_g\,dt\right]^{1/(1+\delta)} \\
      & \qquad \le \frac C{(\mathfrak a\rho)^2\operatorname{Vol}_g(B_{\mathfrak a\rho})}
         \int_{Q_{\mathfrak a\rho}}(|\nabla F|^2+1)\,dV_g\,dt.
    \end{aligned}
  \end{equation}
  Let $0<\sigma\le\min\{1/8,1/(2\mathfrak a)\}$. We define
  \[
    \rho_i = \sigma^i\rho_0,\qquad Q_i = Q_{\rho_i}(z_0),
      \qquad M_i = \operatorname*{ess\,sup}_{Q_i}\psi.
  \]
  Then $M_i$ is nonincreasing, nonnegative and bounded above by
  $K_\varepsilon^2+(C_B+\nu_0)\rho_0^2$. Set
  \[
    Q_i' = B_{\sqrt{1-8\sigma^2}\rho_i}(x_0)
      \times (t_0-\rho_i^2+4\sigma^2\rho_i^2,\,t_0-4\sigma^2\rho_i^2).
  \]
  For $(y,s)\in Q_i'$ and $(x,t)\in Q_{i+1}$ we have, in the coordinate ball,
  \[
    \begin{gathered}
      3\sigma^2\rho_i^2 < t-s < \rho_i^2, \\
      \operatorname{dist}(y,\partial B_{\rho_i}(x_0)) \ge (1-\sqrt{1-8\sigma^2})\rho_i
        \ge 4\sigma^2\rho_i,\qquad \operatorname{dist}(x,\partial B_{\rho_i}(x_0))
        \ge (1-\sigma)\rho_i.
    \end{gathered}
  \]

  \Needspace{8\baselineskip}
  Let $k_i(t,x;s,y)$ be the Dirichlet heat kernel on $B_{\rho_i}(x_0)$ with respect
  to $dV_g(y)$ for the operator
  $\frac{\partial}{\partial t}-\operatorname{div}_g(B\nabla_g)$. After rescaling to
  the unit ball, we apply Aronson's interior lower bound~\cite[Theorem 8,
  p.~670]{Aronson} on a fixed number of equal time intervals and use the kernel
  composition law. Thus there is a constant $c_\sigma>0$, independent of $i$ and
  $z_0$, such that
  \begin{equation}\label{eq:kernel}
    k_i(t,x;s,y) \ge c_\sigma\rho_i^{-n}
  \end{equation}
  for $(y,s)\in Q_i'$ and $(x,t)\in Q_{i+1}$.

  The function $M_i-\psi$ is nonnegative in $Q_i$ and, by~\eqref{eq:entropy},
  satisfies
  \[
    \frac{\partial}{\partial t}(M_i-\psi) -\operatorname{div}_g(B\nabla_g(M_i-\psi))
      \ge \nu_0(|\nabla F|_g^2+1).
  \]
  Each closed cylinder lies strictly before $T_{\max}$, so the source is bounded
  there, with a bound that may depend on the cylinder. Compare $M_i-\psi$ with the
  solution with zero initial and lateral boundary data and source
  $\mathbf{1}_{Q_i'}\nu_0(|\nabla F|_g^2+1)$. Every source time precedes every
  target time. The parabolic comparison principle and~\eqref{eq:kernel} yield, for
  $(x,t)\in Q_{i+1}$,
  \[
    M_i-\psi(x,t)
      \ge c_\sigma\rho_i^{-n} \int_{t_0-\rho_i^2+4\sigma^2\rho_i^2}^{t_0-4\sigma^2\rho_i^2}
      \int_{B_{\sqrt{1-8\sigma^2}\rho_i}(x_0)}\nu_0(|\nabla F|_g^2+1)\,dV_g\,ds.
  \]
  Taking the essential infimum over $Q_{i+1}$, we get
  \begin{equation}\label{eq:core}
    \rho_i^{-n}\int_{Q_i'}\nu_0(|\nabla F|_g^2+1)\,dV_g\,dt \le c_\sigma^{-1}(M_i-M_{i+1}).
  \end{equation}
  Denote the boundary layer
  \[
    \mathcal S_i = Q_i\setminus \left[B_{\sqrt{1-8\sigma^2}\rho_i}(x_0)
      \times(t_0-\rho_i^2+4\sigma^2\rho_i^2,\,t_0-4\sigma^2\rho_i^2)\right].
  \]
  The Euclidean relative volume omitted is $1-(1-8\sigma^2)^{1+n/2}$, so
  $|\mathcal S_i|_g\le C\sigma^2\rho_i^{n+2}$. It is here that the gain $\delta>0$
  in Corollary~\ref{cor:gehring} is needed. Hölder's inequality,
  \eqref{eq:higher-integrability} and Corollary~\ref{cor:normalized} at radius
  $\mathfrak a\rho_i$ give us
  \begin{equation}\label{eq:shell}
    \begin{aligned}
      & \rho_i^{-n}\int_{\mathcal S_i}\nu_0(|\nabla F|_g^2+1)\,dV_g\,dt \\
      & \le \nu_0\rho_i^{-n}|\mathcal S_i|_g^{\delta/(1+\delta)}
         \left(\int_{Q_i}(|\nabla F|_g^2+1)^{1+\delta}\,dV_g\,dt\right)^{1/(1+\delta)} \\
      & \le C\nu_0\sigma^{2\delta/(1+\delta)}\rho_i^2
         \frac1{(\mathfrak a\rho_i)^2\operatorname{Vol}_g(B_{\mathfrak a\rho_i})}
         \int_{Q_{\mathfrak a\rho_i}(z_0)}(|\nabla F|_g^2+1)\,dV_g\,dt \\
      & \le C\nu_0 C_{\mathrm{energy}}\sigma^{2\delta/(1+\delta)}.
    \end{aligned}
  \end{equation}
  We claim that for every $\eta>0$ there exists a radius $\rho_i$, bounded below
  independently of the center, such that
  \begin{equation}\label{eq:small-dissipation}
    \rho_i^{-n}\int_{t_0-\rho_i^2}^{t_0}\!\!\int_{B_{\rho_i}(x_0)} \nu_0(|\nabla F|_g^2
      +1)\,dV_g\,dt \le \eta.
  \end{equation}
  For a given $\eta>0$, we choose $\sigma$ sufficiently small so that
  \begin{equation}\label{eq:choose-scale}
    C\nu_0 C_{\mathrm{energy}}\sigma^{2\delta/(1+\delta)} \le \frac\eta2,
      \qquad 0 < \sigma \le \min\left\{\frac18,\frac1{2\mathfrak a}\right\}.
  \end{equation}
  With $\sigma$ fixed, we choose an integer $N$ satisfying
  \begin{equation}\label{eq:choose-N}
    N > \frac{2\big[K_\varepsilon^2+(C_B+\nu_0)\rho_0^2\big]}{c_\sigma\eta}.
  \end{equation}
  For a contradiction, suppose that
  \[
    \rho_i^{-n}\int_{Q_i}\nu_0(|\nabla F|_g^2+1)\,dV_g\,dt > \eta
      \quad\text{for every }i = 0,\ldots,N-1.
  \]
  It follows from~\eqref{eq:shell} and~\eqref{eq:choose-scale} that the normalized
  integral over $Q_i'$ is greater than $\eta/2$. By~\eqref{eq:core},
  \[
    M_i-M_{i+1} > \frac{c_\sigma\eta}2\qquad(i = 0,\ldots,N-1).
  \]
  Summing and using~\eqref{eq:choose-N} gives us
  \[
    M_0-M_N > \frac{Nc_\sigma\eta}2 > K_\varepsilon^2+(C_B+\nu_0)\rho_0^2.
  \]
  This contradicts $M_0-M_N\le M_0\le K_\varepsilon^2+(C_B+\nu_0)\rho_0^2$, since
  $M_N\ge0$. Consequently, some $i\in\{0,\ldots,N-1\}$ satisfies
  \[
    \begin{gathered}
      \rho_i^{-n}\int_{t_0-\rho_i^2}^{t_0}\!\!\int_{B_{\rho_i}(x_0)} \nu_0(|\nabla F|_g^2
        +1)\,dV_g\,dt \le \eta, \\
      \rho_i = \sigma^i\rho_0 \ge \sigma^N\rho_0 > 0.
    \end{gathered}
  \]

  We now apply~\eqref{eq:small-dissipation} with
  $0<\eta\le\nu_0\epsilon_*/(4C_{\mathrm P})$, where $C_{\mathrm P}$ is the
  constant in the parabolic Poincaré inequality~\eqref{eq:poincare}, enlarged to
  include the volume comparisons below. We have
  \begin{equation}\label{eq:small-oscillation}
    \Phi\left(z_0,\frac{\rho_i}2\right)
      \le C_{\mathrm P}\rho_i^{-n}\int_{Q_i}(|\nabla F|_g^2+1)\,dV_g\,dt
      \le \frac{C_{\mathrm P}}{\nu_0}\eta \le \frac{\epsilon_*}{4}.
  \end{equation}
  Indeed, we write
  \[
    F_{\rho_i/2,g}^{\mathrm{ord}}(z_0)
      = \frac4{\rho_i^2\operatorname{Vol}_g(B_{\rho_i/2})} \int_{t_0-\rho_i^2/4}^{t_0}\!\!
      \int_{B_{\rho_i/2}(x_0)}F(x,t)\,dV_g(x)\,dt.
  \]
  Comparing the minimizing average $F_{\rho_i/2,g}^{\mathrm{ord}}(z_0)$ with the
  weighted constant $V_{\rho_i}$ on the larger cylinder and
  using~\eqref{eq:poincare}, we get
  \[
    \begin{aligned}
      \Phi\left(z_0,\frac{\rho_i}2\right)
      & = \frac1{|Q_{\rho_i/2}|_g}\int_{Q_{\rho_i/2}}|F
         -F_{\rho_i/2,g}^{\mathrm{ord}}(z_0)|_0^2\,dV_g\,dt \\
      & \le \frac C{|Q_{\rho_i}|_g}\int_{Q_{\rho_i}}|F-V_{\rho_i}|_0^2\,dV_g\,dt \\
      & \le \frac{C\rho_i^2}{|Q_{\rho_i}|_g}\int_{Q_{\rho_i}}(|\nabla F|_g^2+1)\,dV_g\,dt
         \le \frac{C_{\mathrm P}}{\nu_0}\eta.
    \end{aligned}
  \]
  The choices of $\eta$ and $\rho_0$ ensure that
  \[
    \eta \le \frac{\nu_0\epsilon_*}{4C_{\mathrm P}},
      \qquad \left(\frac{\rho_0}2\right)^{2\alpha} \le \frac{\epsilon_*}4.
  \]
  Thus~\eqref{eq:small-oscillation} gives the smallness condition of
  Lemma~\ref{lem:excess} at the starting radius $\rho_{x_0,t_0}=\rho_i/2$, with
  \begin{equation}\label{eq:starting-radius}
    \begin{gathered}
      \Phi(z_0,\rho_{x_0,t_0})+\rho_{x_0,t_0}^{2\alpha} \le \epsilon_*/2 < \epsilon_*, \\
      \tfrac12\sigma^N\rho_0 \le \rho_{x_0,t_0} \le \rho_0/2.
    \end{gathered}
  \end{equation}

  Set $\rho_*=\frac12\sigma^N\rho_0>0$. Applying~\eqref{eq:iterated}
  and~\eqref{eq:starting-radius} gives us
  \begin{equation}\label{eq:decay-at-all-radii}
    \Phi(z_0,\rho) \le C_\theta\epsilon_*\rho_*^{-2\beta}\rho^{2\beta}
      \qquad(0 < \rho \le \rho_*).
  \end{equation}
  As in Campanato~\cite[Section 3]{Camp}, we now use the characterization of Hölder
  continuity by mean oscillation~\cite{DaPrato}. We give the argument for backward
  cylinders to make clear that the constant is independent of $t_0$. For
  $0<\rho\le\rho_*$, we distinguish the average $F_{\rho,g}^{\mathrm{ord}}(z)$ with
  respect to $dV_g\,dt$ from the average with respect to $dx\,dt$, given by
  \[
    F_\rho^{\mathrm{ord}}(z) = \frac1{|Q_\rho(z)|}\int_{Q_\rho(z)}F\,dx\,dt.
  \]
  The volume density is bounded above and below, and the coordinate average
  minimizes the squared component error for $dx\,dt$. Cauchy--Schwarz
  and~\eqref{eq:decay-at-all-radii} give us
  \begin{equation}\label{eq:successive-averages}
    \begin{aligned}
      |F_{\rho/2}^{\mathrm{ord}}(z)-F_\rho^{\mathrm{ord}}(z)|_0
      & \le C\left[\frac1{|Q_\rho(z)|}\int_{Q_\rho(z)} |F
         -F_\rho^{\mathrm{ord}}(z)|_0^2\,dx\,dt\right]^{1/2} \\
      & \le C\Phi(z,\rho)^{1/2} \le C\rho^\beta.
    \end{aligned}
  \end{equation}
  Applying~\eqref{eq:successive-averages} at each radius $2^{-j}\rho$ gives
  \[
    \begin{aligned}
      |F_{2^{-k}\rho}^{\mathrm{ord}}(z)-F_\rho^{\mathrm{ord}}(z)|_0
      & \le \sum_{j = 0}^{k-1} |F_{2^{-(j+1)}\rho}^{\mathrm{ord}}(z)
         -F_{2^{-j}\rho}^{\mathrm{ord}}(z)|_0 \\
      & \le C\rho^\beta\sum_{j = 0}^{k-1}2^{-j\beta} \le \frac C{1-2^{-\beta}}\rho^\beta.
    \end{aligned}
  \]
  Since $F$ is continuous at $z$, the averages $F_{2^{-k}\rho}^{\mathrm{ord}}(z)$
  converge to $F(z)$ as $k\rightarrow\infty$. Taking the limit yields
  \begin{equation}\label{eq:point-to-average}
    |F(z)-F_\rho^{\mathrm{ord}}(z)|_0 \le \frac C{1-2^{-\beta}}\rho^\beta.
  \end{equation}

  Let $z=(x,t)$ and $z'=(y,t')$ with $t\ge t'$ and set
  $d=\max\{|x-y|,|t-t'|^{1/2}\}$. For $0<2d\le\rho_*$, both $Q_d(z)$ and $Q_d(z')$
  are contained in $Q_{2d}(z)$, since $t'-d^2\ge t-2d^2$. Comparing both averages
  with $F_{2d}^{\mathrm{ord}}(z)$ as in~\eqref{eq:successive-averages}, we get
  \[
    |F_d^{\mathrm{ord}}(z)-F_{2d}^{\mathrm{ord}}(z)|_0+ |F_d^{\mathrm{ord}}(z')
      -F_{2d}^{\mathrm{ord}}(z)|_0 \le C\Phi(z,2d)^{1/2} \le Cd^\beta.
  \]
  Together with~\eqref{eq:point-to-average} at $z$ and $z'$, this
  proves~\eqref{eq:holder}. The case $2d>\rho_*$ follows from the uniform curvature
  bound.
\end{proof}

\papersubsection{higher}{Global existence of the approximate flow}
We recall the equations
\[
  \frac{\partial F}{\partial t}+dd_g^*\big[(1+\varepsilon|F|^{p-2})F\big] = d\mathsf{P}
    +\mathsf{Q},\qquad dF = -[a\wedge F]
\]
in $U'\times[0,T_{\max})$. Let $\mu>0$ be a constant to be specified. Adding
$\mu d_g^*dF$ to both sides of the first equation and using the second yields
\begin{equation}\label{eq:curvature-system}
  \frac{\partial F}{\partial t}+dd_g^*\big[(1+\varepsilon|F|^{p-2})F\big]+\mu d_g^*dF
    = d\mathsf{P}+\mathsf{Q}-\mu d_g^*[a\wedge F].
\end{equation}

For clarity, let $Z$ be a two-form and $X=(X_1,\ldots,X_n)$ an array of two-forms.
For $Z=F(x,t)$ and $X=\frac{\partial F}{\partial x}(x,t)$, we have
$(X_\ell)_{ij}=\frac{\partial F_{ij}}{\partial x^\ell}(x,t)$. We define the
operator
\[
  \begin{aligned}
    (\mathcal L^k(x,Z,X))_{ij}
    & = {}\delta_i^k\sum_{\ell,h = 1}^n g^{\ell h}
       \left[(1+\varepsilon|Z|_g^{p-2})(X_\ell)_{hj}
       +\varepsilon(p-2)|Z|_g^{p-4}\langle Z,X_\ell\rangle_g Z_{hj}\right] \\
    & \quad-\delta_j^k\sum_{\ell,h = 1}^n g^{\ell h}
       \left[(1+\varepsilon|Z|_g^{p-2})(X_\ell)_{hi}
       +\varepsilon(p-2)|Z|_g^{p-4}\langle Z,X_\ell\rangle_g Z_{hi}\right] \\
    & \quad+\mu\sum_{\ell = 1}^n g^{k\ell} \left[(X_\ell)_{ij}+(X_i)_{j\ell}
       +(X_j)_{\ell i}\right].
  \end{aligned}
\]
Since $\mathcal L^k$ is linear in $X$, we define its coefficient blocks
$A^{k\ell}_{ij,uv}(x,Z)\in\operatorname{End}(\mathfrak g)$ by
\[
  (\mathcal L^k(x,Z,X))_{ij}
    = \sum_{\ell = 1}^n\sum_{u < v} A^{k\ell}_{ij,uv}(x,Z)(X_\ell)_{uv}.
\]
For $\mu=1+\Lambda^2/2$, the coefficients $A^{k\ell}$ satisfy the uniform
Legendre--Hadamard condition
\begin{equation}\label{eq:parabolicity}
  \sum_{k,\ell = 1}^n\xi_k\xi_\ell\langle A^{k\ell}(x,F)\eta,\eta\rangle_g
    \ge c|\xi|_g^2|\eta|_g^2
\end{equation}
for every $\xi\in T_x^*M$ and $\eta\in\Lambda^2T_x^*M\otimes\mathfrak g$.

For the lower order terms, we denote
\[
  \begin{aligned}
    (C_\ell(x,Z))_{ij}
    & = \sum_h\big(\Gamma_{\ell i}^h Z_{hj}+\Gamma_{\ell j}^h Z_{ih}\big), \\
    (\nabla_\ell F)_{ij}
    & = \frac{\partial F_{ij}}{\partial x^\ell}-(C_\ell(x,F))_{ij}, \\
    (T_gW)_{ij}
    & = \sum_{k,\ell} \big(\Gamma^\ell_{k\ell}W^k_{ij} -\Gamma^\ell_{ki}W^k_{\ell j}
       -\Gamma^\ell_{kj}W^k_{i\ell}\big), \\
    \mathcal B_{kij}
    & = [a_k,F_{ij}]+[a_i,F_{jk}]+[a_j,F_{ki}],
       \qquad \mathcal B^k_{ij} = \sum_\ell g^{k\ell}\mathcal B_{\ell ij}.
  \end{aligned}
\]
With this notation, we can write~\eqref{eq:curvature-system} as
\begin{equation}\label{eq:system}
  \begin{gathered}
    \frac{\partial F_{ij}}{\partial t}
      -\sum_{k,\ell}\frac{\partial}{\partial x^k}
      \left[\sum_{u < v} A^{k\ell}_{ij,uv}(x,F)\frac{\partial F_{uv}}{\partial x^\ell}\right]
      = \sum_k\frac{\partial G^k_{ij}}{\partial x^k}+G^0_{ij}, \\
    \begin{aligned}
      G^k_{ij} & = \delta_i^k\mathsf{P}_j-\delta_j^k\mathsf{P}_i+\mu\mathcal B^k_{ij}
                  -(\mathcal L^k(x,F,C(x,F)))_{ij}, \\
      G^0_{ij} & = \mathsf{Q}_{ij}+(T_g\mathcal L(x,F,\nabla F))_{ij}+\mu(T_g\mathcal B)_{ij},
    \end{aligned}
  \end{gathered}
\end{equation}
where $\mathsf{P}$ and $\mathsf{Q}$ are as in~\eqref{eq:local-equations}. In fact
$\nabla_k W^k=\frac{\partial W^k}{\partial x^k}+T_gW$, and metric compatibility
gives $\nabla_\ell J_{\varepsilon,p}(F)=H_F(\nabla_\ell F)$, where
$H_F=DJ_{\varepsilon,p}(F)$. In particular,
\begin{equation}\label{eq:coefficient-bounds}
  |A^{k\ell}_{ij,uv}|+|G^k_{ij}| \le C,
    \qquad |G^0| \le C\left(1+\left|\frac{\partial F}{\partial x}\right|\right).
\end{equation}
Choose $0<L<r/2$ and $t_1<t_b<T\le T_{\max}$. Since the chart is normal at $x_*$,
we have
\[
  \operatorname{dist}_g\big(\overline{B_L(x_*)},M\setminus B_{r/2}(x_*)\big) \ge r/2-L > 0.
\]

We will work in $B_L(x_*)\times(t_b,T)$. The following estimate also applies when
$T=\infty$.

\Needspace{5\baselineskip}
\begin{lemma}\label{lem:spatial}
  For every $0<L'<L$, $t_b<t_b'<T$, $0<\alpha<1$ and integer $j\ge0$, we have
  {\postdisplaypenalty=10000
    \[
      \sup_{t_b' < t < T}\left( \|F(t)\|_{C^{j,\alpha}(B_{L'})}
        +\|a(t)\|_{C^{j+1,\alpha}(B_{L'})} +\|s(t)\|_{C^{j+1,\alpha}(B_{L'})}\right) \le C_j,
    \]
  }
  where $C_j$ is independent of the upper time of the interval.
\end{lemma}

\begin{proof}
  We have the second-order elliptic system
  \[
    (dd_g^*+d_g^*d)a = d_g^*(F-a\wedge a).
  \]

  Suppose the spatial $C^{j,\alpha}$ bounds for $F,a,s$ have already been obtained
  on an interior ball. Products preserve $C^{j,\alpha}$, so $F-a\wedge a$ has a
  uniform $C^{j,\alpha}$ norm there. The right-hand side is a first derivative of
  this controlled tensor. The interior Schauder estimate yields a uniform
  $C^{j+1,\alpha}$ bound for $a$ on smaller balls. This allows us to use an
  induction argument similar to~\cite{CCH}. For a source $f_0$ already controlled
  in spatial $C^\alpha$, set, on an interior coordinate box,
  \[
    \begin{gathered}
      H^1(x,t) = \int_{x_*^1}^{x^1} f_0(\xi,x^2,\ldots,x^n,t)\,d\xi,\qquad H^k(x,t) = 0
        \quad(2 \le k \le n), \\
      \sum_{k = 1}^n\frac{\partial H^k}{\partial x^k} = f_0.
    \end{gathered}
  \]
  Here $x_*^1$ is the first coordinate of the center of the box. This preserves
  spatial $C^\alpha$ control. For a merely bounded source we use the
  undifferentiated term in the parabolic estimate below.

  We recall the equations
  \[
    \frac{\partial a}{\partial t} = -d_g^*\big[(1+\varepsilon|F|^{p-2})F\big]+\mathsf{P}
      +ds+[a,s], \qquad d_g^*ds = -d_g^*(\mathsf{P}+[a,s]),\qquad [a,s]_j = [a_j,s].
  \]
  The second equation is an elliptic system for $s$ with scalar principal part.
  Applying $d_g^*$ to the first equation and using the Coulomb gauge condition
  $d_g^*a=0$ and $(d_g^*)^2=0$, we obtain
  \[
    d_g^*ds = -d_g^*(\mathsf{P}+[a,s]).
  \]
  At induction order $j$, $\mathsf{P}+[a,s]$ has a spatial $C^{j,\alpha}$ bound
  because $F,a,s$ have these bounds. The same Schauder estimate yields a uniform
  $C^{j+1,\alpha}$ bound for $s$ on smaller balls. We will prove that
  \[
    \sup_{t_b' < t < T}\big(\|a(t)\|_{C^{j+1,\alpha}(B_{L'})}
      +\|s(t)\|_{C^{j+1,\alpha}(B_{L'})}\big) \le C_j, \qquad L' < L,\quad t_b' > t_b,
  \]
  for all $j$. For $j=0$, Theorem~\ref{thm:holder} supplies the bound for $F$ with
  $\beta=\alpha$. For $a,s$, use~\eqref{eq:a-bound}, \eqref{eq:temporal-interior},
  \eqref{eq:s-bound} and the spatial $W^{1,q}$ estimates with $q>n/(1-\alpha)$.

  Let $I=(I_1,\ldots,I_n)$ be a spatial multi-index. We write
  \[
    \frac{\partial^{|I|}}{\partial x^I}
      = \left(\frac{\partial}{\partial x^1}\right)^{I_1} \cdots
      \left(\frac{\partial}{\partial x^n}\right)^{I_n}.
  \]
  Suppose $|I|=j$. Differentiating~\eqref{eq:system} yields
  \[
    \begin{aligned}
      & \frac{\partial^{|I|+1}F_{i j'}}{\partial t\,\partial x^I}
         -\sum_{k,\ell = 1}^n\frac{\partial}{\partial x^k}
         \left[\sum_{u < v}A^{k\ell}_{i j',uv}(x,F)
         \frac{\partial^{|I|+1}F_{uv}}{\partial x^\ell\,\partial x^I}\right] \\
      & \quad = \sum_{k = 1}^n\frac{\partial^{|I|+1}G^k_{i j'}}{\partial x^k\,\partial x^I}
         +\frac{\partial^{|I|}G^0_{i j'}}{\partial x^I} \\
      & \qquad+\sum_{k = 1}^n\frac{\partial}{\partial x^k}
         \left[ \sum_{0 < J \le I}\binom{I}{J} \sum_{\ell = 1}^n\sum_{u < v}
         \frac{\partial^{|J|}}{\partial x^J}\bigl(A^{k\ell}_{i j',uv}(x,F)\bigr)
         \frac{\partial^{|I-J|+1}F_{uv}}{\partial x^\ell\,\partial x^{I-J}}\right].
    \end{aligned}
  \]
  The terms on the right inside the divergence involve derivatives of $F$ of order
  at most $|I|$, since $|I-J|+1\le|I|$ for $J\ne0$. The terms in $G^0$ are affine
  in the first derivatives of $F$. From~\eqref{eq:coefficient-bounds} and the
  induction hypothesis we have
  \[
    \begin{gathered}
      \frac{\partial^{|I|}G^0_{i j'}}{\partial x^I}
        = \sum_{\ell = 1}^n\sum_{u < v}B^\ell_{i j',uv}(x,t)
        \frac{\partial^{|I|+1}F_{uv}}{\partial x^\ell\,\partial x^I}+f_{I,i j'}(x,t), \\
      |B^\ell_{i j',uv}|+|f_{I,i j'}| \le C_j.
    \end{gathered}
  \]
  Moreover, we have
  \[
    \frac{\partial^{|I|}}{\partial x^I}[s,F_{i j'}]
      = \sum_{J \le I}\binom{I}{J}
      \left[\frac{\partial^{|J|}s}{\partial x^J},
      \frac{\partial^{|I-J|}F_{i j'}}{\partial x^{I-J}}\right].
  \]
  Choose an intermediate cylinder $B_b(x_c)\times(t_c,T']$, where $T'<T$, whose
  spatial closure and bottom time lie inside the region with the induction bounds.
  The constants below are independent of $T'$. Define
  \[
    \begin{aligned}
      d(x,t)
      & = \min\{b-|x-x_c|,\sqrt{t-t_c},1\}, \\
      \mathcal N_I(T')
      & = \sup_{B_b(x_c)\times(t_c,T']}d(x,t)
         \left(\sum_{k = 1}^n\sum_{i < j'}\left|
         \frac{\partial^{|I|+1}F_{i j'}}{\partial x^k\,\partial x^I}(x,t)\right|^2\right)^{1/2}.
    \end{aligned}
  \]
  For each $T'<T$, this number is finite because the solution is smooth on the
  compact closure of an enclosing cylinder before $T$. At a point $(x,t)$, put
  $\varrho=d(x,t)/8$. The cylinder $Q_{2\varrho}(x,t)$ lies inside the intermediate
  cylinder. Its spatial distance from the lateral boundary is at least $3d(x,t)/4$,
  and its bottom time exceeds $t_c$. In particular,
  \[
    d(y,\tau) \ge \tfrac12 d(x,t)\quad\text{for }(y,\tau)\in Q_{2\varrho}(x,t),
      \qquad \varrho\left\|\frac{\partial^{|I|+1}F}{\partial x\,\partial x^I}\right
      \|_{L^\infty(Q_{2\varrho}(x,t))} \le C\mathcal N_I(T').
  \]
  Rescale this cylinder by $y=(x'-x)/\varrho$ and $\sigma=(t'-t)/\varrho^2$. The
  rescaled unknown is
  $\frac{\partial^{|I|}F}{\partial x^I}(x+\varrho y,t+\varrho^2\sigma)$. Its first
  spatial derivative gains a factor $\varrho$. A divergence source gains a factor
  $\varrho$, and an undifferentiated source gains a factor $\varrho^2$. Therefore
  the undifferentiated source supremum is bounded by
  \[
    C_j\varrho^2+C_j\varrho^2\left\|\frac{\partial^{|I|+1}F}{\partial x\,\partial x^I}\right
      \|_{L^\infty(Q_{2\varrho}(x,t))} \le C_j\varrho^2+C_j\varrho\mathcal N_I(T').
  \]
  The spatial Hölder seminorm of a rescaled divergence source has the additional
  factor $\varrho^\alpha$. The rescaled leading coefficients remain uniformly
  elliptic and have uniformly bounded spatial Hölder norms. In a smooth orthonormal
  frame of two-forms, \eqref{eq:parabolicity} holds with respect to the Euclidean
  inner product. Derivatives of the frame contribute only lower-order terms
  satisfying the preceding bounds. Applying the second-order case
  of~\cite[Proposition 4.1]{DZ} and scaling back, we obtain
  \[
    \sup_{t-\varrho^2 < \tau \le t}
      \left[\frac{\partial^{|I|+1}F}{\partial x\,\partial x^I}(\cdot,
      \tau)\right]_{C^{0,\alpha}(B_\varrho(x))}
      \le C_j\varrho^{-1-\alpha}\big(1+\mathcal N_I(T')\big).
  \]

  Let $h=\kappa\varrho$ with $0<\kappa<1/2$. Integrate the derivative of
  $\frac{\partial^{|I|}F_{i j'}}{\partial x^I}$ along the segment from $x$ to
  $x+he_k$, then subtract its value at $x$. This gives
  \[
    \begin{aligned}
      \left|\frac{\partial^{|I|+1}F_{i j'}}{\partial x^k\,\partial x^I}(x,t)\right|
      & \le \frac2h\left\|\frac{\partial^{|I|}F_{i j'}}{\partial x^I}(\cdot,t)\right
         \|_{L^\infty(B_\varrho(x))} \\
      & \quad+h^\alpha
         \left[\frac{\partial^{|I|+1}F_{i j'}}{\partial x^k\,\partial x^I}(\cdot,
         t)\right]_{C^{0,\alpha}(B_\varrho(x))}.
    \end{aligned}
  \]
  Multiply by $d(x,t)=8\varrho$, use the preceding Schauder bound and the induction
  bound for $\frac{\partial^{|I|}F}{\partial x^I}$, and combine the finitely many
  components. Taking the supremum gives
  \[
    \mathcal N_I(T') \le C_j\kappa^{-1}+C_j\kappa^\alpha(1+\mathcal N_I(T')).
  \]
  Choosing $\kappa>0$ sufficiently small so that $C_j\kappa^\alpha\le 1/2$, we
  obtain a bound independent of $T'$.

  Since the distance $d$ is bounded away from zero on $B_{b'}(x_c)\times(t'_c,T']$
  for $b'<b$ and $t'_c>t_c$, the spatial derivatives of $F$ of order $j+1$ are
  uniformly bounded there. Applying the same Schauder estimate on fixed-radius
  backward cylinders and letting $T'\rightarrow T$, we obtain a uniform spatial
  $C^{j+1,\alpha}$ bound for $F$ on a smaller cylinder. The case $j=0$ follows from
  Sections~\ref{sec:gauges} and~\ref{sec:holder}. Together with the elliptic
  estimates for $a$ and $s$, this completes the induction step.

  To obtain estimates of all orders on a fixed cylinder, choose $L'<L_\infty<L_0<L$
  and $t_b<t'_0<t_\infty<t'_b$, and set
  \[
    L_j = L_\infty+(L_0-L_\infty)2^{-j},\qquad t'_j = t_\infty-(t_\infty-t'_0)2^{-j}.
  \]
  Applying the preceding estimates inductively on the nested cylinders
  $B_{L_j}\times(t'_j,T)$, which all contain $B_{L'}\times(t'_b,T)$, and using the
  elliptic estimates for $a$ and $s$, we obtain, for every integer $j\ge0$,
  {\postdisplaypenalty=10000
    \[
      \sup_{t_\infty < t < T}\big(\|F(t)\|_{C^{j,\alpha}(B_{L_\infty})}
        +\|a(t)\|_{C^{j+1,\alpha}(B_{L_\infty})}
        +\|s(t)\|_{C^{j+1,\alpha}(B_{L_\infty})}\big) \le C_j.
      \qedhere
    \]
  }
\end{proof}

\begin{proof}[Proof of Theorem~\ref{thm:global}]
  Suppose that $T=T_{\max}<\infty$. By compactness of $M$, we may choose a finite
  cover by open balls and a common time $t_*<T$ such that the preceding spatial
  derivative estimates hold on each ball for $t_*\le t<T$.

  Each of these finitely many gauges is a representation of the same fixed flow.
  Label the selected regions by $\ell=1,\ldots,L$, and write
  $\epsilon_{*,F,\ell}>0$, $\rho_{*,F,\ell}>0$ and $C_{H,F,\ell}<\infty$ for their
  local excess thresholds, starting radii and Hölder constants. Finiteness of the
  cover gives
  \[
    \min_{1 \le \ell \le L}\epsilon_{*,F,\ell} > 0,
      \qquad \min_{1 \le \ell \le L}\rho_{*,F,\ell} > 0,
      \qquad \max_{1 \le \ell \le L}C_{H,F,\ell} < \infty.
  \]

  At each fixed derivative order the same finite-maximum argument applies to the
  bounds in Lemma~\ref{lem:spatial}. Thus all bounds needed below are finite and
  uniform as $t\rightarrow T$. In one of the local regions, the gauge $S$ from
  Section~\ref{sec:gauges} satisfies
  \[
    a = S^{-1}AS+S^{-1}dS,\qquad s = S^{-1}\frac{\partial S}{\partial t},
      \qquad \frac{\partial S}{\partial t} = Ss.
  \]

  Let $k(x,t)$ be the solution to
  \[
    \frac{\partial k}{\partial t} = -sk,\qquad k(x,t_*) = \operatorname{Id}.
  \]
  By standard ODE theory, $k$ is smooth for $t<T$. Its time-dependent gauge
  transformation has temporal component
  \[
    \widehat s = k^{-1}sk+k^{-1}\frac{\partial k}{\partial t} = 0,
      \qquad \widehat a = k^{-1}ak+k^{-1}dk.
  \]
  All spatial derivatives of $k$ are uniformly bounded up to $T$. Indeed, for a
  multi-index $I$, differentiating its ordinary differential equation gives
  \[
    \frac{\partial^{|I|+1}k}{\partial t\,\partial x^I}
      = -s\frac{\partial^{|I|}k}{\partial x^I}
      -\sum_{0 < J \le I}\binom{I}{J} \frac{\partial^{|J|}s}{\partial x^J}
      \frac{\partial^{|I-J|}k}{\partial x^{I-J}}.
  \]

  Since $G$ is compact and $k(t_*)=\operatorname{Id}$, induction on $|I|$ and
  Grönwall's inequality give uniform bounds for all spatial derivatives of $k$ on
  $[t_*,T)$. The differentiated equation also bounds their time derivatives, so
  each spatial derivative converges uniformly as $t\rightarrow T$. By smoothness of
  inversion on $G$, the same bounds hold for $k^{-1}$. Therefore, $\widehat a$ has
  uniform spatial derivatives of every order. We have
  \[
    \frac{\partial\widehat a}{\partial t}
      = -D_{\widehat a}^*\big[(1+\varepsilon|F_{\widehat a}|^{p-2})F_{\widehat a}\big].
  \]

  Differentiating the product $Sk$, we obtain
  \[
    \frac{\partial}{\partial t}(Sk) = Ssk-Ssk = 0,\qquad Sk = S(\cdot,t_*).
  \]

  Thus the temporal representative uses a fixed spatial gauge from the original
  connection. If $h(x)=S(x,t_*)$, then
  \[
    \widehat a = h^{-1}Ah+h^{-1}dh,\qquad A = h\widehat a h^{-1}-(dh)h^{-1}.
  \]
  Since $h$ is smooth and independent of time, the original connection coefficients
  have uniform spatial derivative bounds of all orders on smaller balls, which
  suffices for continuation. In a fixed local trivialization the curvature and the
  flow are
  \[
    \begin{aligned}
      (F_A)_{ij}
      & = \frac{\partial A_j}{\partial x^i}-\frac{\partial A_i}{\partial x^j}+[A_i,A_j], \\
      \frac{\partial A_j}{\partial t}
      & = \sum_{k,\ell = 1}^n g^{k\ell}\nabla_{A,\ell}
         \big[(1+\varepsilon|F_A|^{p-2})(F_A)_{kj}\big].
    \end{aligned}
  \]
  Since $p$ is even, the second expression depends smoothly on $x$, $A$ and its
  spatial derivatives up to order two. The preceding estimates therefore yield, for
  every integer $j\ge0$,
  \[
    \sup_{t_* \le t < T}\left\|\frac{\partial A}{\partial t}(t)\right\|_{C^j(K)} \le C_{j,K}
  \]
  on every compact subchart $K$ of the final finite covering. Integrating this
  estimate in time gives
  \[
    \|A(t)-A(t')\|_{C^j(K)} \le C_{j,K}|t-t'|,\qquad t_* \le t' < t < T.
  \]
  Thus $A(t)$ is Cauchy in $C^j(K)$ for every $j\ge0$ and hence converges locally
  in $C^\infty$ to a smooth limit $A_T$ as $t\rightarrow T$.

  Since the transition functions are independent of time, the local limits satisfy
  the same transformation law and hence define a smooth connection $A_T$ on the
  original bundle.

  The transition functions $h_\alpha^{-1}g_{\alpha\beta}h_\beta$ between the
  temporal representatives are also independent of time. Repeated differentiation
  of the flow equation yields
  \[
    \frac{\partial^j A}{\partial t^j} = \mathcal N_j(A),\qquad j \ge 1,
  \]
  where $\mathcal N_j$ is a smooth spatial differential operator of order at most
  $2j$. Since $A(t)$ converges smoothly in space to $A_T$, for every multi-index
  $I$ and integer $j\ge1$, we have
  \[
    \lim_{t \rightarrow T}\frac{\partial^{|I|+j} A}{\partial x^I\,\partial t^j}(t)
      = \frac{\partial^{|I|}}{\partial x^I}\mathcal N_j(A_T).
  \]
  By the fundamental theorem of calculus, $A$ extends smoothly up to $T$.

  Restarting the flow at $A_T$ allow us to extend the smooth solution beyond $T$,
  contradicting its maximality.
\end{proof}

\papersection{long}{Long-time convergence of the approximate Yang--Mills flow}

\papersubsection{velocity}{Estimates for the time derivative and compactness}
Let $A(t)$ be the global solution to the approximate Yang-Mills
flow~\eqref{eq:app}.

By Lemma~\ref{lem:energy}, we have
\begin{equation}\label{eq:time-diss}
  \mathrm{YM}_\varepsilon(A(t))
    +\int_s^t\left\|\frac{\partial A}{\partial\tau}(\tau)\right\|_{L^2(M)}^2\,d\tau
    = \mathrm{YM}_\varepsilon(A(s)),\qquad 0 \le s \le t.
\end{equation}
In particular, $\mathrm{YM}_\varepsilon(A(t))$ has a finite limit as
$t\rightarrow\infty$ and
\[
  \int_0^\infty\left\|\frac{\partial A}{\partial t}(t)\right\|_{L^2(M)}^2\,dt
    = \mathrm{YM}_\varepsilon(A_0)-\lim_{t \rightarrow \infty}\mathrm{YM}_\varepsilon(A(t)).
\]
For adjoint-valued one-forms $b,h$ we set
\[
  \langle\mathcal B_{F_A} b,h\rangle = \langle J_{\varepsilon,p}(F_A),[b\wedge h]\rangle.
\]
Let $H_{F_A}=DJ_{\varepsilon,p}(F_A)$, so that
\begin{equation}\label{eq:H}
  \langle H_{F_A} Z,Z\rangle = (1+\varepsilon|F_A|^{p-2})|Z|^2
    +\varepsilon(p-2)|F_A|^{p-4}\langle F_A,Z\rangle^2 \ge |Z|^2.
\end{equation}

\Needspace{5\baselineskip}
\begin{lemma}\label{lem:velocity}
  Let $A(t)$ be the global solution to the approximate Yang-Mills
  flow~\eqref{eq:app}. Then $D_A^*\frac{\partial A}{\partial t}=0$ and
  \begin{equation}\label{eq:velocity}
    \frac{\partial^2 A}{\partial t^2}
      +D_A^*\left(H_{F_A} D_A\frac{\partial A}{\partial t}\right)
      +D_A D_A^*\frac{\partial A}{\partial t}+\mathcal B_{F_A}\frac{\partial A}{\partial t} = 0.
  \end{equation}
  Moreover, for each $\tau>0$, we have
  \[
    \begin{gathered}
      \sup_{t \ge \tau}\left(\left\|\frac{\partial A}{\partial t}(t)\right\|_{L^2(M)}^2
        +\|\nabla_{A(t)}F_{A(t)}\|_{L^2(M)}^2\right)
        +\int_\tau^\infty\left\|D_A\frac{\partial A}{\partial t}(t)\right\|_{L^2(M)}^2\,dt
        \le C_\tau, \\
      \lim_{t \rightarrow \infty}\left\|\frac{\partial A}{\partial t}(t)\right\|_{L^2(M)} = 0.
    \end{gathered}
  \]
\end{lemma}

\begin{proof}
  The first variation of $\mathrm{YM}_\varepsilon$ in the direction $h$ is
  \[
    D\mathrm{YM}_\varepsilon(A)[h] = (J_{\varepsilon,p}(F_A),D_A h)_{L^2}
      = (D_A^*J_{\varepsilon,p}(F_A),h)_{L^2}.
  \]
  For each smooth adjoint-valued function $\phi$, differentiating
  $\exp(\lambda\phi)^*A$ at $\lambda=0$ gives $-\phi A+A\phi+d\phi=D_A\phi$. By
  gauge invariance,
  \[
    0 = D\mathrm{YM}_\varepsilon(A)[D_A\phi]
      = -\left(\frac{\partial A}{\partial t},D_A\phi\right)_{L^2}
      = -\left(D_A^*\frac{\partial A}{\partial t},\phi\right)_{L^2}.
  \]
  Thus $D_A^*\frac{\partial A}{\partial t}=0$. For a time-independent one-form $h$,
  using $\frac{\partial F_A}{\partial t}=D_A\frac{\partial A}{\partial t}$ and
  $\frac{\partial}{\partial t}(D_Ah)=\left[\frac{\partial A}{\partial t}\wedge h\right]$,
  we get
  \[
    \left(\frac{\partial^2 A}{\partial t^2},h\right)_{L^2}
      = -\left(H_{F_A}D_A\frac{\partial A}{\partial t},D_Ah\right)_{L^2}
      -\left(J_{\varepsilon,p}(F_A),
      \left[\frac{\partial A}{\partial t}\wedge h\right]\right)_{L^2}.
  \]
  Integration by parts and $D_AD_A^*\frac{\partial A}{\partial t}=0$
  give~\eqref{eq:velocity}.

  From Lemma~\ref{lem:curvature}, we have
  $\sup_{t\ge0}\|F_{A(t)}\|_{L^\infty(M)}\le K_\varepsilon$. We set
  $y(t)=\left\|\frac{\partial A}{\partial t}(t)\right\|_{L^2(M)}^2$.
  Multiplying~\eqref{eq:velocity} by $\frac{\partial A}{\partial t}$ and
  using~\eqref{eq:H}, we obtain
  \[
    \frac12 y'(t)+\left\|D_A\frac{\partial A}{\partial t}(t)\right\|_{L^2(M)}^2
      \le -\left(\mathcal B_{F_A}\frac{\partial A}{\partial t},
      \frac{\partial A}{\partial t}\right)_{L^2}
      \le C_G\|J_{\varepsilon,p}(F_A)\|_{L^\infty(M)} y(t) \le Cy(t).
  \]
  For $0<h\le t$, integrating $y(t)\le e^{2C(t-s)}y(s)$ over $[t-h,t]$, we obtain
  \begin{equation}\label{eq:decay-v}
    y(t) \le \frac{e^{2Ch}}h\int_{t-h}^t y(s)\,ds
      = \frac{e^{2Ch}}h\bigl(\mathrm{YM}_\varepsilon(A(t-h))
      -\mathrm{YM}_\varepsilon(A(t))\bigr).
  \end{equation}
  Taking $h=\tau$ for $t\ge\tau$ gives the bound and the limit for
  $\frac{\partial A}{\partial t}$. Integrating the preceding differential
  inequality from $\tau$ to $T$ and using~\eqref{eq:time-diss} gives the integral
  bound independently of $T$. Finally, integration of~\eqref{eq:bochner} over $M$
  yield
  {\postdisplaypenalty=10000
    \[
      \|\nabla_AF_A\|_{L^2(M)}^2 \le -\left(\frac{\partial A}{\partial t},D_A^*F_A\right)_{L^2}
        +C \le \tfrac12\|\nabla_AF_A\|_{L^2(M)}^2
        +C\left\|\frac{\partial A}{\partial t}\right\|_{L^2(M)}^2+C.
    \]
  }
  This proves the lemma.
\end{proof}

We now use the estimates in Section~\ref{sec:global} to obtain convergence along a
subsequence, up to gauge transformations.

\Needspace{5\baselineskip}
\begin{lemma}\label{lem:cluster}
  For each integer $k\ge0$, there is a constant $C_k$ such that
  \begin{equation}\label{eq:late-spatial}
    \sup_{t \ge 2}\|\nabla_{A(t)}^kF_{A(t)}\|_{L^\infty(M)} \le C_k.
  \end{equation}
  For every sequence $t_\nu\rightarrow\infty$, there are a subsequence, smooth
  gauge transformations $u_\nu$ of $P$, and a smooth connection $B$ on $P$ such
  that
  \[
    u_\nu^*A(t_\nu) \rightarrow B\quad\text{in }C^\infty,
      \qquad D_B^*J_{\varepsilon,p}(F_B) = 0,
      \qquad \mathrm{YM}_\varepsilon(B)
      = \lim_{t \rightarrow \infty}\mathrm{YM}_\varepsilon(A(t)).
  \]
\end{lemma}

\begin{proof}
  By~\eqref{eq:curvature-bound}, we may choose fixed balls and normalized gauges on
  $[0,\infty)$ as in Section~\ref{sec:gauges}. Since the rescaling in
  Lemma~\ref{lem:excess} requires no upper bound on $t_j$, Theorem~\ref{thm:holder}
  with $t_1=1$ and Lemma~\ref{lem:spatial} give uniform spatial derivative bounds
  for $a$ and $F_a$ on smaller balls for $t\ge2$. A finite covering then
  yields~\eqref{eq:late-spatial}.

  Choose finitely many such local frames on slightly smaller charts $U_i$ covering
  $M$. In these frames $a_{i,\nu}=a_i(t_\nu)$ are locally bounded in every $C^k$
  norm. If $g_{ij}^\nu$ are their transition functions, then
  \[
    a_{j,\nu} = (g_{ij}^\nu)^{-1}a_{i,\nu}g_{ij}^\nu+(g_{ij}^\nu)^{-1}dg_{ij}^\nu,
      \qquad dg_{ij}^\nu = g_{ij}^\nu a_{j,\nu}-a_{i,\nu}g_{ij}^\nu.
  \]
  Compactness of $G$ and repeated differentiation give bounds for the derivatives
  of the transition functions on compact subsets of the overlaps. By Arzelà--Ascoli
  and a diagonal argument, $a_{i,\nu}\rightarrow a_{i,\infty}$ and
  $g_{ij}^\nu\rightarrow g_{ij}$ smoothly on compact subsets. The limits define a
  smooth connection on a bundle $P'$ with transition functions $g_{ij}$.

  We verify that $P'$ is isomorphic to $P$. Take a partition of unity
  $\{\chi_\ell\}$ with $\operatorname{supp}\chi_\ell\Subset U_\ell$. In a unitary
  representation, put
  \[
    K_{i,\nu} = \sum_\ell\chi_\ell g_{i\ell}^\nu g_{\ell i},
      \qquad K_{i,\nu} = g_{ij}^\nu K_{j,\nu}g_{ji}\quad\text{on }U_i\cap U_j.
  \]
  The second identity follows from the two cocycle laws. On compact subcharts,
  $K_{i,\nu}\rightarrow \operatorname{Id}$ smoothly. Let $\pi_G$ be the
  nearest-point projection from a tubular neighborhood of $G$ in matrix space. It
  satisfies $\pi_G(gKh)=g\pi_G(K)h$ for $g,h\in G$, since both multiplications are
  isometries preserving $G$. A finite covering by compact subcharts and the
  transformation law give a common index after which $\pi_G$ is defined on all
  $K_{i,\nu}$. Thus
  \[
    k_{i,\nu} = \pi_G(K_{i,\nu}),\qquad k_{i,\nu}g_{ij} = g_{ij}^\nu k_{j,\nu},
      \qquad k_{i,\nu} \rightarrow \operatorname{Id}\quad\text{in }C^\infty_{\mathrm{loc}}(U_i).
  \]
  The local maps $(x,h)\mapsto(x,k_{i,\nu}(x)h)$ respect the transition functions.
  They commute with the right action of $G$ and have smooth inverses given by
  $k_{i,\nu}^{-1}$. Therefore, they define a bundle isomorphism
  $\Psi_\nu:P'\rightarrow P$ covering the identity on $M$. In the $i$-th frame,
  \[
    (\Psi_\nu^*A(t_\nu))_i = k_{i,\nu}^{-1}a_{i,\nu}k_{i,\nu}+k_{i,\nu}^{-1}dk_{i,\nu}
      \rightarrow a_{i,\infty}
  \]
  smoothly on compact sets. Fixing one $\Psi_{\nu_0}$ identifies $P'$ with $P$, and
  $u_\nu=\Psi_\nu\circ\Psi_{\nu_0}^{-1}$ are gauge transformations of $P$. Denote
  the resulting limit on $P$ by $B$. Smooth convergence, gauge invariance
  and~\eqref{eq:decay-v} imply
  \[
    \mathrm{YM}_\varepsilon(B) = \lim_{t \rightarrow \infty}\mathrm{YM}_\varepsilon(A(t)),
      \qquad \|D_B^*J_{\varepsilon,p}(F_B)\|_{L^2(M)}
      = \lim_{\nu \rightarrow \infty}\left\|\frac{\partial A}{\partial t}(t_\nu)\right
      \|_{L^2(M)} = 0.
    \qedhere
  \]
\end{proof}

\Needspace{12\baselineskip}
\papersubsection{LS}{The gradient inequality and smooth convergence}
Feehan and Maridakis~\cite[Corollary 6]{FMH} proved a \L{}ojasiewicz--Simon
gradient inequality for the harmonic maps. We extend this type of inequality to the
approximate Yang--Mills functional.

\Needspace{5\baselineskip}
\begin{lemma}\label{lem:LS}
  Let $B$ be a smooth solution of~\eqref{eq:stationary} and $s>n/2+2$ an integer.
  Then there are constants $c_B>0$, $0<\theta_B\le1/2$ and a gauge-invariant
  neighborhood of $B$ in $H^s$ such that for every connection $A$ in this
  neighborhood,
  {\postdisplaypenalty=10000
    \begin{equation}\label{eq:local-LS}
      \|D_A^*J_{\varepsilon,p}(F_A)\|_{L^2(M)} \ge c_B|\mathrm{YM}_\varepsilon(A)
        -\mathrm{YM}_\varepsilon(B)|^{1-\theta_B}.
    \end{equation}
  }
  Let
  \[
    \mathcal S_B = \left\{B+a:a\in H^s(M;T^*M\otimes\mathfrak g_P),\ D_B^*a = 0\right\}.
  \]
  If the restriction of $\mathrm{YM}_\varepsilon$ to the Coulomb slice
  $\mathcal S_B$ is Morse--Bott at $B$, we may take $\theta_B=1/2$.
\end{lemma}

\begin{proof}
  For $a\in H^s(M;T^*M\otimes\mathfrak g_P)$, we set
  \[
    \begin{aligned}
      \mathcal E_B(a)
      & = \mathrm{YM}_\varepsilon(B+a)+\tfrac12\|D_B^*a\|_{L^2(M)}^2, \\
      \nabla_{L^2}\mathcal E_B(a)
      & = D_{B+a}^*J_{\varepsilon,p}(F_{B+a})+D_BD_B^*a.
    \end{aligned}
  \]
  Since $F_{B+a}=F_B+D_Ba+a\wedge a$ and $p$ is even, $\mathcal E_B$ and its
  gradient are analytic on $H^s$ with values in $\mathbb R$ and $H^{s-2}$
  respectively. This follows from the multiplication theorem in $H^{s-1}$. The
  derivative of the gradient at $0$ is the symmetric operator
  \[
    L_B h = D_B^*(H_{F_B}D_Bh)+D_BD_B^*h+\mathcal B_{F_B}h.
  \]
  Here $\iota_{\xi^\sharp}h=h(\xi^\sharp)$ denotes the contraction of $h$ with the
  metric dual vector $\xi^\sharp$ of $\xi$. By~\eqref{eq:H}, its principal symbol
  satisfies
  \[
    \langle\sigma_2(L_B)(\xi)h,h\rangle = \langle H_{F_B}(\xi\wedge h),\xi\wedge h\rangle
      +|\iota_{\xi^\sharp}h|^2 \ge |\xi|^2|h|^2.
  \]
  By elliptic regularity and self-adjointness, $L_B:H^s\rightarrow H^{s-2}$ and
  $L_B:H^2\rightarrow L^2$ are Fredholm of index zero. For $a$ near zero the
  derivative of the gradient extends to a bounded operator from $H^2$ to $L^2$,
  continuous in $a$ in the operator norm, since $H^s\hookrightarrow C^2$. The
  embeddings
  \[
    H^s \hookrightarrow H^2 \hookrightarrow L^2,
      \qquad H^{s-2} \hookrightarrow L^2 \hookrightarrow (H^s)^*
  \]
  are compatible with the same positive definite $L^2$ pairing. Since $a=0$ is
  critical for $\mathcal E_B$, the gradient inequality of Feehan and
  Maridakis~\cite[Theorem 3]{FM} yields constants $c_B>0$ and $0<\theta_B\le1/2$
  such that, for $\|a\|_{H^s}$ sufficiently small,
  \[
    \|\nabla_{L^2}\mathcal E_B(a)\|_{L^2(M)} \ge c_B|\mathcal E_B(a)
      -\mathcal E_B(0)|^{1-\theta_B}.
  \]
  Let $\mathcal K=\ker D_B$ on adjoint-valued functions, and take the $L^2$
  orthogonal complement. Consider
  \[
    \mathcal S(\xi,a) = D_B^*\!\left(\exp(\xi)^*(B+a)-B\right),
      \qquad \xi\in H^{s+1}\cap\mathcal K^\perp.
  \]
  For $\phi\in\mathcal K$ and any one-form $h$,
  $(D_B^*h,\phi)_{L^2}=(h,D_B\phi)_{L^2}=0$. Thus $\mathcal S$ takes values in
  $H^{s-1}\cap\mathcal K^\perp$. Differentiating the gauge action as in
  Section~\ref{sec:velocity} gives the elliptic isomorphism
  \[
    D_\xi\mathcal S(0,0) = D_B^*D_B: H^{s+1}\cap\mathcal K^\perp
      \rightarrow H^{s-1}\cap\mathcal K^\perp.
  \]
  The implicit function theorem gives a gauge near the identity taking each
  sufficiently nearby connection to $B+a_c$, where $D_B^*a_c=0$ and $\|a_c\|_{H^s}$
  is small. Consequently,
  \[
    \mathcal E_B(a_c) = \mathrm{YM}_\varepsilon(B+a_c),
      \qquad \nabla_{L^2}\mathcal E_B(a_c) = D_{B+a_c}^*J_{\varepsilon,p}(F_{B+a_c}).
  \]
  Gauge invariance yields~\eqref{eq:local-LS} on a gauge-invariant neighborhood of
  $B$.

  Suppose that the critical set of the restriction of $\mathrm{YM}_\varepsilon$ to
  the slice is a smooth submanifold near $B$ and its tangent space at $B$ is the
  kernel of the restricted Hessian. The slice construction gives local coordinates
  $(a_c,q)$ with $q=D_B^*(A-B)$. Indeed, the derivative of $q$ in the gauge
  direction at the origin is the same isomorphism $D_B^*D_B$ on $\mathcal K^\perp$.
  In these coordinates
  \[
    \mathcal E_B(A-B) = \mathrm{YM}_\varepsilon(B+a_c)+\tfrac12\|q\|_{L^2(M)}^2.
  \]
  The second term has critical set $\{0\}$ and its Hessian has trivial kernel. Thus
  $\mathcal E_B$ is Morse--Bott at $0$, and~\cite[Theorem 4]{FM} gives
  $\theta_B=1/2$.
\end{proof}
For fixed $\varepsilon>0$ and $t\ge0$, we set
\[
  e_\varepsilon(t) = \mathrm{YM}_\varepsilon(A(t))
    -\lim_{s \rightarrow \infty}\mathrm{YM}_\varepsilon(A(s)),
    \qquad f(t) = \left\|\frac{\partial A}{\partial t}(t)\right\|_{L^2(M)}.
\]

\Needspace{5\baselineskip}
\begin{lemma}\label{lem:length}
  There exist $c>0$, $T_0>0$ and $\theta\in(0,1/2]$ such that for $t\ge T_0$,
  \begin{equation}\label{eq:length}
    f(t) \ge c\,e_\varepsilon(t)^{1-\theta},
      \qquad \int_t^\infty f(s)\,ds \le \frac{e_\varepsilon(t)^\theta}{c\theta}.
  \end{equation}
\end{lemma}

\begin{proof}
  If the first inequality is false, for every integer $\nu\ge3$ we can choose
  $t_\nu\ge\nu$ with $e_\varepsilon(t_\nu)\le1$ and
  $f(t_\nu)<\nu^{-1}e_\varepsilon(t_\nu)^{1-1/\nu}$. By Lemma~\ref{lem:cluster}, a
  subsequence converges modulo gauge to an approximate Yang--Mills connection $B$
  satisfying
  \[
    \mathrm{YM}_\varepsilon(B) = \lim_{t \rightarrow \infty}\mathrm{YM}_\varepsilon(A(t)).
  \]
  Applying Lemma~\ref{lem:LS} along this subsequence with
  $1/\nu<\min\{c_B,\theta_B\}$, we get
  \[
    f(t_\nu) < \nu^{-1}e_\varepsilon(t_\nu)^{1-1/\nu}
      \le c_B\,e_\varepsilon(t_\nu)^{1-\theta_B} \le f(t_\nu),
  \]
  a contradiction. By~\eqref{eq:time-diss}, $e_\varepsilon'=-f^2$. While
  $e_\varepsilon>0$ we have
  \[
    -\frac d{dt}e_\varepsilon(t)^\theta = \theta e_\varepsilon(t)^{\theta-1}f(t)^2
      \ge c\theta f(t).
  \]
  Integrating from $t$ to infinity gives the second inequality. If
  $e_\varepsilon(t_0)=0$ for some finite $t_0$, the energy identity implies that
  $A(t)=A(t_0)$ for all $t\ge t_0$, and the same conclusion follows.
\end{proof}

To prove smooth convergence in the original temporal gauge, we estimate the
covariant derivatives of $\frac{\partial A}{\partial t}$ as follows.

\Needspace{5\baselineskip}
\begin{lemma}\label{lem:smoothing}
  For every integer $k\ge0$ and $t\ge4$, we have
  \begin{equation}\label{eq:smoothing}
    \left\|\nabla_{A(t)}^k \frac{\partial A}{\partial t}(t)\right\|_{L^\infty(M)}
      \le C_k\int_{t-2}^{t-1}\left\|\frac{\partial A}{\partial s}(s)\right\|_{L^2(M)}\,ds.
  \end{equation}
\end{lemma}

\begin{proof}
  By~\eqref{eq:late-spatial}, all the spatial covariant derivatives of $H_{F_A}$,
  $\mathcal B_{F_A}$ and
  $\frac{\partial A}{\partial t}=-D_A^*J_{\varepsilon,p}(F_A)$ are bounded for
  $t\ge2$. Put
  \[
    Y_j(t) = \left\|\nabla_{A(t)}^j\frac{\partial A}{\partial t}(t)\right\|_{L^2(M)}^2,
      \qquad E_j = (T^*M)^{\otimes j}\otimes\mathfrak g_P.
  \]
  Regard $w=\nabla_A^j\frac{\partial A}{\partial t}$ as a one-form with values in
  $E_j$, keeping the original one-form index separate from the $j$ derivative
  indices. Let $D_j$ denote the exterior derivative coupled to the induced
  connection on $E_j$. Extend $H_{F_A}$ by the identity on the $j$ additional
  tensor slots. Commuting $\nabla_A^j$ with~\eqref{eq:velocity} gives
  \[
    \begin{aligned}
      \frac{\partial w}{\partial t}+D_j^*(H_{F_A}D_jw)+D_jD_j^*w
      & = R_j, \\
      \|R_j\|_{L^2(M)}
      & \le C_j\sum_{i = 0}^{j+1}Y_i^{1/2}.
    \end{aligned}
  \]
  By the product rule, $R_j$ contains at most $j+1$ spatial derivatives of
  $\frac{\partial A}{\partial t}$. From the Ricci identity, the spatial commutators
  involve $\mathrm{Rm}$, $F_A$ and their derivatives, while
  $\left[\frac{\partial}{\partial t},\nabla_{A,i}\right]W
    =\left[\frac{\partial A_i}{\partial t},W\right]$.
  Estimating one factor in $L^2$ and the remaining factors in $L^\infty$ yields the
  asserted bound.

  Multiplying the differentiated equation by $w$, integrating by parts and
  using~\eqref{eq:H}, we obtain
  \[
    \tfrac12Y_j'+\|D_jw\|_{L^2(M)}^2+\|D_j^*w\|_{L^2(M)}^2 \le \|R_j\|_{L^2(M)}Y_j^{1/2}.
  \]
  The Weitzenböck identity for $E_j$-valued one-forms and the curvature bounds
  imply
  \[
    \|D_jw\|_{L^2(M)}^2+\|D_j^*w\|_{L^2(M)}^2 \ge \|\nabla_Aw\|_{L^2(M)}^2
      -C_j\|w\|_{L^2(M)}^2 = Y_{j+1}-C_jY_j.
  \]
  Young's inequality absorbs the product $C_jY_{j+1}^{1/2}Y_j^{1/2}$ into the
  left-hand side, up to a multiple of $Y_j$. Consequently,
  \begin{equation}\label{eq:smooth-step}
    Y_j'+c_0Y_{j+1} \le C_j\sum_{i = 0}^jY_i,
  \end{equation}
  where $c_0>0$ is independent of $j$.

  Fix $s\ge2$ and let $0\le u\le2$. For an integer $N\ge1$, choose $b_0=1$ and
  positive numbers $b_1,\ldots,b_N$ satisfying $jb_j\le c_0b_{j-1}/2$. Define
  \[
    Z(u) = \sum_{j = 0}^N b_j u^jY_j(s+u).
  \]
  Differentiating $Z(u)$ and applying~\eqref{eq:smooth-step} at $t=s+u$, we obtain
  \[
    \begin{aligned}
      Z'(u) & \le \sum_{j = 1}^N jb_j u^{j-1}Y_j -c_0\sum_{j = 0}^N b_j u^jY_{j+1}
               +\sum_{j = 0}^N C_j b_j u^j\sum_{i = 0}^jY_i.
    \end{aligned}
  \]
  Each term in the first sum is absorbed by the term with index $j-1$ in the
  second. For $i\le j$, we have $u^j\le2^{j-i}u^i$. The last sum is therefore
  bounded by $C_N Z(u)$. Since $Z(0)=Y_0(s)$, Grönwall's inequality yields
  \[
    Y_j(s+u) \le C_Nu^{-j}Y_0(s) \qquad(0 < u \le 2,\ 0 \le j \le N).
  \]
  Take $N>k+n/2$. Iterated scalar Sobolev inequalities on $M$ and Kato's inequality
  $\lvert d|W|\rvert\le|\nabla_AW|$ give
  \[
    \left\|\nabla_A^k \frac{\partial A}{\partial t}(t)\right\|_{L^\infty(M)}
      \le C_{k,N}\sum_{j = k}^N Y_j(t)^{1/2}.
  \]
  Taking $s\in[t-2,t-1]$ gives $1\le t-s\le2$. Hence
  $\left\|\nabla_A^k\frac{\partial A}{\partial t}(t)\right\|_{L^\infty(M)}
    \le C_k\left\|\frac{\partial A}{\partial s}(s)\right\|_{L^2(M)}$.
  Integration in $s$ proves the lemma.
\end{proof}

\begin{proof}[Proof of Theorem~\ref{thm:long}]
  By Lemma~\ref{lem:length}, we have
  \[
    \int_0^\infty\left\|\frac{\partial A}{\partial t}(t)\right\|_{L^2(M)}\,dt < \infty.
  \]
  Integrating~\eqref{eq:smoothing} in time and using Fubini's theorem
  and~\eqref{eq:length}, we obtain for all sufficiently large $t$
  \begin{equation}\label{eq:tail}
    \int_t^\infty\left\|\nabla_{A(u)}^k \frac{\partial A}{\partial u}(u)\right
      \|_{L^\infty(M)}\,du \le C_k\int_{t-2}^\infty f(s)\,ds \le C'_k e_\varepsilon(t-2)^\theta.
  \end{equation}
  Let $a(t)=A(t)-A_*$ and $\nabla_*=\nabla_{A_*}$. The case $k=0$
  of~\eqref{eq:tail} and
  $\frac{\partial a}{\partial t}=\frac{\partial A}{\partial t}$ show that $a$ is
  uniformly bounded and Cauchy in $C^0$ as $t\rightarrow\infty$. Suppose that
  $\nabla_*^i a$ is uniformly bounded for $0\le i<k$ at large times. By the product
  rule and $\nabla_*=\nabla_A-[a,\cdot]$, each term in
  $\nabla_*^k \frac{\partial A}{\partial t}-\nabla_A^k \frac{\partial A}{\partial t}$
  contains one factor $\nabla_A^j\frac{\partial A}{\partial t}$ with $j<k$ and
  factors $\nabla_*^i a$ with $i<k$. Thus
  \[
    \left\|\nabla_*^k \frac{\partial A}{\partial t}\right\|_{L^\infty(M)}
      \le C_k\sum_{j = 0}^k\left\|\nabla_A^j\frac{\partial A}{\partial t}\right\|_{L^\infty(M)}.
  \]
  Applying~\eqref{eq:tail} for $j=0,\ldots,k$ and integrating
  $\frac{\partial}{\partial t}(\nabla_*^ka)=\nabla_*^k\frac{\partial A}{\partial t}$,
  we obtain, for sufficiently large $t_2\ge t_1$,
  \[
    \|\nabla_*^k a(t_2)-\nabla_*^k a(t_1)\|_{L^\infty(M)}
      \le \int_{t_1}^\infty\left\|\nabla_*^k\frac{\partial A}{\partial u}(u)\right
      \|_{L^\infty(M)}\,du \le C_k e_\varepsilon(t_1-2)^\theta.
  \]
  We see that $A(t)$ is Cauchy in every $C^k$ norms and hence converges smoothly to
  a connection $A_\infty$. Letting $t_2\rightarrow\infty$ and summing over orders
  up to $k$ gives
  \begin{equation}\label{eq:C-rate}
    \|A(t)-A_\infty\|_{C^k(A_*)} \le C_k e_\varepsilon(t-2)^\theta.
  \end{equation}

  By continuity of $\mathrm{YM}_\varepsilon$ under $C^1$ convergence, we have
  $\mathrm{YM}_\varepsilon(A_\infty)=\lim_{t\rightarrow\infty}\mathrm{YM}_\varepsilon(A(t))$.
  The $C^2$ convergence and~\eqref{eq:decay-v} give
  $D_{A_\infty}^*J_{\varepsilon,p}(F_{A_\infty})=0$.

  By~\eqref{eq:length},
  $e_\varepsilon'(t)=-f(t)^2\le-c^2e_\varepsilon(t)^{2(1-\theta)}$ for $t\ge T_0$.
  If $e_\varepsilon(t_0)=0$ at some finite time, the energy identity gives
  $A(t)=A(t_0)$ for $t\ge t_0$, and both decay estimates follow.
  Otherwise $e_\varepsilon(t)>0$ for all finite $t$. Fix $t_0\ge T_0$.
  For $\theta<1/2$ we have
  \[
    \frac{d}{dt}e_\varepsilon(t)^{-(1-2\theta)} \ge (1-2\theta)c^2.
  \]
  Integration yields
  \[
    e_\varepsilon(t) \le \left(e_\varepsilon(t_0)^{-(1-2\theta)}
      +(1-2\theta)c^2(t-t_0)\right)^{-1/(1-2\theta)}.
  \]
  This proves the first inequality in~\eqref{eq:rates}. Substitution
  into~\eqref{eq:C-rate} proves the second.

  When $\theta=1/2$, the differential inequality gives
  $e_\varepsilon(t)\le e_\varepsilon(t_0)\exp(-c^2(t-t_0))$.
  Estimate~\eqref{eq:C-rate} then gives exponential convergence in every $C^k$
  norm, with a common admissible rate $\lambda=c^2/2$.

  Finally, if the energy on the slice is Morse--Bott at $A_\infty$, the smooth
  convergence just proved allows us to apply Lemma~\ref{lem:LS} at $A_\infty$ with
  exponent $1/2$ for every sufficiently large $t$. Repeating the proof
  of~\eqref{eq:length} and~\eqref{eq:tail} with this exponent gives exponential
  convergence.
\end{proof}

\papersection{comparison}{Smooth Convergence to the Yang--Mills flow}

Let $A(t)$ be the smooth solution of the Yang--Mills flow~\eqref{eq:ym-flow} with
initial value $A_0$ and maximal time of smooth existence $T_*$. Fix $0<T<S<T_*$,
$S<\infty$, and an integer $r\ge0$. Set $Q=M\times[0,S]$. For a time-dependent
one-form $v(t)\in\Omega^1(M;\mathfrak g_P)$, we use the norm
\[
  \|v\|_{C^r(Q)}
    = \sum_{j+\ell \le r}\sup_Q\left|\nabla_x^j\frac{\partial^\ell v}{\partial t^\ell}\right|,
\]
where $\nabla_x$ is induced by $A_*$ and the Levi--Civita connection. Let
$0<\alpha<1$ and $\beta=2r+2+\alpha$. We write
$C_{\mathrm{par}}^\gamma=C^{\gamma,\gamma/2}$ for the parabolic Hölder space in
which $\nabla_x^j\frac{\partial^\ell}{\partial t^\ell}$ has order $j+2\ell$.

\Needspace{5\baselineskip}
\begin{lemma}\label{lem:deformation}
  For all sufficiently small $\varepsilon>0$, there exists a smooth solution
  $B_\varepsilon=A+a_\varepsilon$ of
  \begin{equation}\label{eq:deformation}
    \frac{\partial B_\varepsilon}{\partial t}
      = -D_{B_\varepsilon}^*J_{\varepsilon,p}(F_{B_\varepsilon})
      -D_{B_\varepsilon}(D_{A(t)}^*a_\varepsilon),\qquad a_\varepsilon(\cdot,0) = 0
  \end{equation}
  on $Q$, satisfying
  \begin{equation}\label{eq:small-def}
    \|a_\varepsilon\|_{C_{\mathrm{par}}^{\beta+2}(Q)} \le C\varepsilon.
  \end{equation}
\end{lemma}

\begin{proof}
  Let $\pi_M:Q\rightarrow M$ be given by $\pi_M(x,t)=x$. Set
  \[
    X = \{a\in C_{\mathrm{par}}^{\beta+2}(Q;\pi_M^*(T^*M\otimes\mathfrak g_P)):a(\cdot,0)=0\},
    \quad Y = C_{\mathrm{par}}^\beta(Q;\pi_M^*(T^*M\otimes\mathfrak g_P)).
  \]
  Since $p$ is even, the map $\mathcal P:\mathbb R\times X\rightarrow Y$ given by
  \[
    \mathcal P(\varepsilon,a) = \frac{\partial}{\partial t}(A+a)
      +D_{A+a}^*J_{\varepsilon,p}(F_{A+a}) +D_{A+a}(D_{A(t)}^*a)
  \]
  is smooth and $\mathcal P(0,0)=0$. Using $F_{A+a}=F_A+D_Aa+a\wedge a$, we
  differentiate with respect to the second variable in the direction $v\in X$ to
  obtain
  \[
    \begin{aligned}
      Lv: = D_2\mathcal P(0,0)[v]
      & = \frac{\partial v}{\partial t}+D_A^*D_Av+D_AD_A^*v+\mathcal R_Av, \\
      (\mathcal R_Av)_j
      & = \left.\frac d{d\lambda}\right|_{\lambda = 0}(D_{A+\lambda v}^*F_A)_j
         = -\sum_{k = 1}^n[v^k,(F_A)_{kj}].
    \end{aligned}
  \]
  $L$ is uniformly parabolic in $Q$. For $f\in Y$, by the linear parabolic theory
  (see, e.g., \cite{Amann}), there exists a unique solution of $Lv=f$,
  $v(\cdot,0)=0$, with
  \[
    \|v\|_{C_{\mathrm{par}}^{2+\alpha}(Q)} \le C\|f\|_{C_{\mathrm{par}}^\alpha(Q)}.
  \]
  Applying this estimate successively to the spatial derivatives of $v$ through
  order $2r+2$, we obtain $\|v\|_X\le C\|f\|_Y$. In fact, commuting $j$ spatial
  derivatives with $L$ gives terms involving at most $j+1$ spatial derivatives of
  $v$, which are bounded by the preceding estimate. The initial values of the
  spatial derivatives are zero. Writing $L=\frac{\partial}{\partial t}+L_t$,
  differentiation of $\frac{\partial v}{\partial t}=f-L_tv$ then gives all the time
  derivatives of the required parabolic order. Thus $L:X\rightarrow Y$ is an
  isomorphism.

  By the implicit function theorem, there is a $C^1$ curve
  $\varepsilon\mapsto a_\varepsilon\in X$ with
  $\left.a_\varepsilon\right|_{\varepsilon=0}=0$ and
  $\mathcal P(\varepsilon,a_\varepsilon)=0$. For $\varepsilon$ sufficiently small,
  we have
  \[
    \|a_\varepsilon\|_X
      \le |\varepsilon|\sup_{|\eta| \le |\varepsilon|}\left\|
      \frac{\partial a_\eta}{\partial\eta}\right\|_X \le C\varepsilon.
  \]
  By~\eqref{eq:small-def}, the principal coefficients of~\eqref{eq:deformation} are
  uniformly close to those of $L$ for $\varepsilon$ sufficiently.
  Hence~\eqref{eq:deformation} is uniformly parabolic along this curve. Since the
  initial value is smooth, successive differentiation and the parabolic Schauder
  estimates give smoothness up to $t=0$.
\end{proof}

\Needspace{5\baselineskip}
\begin{lemma}\label{lem:comparison-gauge}
  There exists a smooth gauge transformation $u_\varepsilon$ with
  $u_\varepsilon(\cdot,0)=\operatorname{Id}$ such that
  $\widetilde A_\varepsilon=u_\varepsilon^*B_\varepsilon$ solves~\eqref{eq:app} on
  $Q$ and
  \begin{equation}\label{eq:solution-small}
    \|\widetilde A_\varepsilon-A\|_{C^r(Q)} \le C\varepsilon.
  \end{equation}
\end{lemma}

\begin{proof}
  Set $\zeta_\varepsilon=D_{A(t)}^*a_\varepsilon$. We solve the ordinary
  differential equation
  \begin{equation}\label{eq:gauge-ode}
    \frac{\partial u_\varepsilon}{\partial t} = \zeta_\varepsilon u_\varepsilon,
      \qquad u_\varepsilon(\cdot,0) = \operatorname{Id}.
  \end{equation}
  Since $\zeta_\varepsilon$ takes values in $\mathfrak g$, $u_\varepsilon$ takes
  values in $G$. By uniqueness of solutions to~\eqref{eq:gauge-ode}, the local
  solutions satisfy
  \[
    u_{\varepsilon,\beta} = g_{\alpha\beta}^{-1}u_{\varepsilon,\alpha}g_{\alpha\beta}
  \]
  in overlaps and hence define a global gauge transformation. Differentiating
  $u_\varepsilon^* B_\varepsilon=u_\varepsilon^{-1}B_\varepsilon u_\varepsilon
    +u_\varepsilon^{-1}d u_\varepsilon$
  and using~\eqref{eq:deformation}, we get
  \[
    \begin{aligned}
      \frac{\partial\widetilde A_\varepsilon}{\partial t}
      & = u_\varepsilon^{-1}\left(\frac{\partial B_\varepsilon}{\partial t}
         +D_{B_\varepsilon}\zeta_\varepsilon\right)u_\varepsilon \\
      & = -D_{\widetilde A_\varepsilon}^*J_{\varepsilon,p}(F_{\widetilde A_\varepsilon}).
    \end{aligned}
  \]
  For $j+\ell\le r+1$, we have $1+j+2\ell\le 2r+3$. It follows
  from~\eqref{eq:small-def} that
  $\|\zeta_\varepsilon\|_{C^{r+1}(Q)}\le C\varepsilon$. By~\eqref{eq:gauge-ode} and
  compactness of $G$, we have
  $\|u_\varepsilon-\operatorname{Id}\|_{C^0(Q)}\le C|\varepsilon|$.

  In a fixed frame, for any multi-index $I$ with $1\le|I|\le r+1$, we have
  \[
    \frac{\partial^{|I|+1}u_\varepsilon}{\partial t\,\partial x^{I}}
      = \zeta_\varepsilon\frac{\partial^{|I|}u_\varepsilon}{\partial x^{I}}
      + \sum_{0 < J \le I}\binom{I}{J} \frac{\partial^{|J|}\zeta_\varepsilon}{\partial x^J}\,
      \frac{\partial^{|I-J|}u_\varepsilon}{\partial x^{I-J}}.
  \]
  The initial value of $\frac{\partial^{|I|}u_\varepsilon}{\partial x^{I}}$ is
  zero. By induction on $|I|$ and Grönwall's inequality, we obtain
  $\left\|\frac{\partial^{|I|}u_\varepsilon}{\partial x^{I}}\right\|_{C^0(Q)}\le C\varepsilon$.
  For $\ell\ge1$ we differentiate $\zeta_\varepsilon u_\varepsilon$
  in~\eqref{eq:gauge-ode} $\ell-1$ times in $t$ and $|I|$ times in $x$. Every
  product contains a derivative of $\zeta_\varepsilon$ of order at most $r$ and a
  derivative of $u_\varepsilon$ with fewer than $\ell$ time derivatives when
  $|I|+\ell\le r+1$. Thus
  $\|u_\varepsilon-\operatorname{Id}\|_{C^{r+1}(Q)}\le C\varepsilon$. Using
  {\postdisplaypenalty=10000
    \[
      \widetilde A_\varepsilon-A = u_\varepsilon^{-1}a_\varepsilon u_\varepsilon
        +u_\varepsilon^{-1}D_{A(t)}(u_\varepsilon-\operatorname{Id}),
    \]
  }
  we obtain~\eqref{eq:solution-small}.
\end{proof}

\begin{proof}[Proof of Theorem~\ref{thm:comparison}]
  By uniqueness of the approximate-Yang-Mills flow ~\eqref{eq:app} in
  Section~\ref{sec:local-1}, $\widetilde A_\varepsilon=A_\varepsilon$ on $Q$ for
  sufficiently small $\varepsilon>0$. Since $S>T$, \eqref{eq:comparison} follows
  from~\eqref{eq:solution-small}. Since $r\ge0$ and $0<T<T_*$ are arbitrary, we
  conclude that $A_\varepsilon\rightarrow A$ in
  $C^\infty_{\mathrm{loc}}(M\times[0,T_*))$ as $\varepsilon\rightarrow0$.
\end{proof}

\papersection{compact}{Global existence of weak solutions to the Yang--Mills flow}

We begin the proof of Theorem~\ref{thm:weak} by smooth approximations of the
initial connection.

\Needspace{5\baselineskip}
\begin{lemma}\label{lem:smooth-initial}
  Let $A_0 \in W^{1,2}(M)$ be a connection with $F_{A_0}\in L^2(M)$. Then there
  exist a sequence of smooth connections $A_{0,j}$ on $P$ such that
  \begin{equation}\label{eq:initial-pair}
    A_{0,j}-A_0 \rightarrow 0\quad\text{in } W^{1,2}(M),
      \qquad F_{A_{0,j}} \rightarrow F_{A_0}\quad\text{in }L^2(M).
  \end{equation}
\end{lemma}

\begin{proof}
  Write $a_0=A_0-A_*$. The identity
  \[
    a_0\wedge a_0 = F_{A_0}-F_{A_*}-D_{A_*}a_0
  \]
  holds in distributions. All three terms on the right belong to $L^2(M)$. Thus the
  wedge product $a_0\wedge a_0$, initially defined in $L^1(M)$, belongs to $L^2(M)$
  as well. We shall preserve this information by truncating the entire one-form by
  a single scalar factor.

  Choose a smooth function $\chi\colon[0,\infty)\rightarrow[0,1]$ equal to one on
  $[0,1]$ and zero on $[2,\infty)$. For $R>0$ put $b_R=\chi(|a_0|/R)a_0$. This is a
  globally defined section with $\|b_R\|_{L^\infty(M)}\le2R$. Dominated convergence
  gives
  \[
    \begin{aligned}
      b_R           & \rightarrow a_0
        && \text{in }L^2(M), \\
      b_R\wedge b_R & = \chi(|a_0|/R)^2 a_0\wedge a_0 \rightarrow a_0\wedge a_0
        && \text{in }L^2(M).
    \end{aligned}
  \]
  With $\nabla_*=\nabla_{A_*}$ as before, the chain rule gives
  \[
    \nabla_* b_R = \chi(|a_0|/R)\nabla_* a_0 +R^{-1}\chi'(|a_0|/R)\,d|a_0|\otimes a_0.
  \]

  The second term is supported on $\{R\le|a_0|\le2R\}$. Since
  $\lvert d|a_0|\rvert\le|\nabla_* a_0|$ almost everywhere,
  \[
    |\nabla_* b_R-\nabla_* a_0|
      \le (1+2\|\chi'\|_{L^\infty([0,\infty))})\mathbf{1}_{\{|a_0| \ge R\}}|\nabla_* a_0|.
  \]
  The right-hand side tends to zero in $L^2$, so $b_R\rightarrow a_0$ in
  $W^{1,2}(M)$.

  For fixed $R$, we have $b_R\in W^{1,2}(M)\cap L^4(M)$. Let
  $\{\varphi_i\}_{i=1}^N$ be a smooth partition of unity subordinate to bundle
  charts $\{U_i\}_{i=1}^N$. Then
  \[
    b_R = \sum_{i = 1}^N\varphi_i b_R, \qquad \operatorname{supp}(\varphi_i b_R)\Subset U_i.
  \]
  Let $\rho$ be a standard mollifier and set
  \[
    \rho_\nu(x) = \nu^n\rho(\nu x),\qquad b_{R,\nu}^{(i)} = \rho_\nu*(\varphi_i b_R)
  \]
  in each local trivialization. For sufficiently large $\nu$,
  $\operatorname{supp}b_{R,\nu}^{(i)}\Subset U_i$. Extending each $b_{R,\nu}^{(i)}$
  by zero outside $U_i$, we set
  \[
    b_{R,\nu} = \sum_{i = 1}^N b_{R,\nu}^{(i)}.
  \]
  By the standard properties of mollification, we have
  \[
    b_{R,\nu} \rightarrow b_R \quad\text{in }W^{1,2}(M)\cap L^4(M)
      \quad\text{as }\nu \rightarrow \infty.
  \]
  In particular,
  \[
    \begin{aligned}
      \|b_{R,\nu}\wedge b_{R,\nu}-b_R\wedge b_R\|_{L^2(M)}
      & \le C(\|b_{R,\nu}\|_{L^4(M)}+\|b_R\|_{L^4(M)})\|b_{R,\nu}-b_R\|_{L^4(M)} \\
      & \rightarrow 0.
    \end{aligned}
  \]
  For each integer $j\ge1$, set $R=j$ and choose a smooth $\mathfrak g_P$-valued
  one-form $v_j$ such that
  \[
    \|v_j-b_j\|_{W^{1,2}(M)}+\|v_j\wedge v_j-b_j\wedge b_j\|_{L^2(M)} \le j^{-1}.
  \]
  Then $v_j\rightarrow a_0$ in $W^{1,2}$ and
  $v_j\wedge v_j\rightarrow a_0\wedge a_0$ in $L^2$. Taking $A_{0,j}=A_*+v_j$ and
  using
  \[
    F_{A_{0,j}}-F_{A_0} = D_{A_*}(v_j-a_0)+v_j\wedge v_j-a_0\wedge a_0
  \]
  proves~\eqref{eq:initial-pair}. If $n=4$, the embedding
  $W^{1,2}\hookrightarrow L^4$ and the same product estimate show that every smooth
  approximation in $W^{1,2}$ satisfies~\eqref{eq:initial-pair}.
\end{proof}

Let $A_0 \in W^{1,2}(M)$ be a connection with $F_{A_0}\in L^2(M)$. Given any
sequence of smooth connections $A_{0,j}$ satisfying~\eqref{eq:initial-pair}, choose
$\varepsilon_j>0$ such that
\[
  \varepsilon_j \rightarrow 0,\qquad \varepsilon_j\|F_{A_{0,j}}\|_{L^p(M)}^p \rightarrow 0.
\]
By Theorem~\ref{thm:global}, the regularized flows
\begin{equation}\label{eq:smooth-seq}
  \frac{\partial A_j}{\partial t}
    = -D_{A_j}^*\!\left[(1+\varepsilon_j|F_{A_j}|^{p-2})F_{A_j}\right], \qquad A_j(0) = A_{0,j},
\end{equation}
are smooth on $M\times[0,\infty)$.

We next establish the following compactness result on the original bundle $P$.

\begin{prop}\label{prop:compact}
  Let $A_j$ be the solutions of~\eqref{eq:smooth-seq} with $A_{0,j}$ and
  $\varepsilon_j$ chosen as above. There exist a connection $A$ and a single
  subsequence, still denoted by $A_j$, such that, for every finite $T>0$,
  \[
    \begin{aligned}
      A_j-A_{0,j}
      & \rightharpoonup A-A_0
        && \text{in }W^{1,2}(0,T;L^2(M)), \\
      \frac{\partial A_j}{\partial t}
      & \rightharpoonup \frac{\partial A}{\partial t}
        && \text{in }L^2(0,\infty;L^2(M)).
    \end{aligned}
  \]
  For every finite $T>0$ and every $h\in L^2(M;\Lambda^2T^*M\otimes\mathfrak g_P)$,
  we have
  \[
    \lim_{j \rightarrow \infty}\sup_{0 \le t \le T} \big|(F_{A_j(t)}-F_{A(t)},h)_{L^2}\big| = 0.
  \]
  The limit $A$ is a global weak solution in the sense defined before in
  Theorem~\ref{thm:weak}. In addition to~\eqref{eq:weak-form}, the spatial Bianchi
  identity holds. Thus, for every smooth adjoint-valued spatial three-form $\eta$
  compactly supported in $M\times(0,\infty)$,
  \[
    \int_0^\infty\!\!\int_M\langle F_A,D_A^*\eta\rangle\,dV_g\,dt = 0.
  \]
  The connection and its curvature attain their initial values strongly in
  $L^2(M)$, i.e.,
  \[
    \lim_{t \rightarrow 0}\bigl(\|A(t)-A_0\|_{L^2(M)}+\|F_{A(t)}-F_{A_0}\|_{L^2(M)}\bigr) = 0.
  \]
  Along the same subsequence, the limit
  \[
    E(t) = \lim_{j \rightarrow \infty}\mathrm{YM}_{\varepsilon_j}(A_j(t))
  \]
  exists for every $t\ge0$. We call $E$ the energy envelope of this subsequence. It
  is nonnegative and nonincreasing. For all $0\le s\le t<\infty$,
  \begin{equation}\label{eq:envelope}
    \begin{aligned}
      & E(0) = \mathrm{YM}(A_0),\qquad \mathrm{YM}(A(t)) \le E(t), \\
      & E(t)+\int_s^t\left\|\frac{\partial A}{\partial\tau}(\tau)\right\|_{L^2(M)}^2\,
         d\tau \le E(s).
    \end{aligned}
  \end{equation}
  The difference $E(s)-\mathrm{YM}(A(s))$ accounts for possible energy loss at
  $s>0$.

  Let $A_{0,k}$ be any sequence of smooth connections
  satisfying~\eqref{eq:initial-pair}. For each $k$, let $(A^{(k)},E_k)$ be a weak
  flow and its energy envelope obtained from~\eqref{eq:smooth-seq} with fixed
  initial value $A_{0,k}$. Then a subsequence converges in the above senses to a
  pair $(A,E)$ satisfying~\eqref{eq:weak-form}, \eqref{eq:weak-energy}
  and~\eqref{eq:envelope}, with the stated initial conditions. Moreover,
  $E_k(t)\rightarrow E(t)$ for every $t\ge0$.
\end{prop}

The main difficulty is that weak convergence of the connection forms in $L^2$ does
not determine the limit of their quadratic terms. We shall prove strong convergence
in local radial gauges after integrating over the centers of these gauges.

\papersubsection{penalty}{Estimates and compactness in radial gauges}
Set
\[
  F_j = F_{A_j},\qquad R_j = \varepsilon_j|F_j|^{p-2}F_j.
\]
By~\eqref{eq:initial-pair} and the choice of $\varepsilon_j$, we get
\[
  \mathrm{YM}_{\varepsilon_j}(A_{0,j}) = \tfrac12\|F_{A_{0,j}}\|_{L^2(M)}^2
    +\tfrac{\varepsilon_j}{p}\|F_{A_{0,j}}\|_{L^p(M)}^p \rightarrow \mathrm{YM}(A_0).
\]
Set $K=\sup_j \mathrm{YM}_{\varepsilon_j}(A_{0,j})$. By Lemma~\ref{lem:energy}, we
get
\begin{equation}\label{eq:compact-bounds}
  \sup_{t \ge 0}\|F_j(t)\|_{L^2(M)}^2 \le 2K,
    \enspace \sup_{t \ge 0}\varepsilon_j\|F_j(t)\|_{L^p(M)}^p \le pK,
    \enspace \int_0^\infty\left\|\frac{\partial A_j}{\partial t}(t)\right
    \|_{L^2(M)}^2\,dt \le K.
\end{equation}
Let $p'=p/(p-1)$, we have
\begin{equation}\label{eq:error-term}
  \|R_j(t)\|_{L^{p'}(M)} = \varepsilon_j\|F_j(t)\|_{L^p(M)}^{p-1}
    \le (pK)^{1/p'}\varepsilon_j^{1/p}.
\end{equation}

\Needspace{5\baselineskip}
\begin{lemma}\label{lem:moments}
  After passing to a subsequence, there exist a connection $A$ with $A(0)=A_0$ and
  a weakly continuous $L^2$ two-form $F(t)$ with $F(0)=F_{A_0}$ such that, for each
  $T>0$,
  {\postdisplaypenalty=10000
    \[
      \begin{aligned}
        \frac{\partial A_j}{\partial t}
        & \rightharpoonup \frac{\partial A}{\partial t}
          && \text{in }L^2(0,\infty;L^2(M)), \\
        A_j-A_{0,j}
        & \rightharpoonup A-A_0
          && \text{in }W^{1,2}(0,T;L^2(M)), \\
        F_j
        & \rightharpoonup F
          && \text{in }L^2(M\times(0,T)).
      \end{aligned}
    \]
    Moreover, for every fixed two-form $h\in L^2(M)$,
    $(F_j(t),h)_{L^2}\rightarrow(F(t),h)_{L^2}$ uniformly in $[0,T]$.
  }
\end{lemma}

\begin{proof}
  By~\eqref{eq:compact-bounds}, after passing to a subsequence,
  $\frac{\partial A_j}{\partial t}$ converges weakly in $L^2(0,\infty;L^2(M))$. For
  each $T>0$, integration from zero to $t$ defines a bounded linear map from
  $L^2(0,T;L^2(M))$ into $W^{1,2}(0,T;L^2(M))$. Hence
  \[
    A_j(t)-A_{0,j} = \int_0^t\frac{\partial A_j}{\partial s}(s)\,ds
  \]
  converges weakly in $W^{1,2}(0,T;L^2(M))$ to a one-form $a$ with $a(0)=0$. The
  limits agree on overlapping time intervals. Set $A=A_0+a$. Taking the
  distributional time derivatives identifies the weak limit of
  $\frac{\partial A_j}{\partial t}$ with $\frac{\partial A}{\partial t}$. Together
  with~\eqref{eq:initial-pair}, this gives $A_j(t)-A_*\rightharpoonup A(t)-A_*$ in
  $L^2(M)$ for every $t$. The same weak convergence holds in $L^2(M\times(0,T))$.
  Also, we have
  \[
    \sup_{0 \le t \le T}\|A_j(t)-A_*\|_{L^2(M)} \le \|A_{0,j}-A_*\|_{L^2(M)}+\sqrt{TK}.
  \]
  Fix a smooth adjoint-valued two-form $h$ on $M$. Since $D_{A_j}^*h-D_{A_*}^*h$ is
  a contraction of $[A_j-A_*,h]$, we have
  \[
    \begin{aligned}
      \left|\frac{d}{dt}(F_j(t),h)_{L^2}\right|
      & = \left|\left(\frac{\partial A_j}{\partial t}(t),D_{A_j}^*h\right)_{L^2}\right| \\
      & \le \left\|\frac{\partial A_j}{\partial t}(t)\right\|_{L^2(M)}
         \bigl(\|D_{A_*}^*h\|_{L^2(M)}+C\|h\|_{L^\infty(M)}\|A_j(t)-A_*\|_{L^2(M)}\bigr).
    \end{aligned}
  \]
  The right-hand side is bounded in $L^2(0,T)$ uniformly in $j$. Thus
  \[
    |(F_j(t)-F_j(s),h)_{L^2}| \le C_{h,T}|t-s|^{1/2}, \qquad s,t\in[0,T].
  \]
  The pairings are uniformly bounded by~\eqref{eq:compact-bounds}. By the
  Arzelà--Ascoli theorem and a diagonal argument, the pairings $(F_j(t),h)_{L^2}$
  converge locally uniformly in time along a common subsequence for all $h$ in a
  countable dense family of smooth two-forms in $L^2(M)$. Since
  \[
    \sup_{j,t}\|F_j(t)\|_{L^2(M)} \le \sqrt{2K},
  \]
  the same holds for every $h\in L^2(M)$ by density.

  For each $t$, the Riesz representation theorem gives a unique two-form
  $F(t)\in L^2(M)$ representing the limiting functional. Its norm is at most
  $\sqrt{2K}$, and~\eqref{eq:initial-pair} implies $F(0)=F_{A_0}$. Every pairing
  $t\mapsto(F(t),h)_{L^2}$ is continuous. Since $L^2(M)$ is separable, $F$ is
  strongly measurable. Testing first against finite sums of functions of the form
  $\chi(t)h(x)$ and then using density and~\eqref{eq:compact-bounds}, we obtain
  \[
    F_j \rightharpoonup F\quad\text{in }L^2(M\times(0,T)).
    \qedhere
  \]
\end{proof}

To pass to the limit in the quadratic term of the curvature, we shall use the
following compactness property of integration along line segments.

Let $D\subset\mathbb R^n$ be a bounded open ball. For $x,y\in D$, set
$z_s=y+s(x-y)$, $0\le s\le1$. We evaluate the connection form at $x$ in radial
gauge centered at $y$ and integrate over $D^2=D\times D$ with respect to $dx\,dy$.

\Needspace{5\baselineskip}
\begin{lemma}\label{lem:segments}
  \textup{(i)} Define the segment average of a scalar function $h$ by
  \[
    (\mathcal S h)(x,y) = \int_0^1 h(z_s)\,ds.
  \]
  For every $2\le q<\infty$ and $h\in L^{2nq/(2n+1)}(D)$, we have
  \begin{equation}\label{eq:segment-bound}
    \|\mathcal S(|h|)\|_{L^q(D^2)} \le C_{D,n,q}\|h\|_{L^{2nq/(2n+1)}(D)}.
  \end{equation}

  \noindent\textup{(ii)} Let $E_1,E_2$ be finite-dimensional inner product spaces
  and let $c$ be a bounded measurable function on $D^2\times(0,1)$ with values in
  $\mathcal L(E_1,E_2)$. Then the operator
  {\postdisplaypenalty=10000
    \begin{equation}\label{eq:segment-compact}
      \begin{aligned}
        K_c\colon L^2(D;E_1) & \rightarrow L^2(D^2;E_2), \\
        (K_ch)(x,y)          & = \int_0^1 c(x,y,s)h(z_s)\,ds
      \end{aligned}
    \end{equation}
    is compact.
  }
\end{lemma}

\begin{proof}
  By Fubini's theorem and a change of variables, the segment averages are well
  defined for almost every $(x,y)\in D^2$.

  We first derive a kernel estimate used in both parts. For bounded functions
  $h_1,h_2$, expand the inner product of $K_ch_1$ and $K_ch_2$ as an integral in
  $x,y,s,s'$. Outside the null set $s=s'$, the change of variables
  \[
    (x,y)\longmapsto (z,z') = (z_s,z_{s'})
  \]
  has absolute Jacobian $|s-s'|^n$. If $L=\operatorname{diam}D$, then
  \[
    |z-z'| = |s-s'|\,|x-y| \le L|s-s'|.
  \]
  The product of the two weights has norm at most
  $\|c\|_{L^\infty(D^2\times(0,1))}^2$. Integrating first in $s,s'$ gives a kernel
  $k_c(z,z')$ for the resulting bilinear form. Since the distribution of $|s-s'|$
  on the unit square has density $2(1-v)$ for $0<v<1$, we obtain
  \[
    \|k_c(z,z')\| \le 2\|c\|_{L^\infty(D^2\times(0,1))}^2\int_{|z-z'|/L}^1(1-v)v^{-n}\,dv
      \le C_{D,n}\|c\|_{L^\infty(D^2\times(0,1))}^2|z-z'|^{1-n}.
  \]
  The last kernel is locally integrable.

  To prove \textup{(i)}, we consider the unweighted scalar operator. Extend $h$ by
  zero to $\mathbb R^n$ and set
  \[
    k(z) = \mathbf{1}_{\{|z| \le L\}}|z|^{1-n},\qquad r = \frac{4n}{2n+1},
      \qquad \ell = \frac{2n}{2n-1}.
  \]
  We have $k\in L^\ell(\mathbb R^n)$ because $(n-1)\ell<n$. Since $2/r+1/\ell=2$,
  Hölder's inequality and Young's convolution inequality give, with $r'=r/(r-1)$,
  \[
    \begin{aligned}
      \|\mathcal S(|h|)\|_{L^2(D^2)}^2
      & \le C\int_{\mathbb R^n}|h|\,(k*|h|)\,dz \\
      & \le C\|h\|_{L^r(\mathbb R^n)}\|k*|h|\|_{L^{r'}(\mathbb R^n)}
         \le C\|k\|_{L^\ell(\mathbb R^n)}\|h\|_{L^r(\mathbb R^n)}^2.
    \end{aligned}
  \]
  For $q\ge2$, Jensen's inequality gives
  \[
    \bigl(\mathcal S(|h|)\bigr)^q \le \bigl(\mathcal S(|h|^{q/2})\bigr)^2.
  \]
  Applying the preceding estimate to $|h|^{q/2}$ gives~\eqref{eq:segment-bound},
  since $rq/2=2nq/(2n+1)$. Truncation and monotone convergence remove the
  boundedness assumption. This proves \textup{(i)}.

  We now prove \textup{(ii)}. Since $r<2$ and $D$ has finite volume, the pointwise
  estimate $|K_ch|\le\|c\|_{L^\infty(D^2\times(0,1))}\mathcal S(|h|)$ and
  \textup{(i)} with $q=2$ imply that the operator in~\eqref{eq:segment-compact} is
  bounded.

  By density, $k_c$ is the kernel of $K_c^*K_c$. On $|z-z'|<\delta$, both its row
  and column integrals in norm are bounded by
  \[
    C\int_0^\delta v^{1-n}v^{n-1}\,dv = C\delta.
  \]
  Schur's test bounds the operator norm of this part by $C\delta$. The
  complementary kernel is bounded on $D^2$ and hence defines a Hilbert--Schmidt
  operator. Thus $K_c^*K_c$ is compact. If $h_j\rightharpoonup0$ in $L^2(D;E_1)$,
  then
  {\postdisplaypenalty=10000
    \[
      \|K_ch_j\|_{L^2(D^2)}^2 = (K_c^*K_ch_j,h_j)_{L^2(D)} \rightarrow 0.
    \]
  }
  Thus $K_c$ is compact, which proves \textup{(ii)}.
\end{proof}

We apply Lemma~\ref{lem:segments} to the radial gauges of the approximate solutions
$A_j$. Fix $I=(0,T)$ and a time-independent local frame of $P$. Choose a coordinate
ball $D$ whose closure lies in this chart and write
$\Omega_T=I\times D_x\times D_y$, where $D_x=D_y=D$. On $\overline D$, the
Riemannian and Euclidean norms and volume measures are uniformly equivalent. Let
$\alpha_j$ and $\alpha$ be the local connection forms of $A_j$ and $A$.
Lemma~\ref{lem:moments} gives
\[
  \begin{aligned}
    \sup_j\|\alpha_j\|_{L^\infty(I;L^2(D))}
    & < \infty,\qquad \alpha_j \rightharpoonup \alpha\quad\text{in }L^2(I\times D), \\
    F_j(t)
    & \rightharpoonup F(t)\quad\text{in }L^2(D) \quad\text{for each }t\in[0,T].
  \end{aligned}
\]

Let $U_j(t,x,y)\in G$ denote parallel transport from $y$ to $x$ along the segment
$z_s=y+s(x-y)$. For fixed $x,y$, set $\xi=x-y$ and $u_j(t,s)=U_j(t,z_s,y)$. The
parallel transport equation is
\begin{equation}\label{eq:transport}
  \frac{\partial u_j}{\partial s}(t,s) = -\xi^k\alpha_{j,k}(t,z_s)u_j(t,s),
    \qquad u_j(t,0) = \operatorname{Id}.
\end{equation}
Repeated spatial indices are summed. For each $y$, define
\[
  B_j = U_j^{-1}\alpha_jU_j+U_j^{-1}d_xU_j,\qquad \widetilde F_j = U_j^{-1}F_jU_j
    = d_xB_j+B_j\wedge B_j.
\]

\Needspace{5\baselineskip}
\begin{lemma}\label{lem:transport}
  After passing to a subsequence, there exists a $G$-valued function
  $U\in W^{1,2}(\Omega_T)$ such that
  \begin{equation}\label{eq:strong-connection}
    \begin{aligned}
      U_j & \rightharpoonup U\quad\text{in }W^{1,2}(\Omega_T),\qquad U_j \rightarrow U
             \quad\text{a.e.}, \\
      B_j & \rightarrow B\quad\text{strongly in }L^2(\Omega_T).
    \end{aligned}
  \end{equation}
  The components of the limit $B$ are given by
  \[
    B_i(t,x,y) = \int_0^1 s\,\xi^k W(t,z_s,y)F_{ki}(t,z_s)\,ds,
      \qquad W = \operatorname{Ad}_{U^{-1}}.
  \]
\end{lemma}

\begin{proof}
  Here $d_x$ differentiates only in the variable $x$. Equation~\eqref{eq:transport}
  implies the radial gauge condition $(z-y)^k(B_j)_k(t,z,y)=0$. Differentiate in
  $z^i$ and evaluate at $z_s$ to obtain
  \[
    s\xi^k\frac{\partial (B_j)_k}{\partial z^i} = -(B_j)_i,\qquad s\xi^k[(B_j)_k,(B_j)_i] = 0.
  \]
  Using these two identities in the formula for curvature, we have
  \[
    \begin{aligned}
      s\xi^k(\widetilde F_j)_{ki}(t,z_s,y)
      & = s\xi^k\frac{\partial (B_j)_i}{\partial z^k}(t,z_s,y)+(B_j)_i(t,z_s,y) \\
      & = \frac{d}{ds}\bigl(s(B_j)_i(t,z_s,y)\bigr).
    \end{aligned}
  \]
  Since $B_j$ is smooth, the term at $s=0$ vanishes upon integration. Set
  $W_j(t,x,y)=\operatorname{Ad}_{U_j(t,x,y)^{-1}}$. We obtain
  \begin{equation}\label{eq:radial}
    (B_j)_i(t,x,y) = \int_0^1s\,\xi^k W_j(t,z_s,y)(F_j)_{ki}(t,z_s)\,ds.
  \end{equation}
  In particular, $|B_j(t,x,y)|\le C_D\mathcal S(|F_j(t)|)(x,y)$.

  The gauge transformation formula gives $d_xU_j=U_j B_j-\alpha_j U_j$. Reversing
  the segment gives $U_j(t,x,y)=U_j(t,y,x)^{-1}$, so the same estimate applies to
  derivatives in $y$. To control the time derivative,
  differentiate~\eqref{eq:transport} in the fixed local frame, in which
  $\frac{\partial A_j}{\partial t}$ has coefficients
  $\frac{\partial\alpha_{j,k}}{\partial t}$. The terms containing
  $\alpha_{j,k}\frac{\partial u_j}{\partial t}$ cancel, leaving
  \[
    \frac{\partial}{\partial s}\left(u_j^{-1}\frac{\partial u_j}{\partial t}\right)
      = -u_j^{-1}\xi^k\left(\frac{\partial A_j}{\partial t}\right)_k(t,z_s)u_j,
      \qquad \left(u_j^{-1}\frac{\partial u_j}{\partial t}\right)(t,0) = 0.
  \]
  Integration in $s$, compactness of $G$ and~\eqref{eq:radial} yield
  \begin{equation}\label{eq:transport-time}
    \begin{aligned}
      |d_xU_j|
      & \le C_D\bigl(|\alpha_j(t,x)|+\mathcal S(|F_j(t)|)(x,y)\bigr), \\
      |d_yU_j|
      & \le C_D\bigl(|\alpha_j(t,y)|+\mathcal S(|F_j(t)|)(x,y)\bigr), \\
      \left|\frac{\partial U_j}{\partial t}\right|
      & \le C_D\mathcal S\left(\left|\frac{\partial A_j}{\partial t}(t)\right|\right)(x,y).
    \end{aligned}
  \end{equation}
  For $q=2$ the exponent on the right of~\eqref{eq:segment-bound} is smaller than
  two. Hölder's inequality on $D$ therefore gives
  \[
    \int_I\|\mathcal S(|h(t)|)\|_{L^2(D^2)}^2\,dt \le C_D\int_I\|h(t)\|_{L^2(D)}^2\,dt.
  \]
  We apply this estimate to $F_j$ and $\frac{\partial A_j}{\partial t}$. Since
  $\alpha_j(t,x)$ is independent of $y$, its $L^2(\Omega_T)$ norm is
  $|D|^{1/2}\|\alpha_j\|_{L^2(I\times D)}$. The same bound holds for
  $\alpha_j(t,y)$. By~\eqref{eq:compact-bounds} and~\eqref{eq:transport-time}, the
  maps $U_j$ are uniformly bounded in $W^{1,2}(\Omega_T)$. The Rellich compactness
  theorem gives a subsequence such that
  \[
    \begin{aligned}
      U_j & \rightharpoonup U && \text{in } W^{1,2}(\Omega_T), \\
      U_j & \rightarrow U     && \text{in } L^2(\Omega_T) \text{ and almost everywhere}.
    \end{aligned}
  \]
  Since $G$ is closed, $U$ takes values in $G$ almost everywhere. The uniformly
  bounded maps $W_j$ converge to $W=\operatorname{Ad}_{U^{-1}}$ almost everywhere
  and strongly in $L^2(\Omega_T)$.

  To prove the second convergence, set
  \[
    (\widehat B_j)_i(t,x,y) = \int_0^1s\,\xi^k W(t,z_s,y)(F_j)_{ki}(t,z_s)\,ds.
  \]
  The change of variables $(x,y)\mapsto(z_s,y)$ for $s>0$ shows that these
  definitions are independent of the measurable representatives of $W,F$ and $F_j$.
  We write
  \[
    B_j-B = (B_j-\widehat B_j)+(\widehat B_j-B).
  \]
  Fix $0<\delta<1/2$. On $0<s<\delta$, keep $x$ fixed and change variables from $y$
  to $z_s$. The Jacobian is $(1-s)^n\ge 2^{-n}$. Since the weights are bounded,
  this part of the $L^1(\Omega_T)$ error in $B_j-\widehat B_j$ is at most
  \[
    C_D\int_0^\delta s\,ds\int_I\!\int_D|F_j(t,z)|\,dz\,dt \le C_{D,T}\delta^2.
  \]
  On $\delta\le s\le1$, keep $y$ fixed and change variables from $x$ to $z_s$. The
  Jacobian is $s^n\ge\delta^n$. Enlarging the integration domain to $D_z\times D_y$
  and applying Cauchy--Schwarz bounds this part by
  \[
    C_D\delta^{-n}|D|^{1/2} \|W_j-W\|_{L^2(\Omega_T)}\|F_j\|_{L^2(I\times D)}.
  \]
  This tends to zero for each fixed $\delta$. Taking the upper limit as
  $j\rightarrow\infty$ and then letting $\delta\rightarrow0$ gives
  $B_j-\widehat B_j\rightarrow 0$ in $L^1(\Omega_T)$.

  For almost every $t$, the weight $s\,\xi^kW(t,z_s,y)$ is bounded and independent
  of $j$. Part~\textup{(ii)} of Lemma~\ref{lem:segments} and the weak convergence
  of $F_j(t)$ in $L^2(D)$ imply
  \[
    \|\widehat B_j(t)-B(t)\|_{L^2(D^2)} \rightarrow 0.
  \]
  By~\eqref{eq:segment-bound}, this norm is bounded by
  $C_D(\|F_j(t)\|_{L^2(D)}+\|F(t)\|_{L^2(D)})$, uniformly bounded
  by~\eqref{eq:compact-bounds}. Dominated convergence gives
  $\widehat B_j\rightarrow B$ in $L^2(\Omega_T)$. Combining the two estimates
  proves convergence of $B_j$ to $B$ in $L^1(\Omega_T)$.

  For $q_*=2+1/n$ the exponent on the right of~\eqref{eq:segment-bound} equals two.
  Consequently
  \[
    \|B_j\|_{L^{q_*}(\Omega_T)}+\|B\|_{L^{q_*}(\Omega_T)} \le C_{D,T,K}.
  \]
  Set $\gamma=(q_*-2)/(2(q_*-1))>0$. Interpolating between $L^1$ and $L^{q_*}$
  gives
  {\postdisplaypenalty=10000
    \[
      \|B_j-B\|_{L^2(\Omega_T)} \le \|B_j-B\|_{L^1(\Omega_T)}^\gamma \|B_j
        -B\|_{L^{q_*}(\Omega_T)}^{1-\gamma} \rightarrow 0.
    \]
  }
  This proves~\eqref{eq:strong-connection}.
\end{proof}

\papersubsection{weak-equations}{Identification of the limit and the energy inequality}
In the weak equations we use $d\mu=dt\,dV_g(x)\,dy$ on $\Omega_T$. Since $d\mu$ is
uniformly comparable to Lebesgue measure, the convergences in
Lemma~\ref{lem:transport} still hold. We regard differential forms on $I\times D_x$
as forms on $\Omega_T$ independent of $y$. For any such forms $Z_j$ and $Z$, set
\[
  \widetilde Z_j = U_j^{-1}Z_jU_j,\qquad \widetilde Z = U^{-1}ZU.
\]
Write $D_{x,B}=d_x+[B\wedge\cdot]$. In the following equations, the spatial
operators act in the $x$ variable only.

\Needspace{5\baselineskip}
\begin{lemma}\label{lem:weak-radial}
  In the sense of distributions on $\Omega_T$, we have
  \[
    d_xB+B\wedge B = \widetilde F,\qquad U^{-1}\frac{\partial A}{\partial t}U
      +D_{x,B}^*\widetilde F = 0,\qquad D_{x,B}\widetilde F = 0.
  \]
\end{lemma}

\begin{proof}
  We first estimate the term $\widetilde R_j$ in the equation for
  $U_j^{-1}\frac{\partial A_j}{\partial t}U_j$.

  Choose $q_0$ and $\theta$ by
  \[
    q_0 = \frac{2np}{2n+1},\qquad \frac1{q_0} = \frac{1-\theta}{2}+\frac{\theta}{p}.
  \]
  Since $n\ge4$ and $p>\frac{n}{2}$ is an even integer, we have $p>2+\frac1n$ and
  hence $2<q_0<p$. Moreover,
  \[
    (1-\theta)\left(\frac12-\frac1p\right) = \frac1{2np}, \qquad 1-\theta = \frac1{n(p-2)}.
  \]
  By~\eqref{eq:segment-bound} with $q=p$, interpolation
  and~\eqref{eq:compact-bounds} yields
  \[
    \begin{aligned}
      \|B_j(t)\|_{L^p(D^2)}
      & \le C_D\|F_j(t)\|_{L^{q_0}(D)} \\
      & \le C_D\|F_j(t)\|_{L^2(D)}^{1-\theta} \|F_j(t)\|_{L^p(D)}^\theta
         \le C\varepsilon_j^{-\theta/p}.
    \end{aligned}
  \]
  By gauge invariance, ~\eqref{eq:error-term} gives
  $\|\widetilde R_j\|_{L^{p'}(\Omega_T)}\le C\varepsilon_j^{1/p}$, and Hölder's
  inequality yields
  \begin{equation}\label{eq:vanish}
    \int_{\Omega_T}|\widetilde R_j|\,|B_j|\,d\mu \le C\varepsilon_j^{(1-\theta)/p}
      = C\varepsilon_j^{1/[np(p-2)]} \rightarrow 0.
  \end{equation}
  The term containing $d_x\psi$ for any fixed smooth compactly supported test
  $\psi$ is bounded by $C\varepsilon_j^{1/p}\|d_x\psi\|_{L^p(\Omega_T)}$.

  If $Z_j\rightharpoonup Z$ in $L^2(I\times D)$, the same convergence holds for the
  extensions to $\Omega_T$. Indeed, integrating a test function in $y$ gives an
  $L^2(I\times D)$ test by the Cauchy--Schwarz inequality. We also have
  \begin{equation}\label{eq:weak-conjugation}
    \widetilde Z_j \rightharpoonup \widetilde Z\quad \text{in }L^2(\Omega_T).
  \end{equation}
  Indeed, by the invariance of the inner product, for any fixed test form
  $\varphi\in L^2(\Omega_T)$,
  \[
    (\widetilde Z_j,\varphi)_{L^2(\Omega_T)} = (Z_j,U_j\varphi U_j^{-1})_{L^2(\Omega_T)}.
  \]
  The resulting tests converge strongly in $L^2$ by dominated convergence, since
  $U_j\rightarrow U$ almost everywhere and $G$ is compact. The same argument works
  for multiplication on either side by $U_j$ or $U_j^{-1}$.

  Equation~\eqref{eq:strong-connection} gives convergence of $d_xB_j$ to $d_xB$ in
  distributions. Furthermore,
  \[
    \|B_j\wedge B_j-B\wedge B\|_{L^1(\Omega_T)}
      \le C\bigl(\|B_j\|_{L^2(\Omega_T)}+\|B\|_{L^2(\Omega_T)}\bigr) \|B_j
      -B\|_{L^2(\Omega_T)} \rightarrow 0.
  \]
  By~\eqref{eq:weak-conjugation} applied to $F_j$, the identity for
  $\widetilde F_j$ passes to the limit and gives
  \[
    d_xB+B\wedge B = \widetilde F.
  \]
  In particular, $d_xB\in L^1(\Omega_T)$.

  The radial gauges depend on time. Differentiation of the gauge transformation
  formula gives
  \[
    \frac{\partial B_j}{\partial t} = U_j^{-1}\frac{\partial A_j}{\partial t}U_j
      +D_{x,B_j}\left(U_j^{-1}\frac{\partial U_j}{\partial t}\right).
  \]
  For each fixed $t$ and $y$, conjugating~\eqref{eq:smooth-seq} by $U_j(t,\cdot,y)$
  gives
  \[
    U_j^{-1}\frac{\partial A_j}{\partial t}U_j = -D_{x,B_j}^*(\widetilde F_j+\widetilde R_j).
  \]
  Multiply by a smooth spatial one-form $\psi$ compactly supported in $\Omega_T$
  and integrate by parts in $x$. Integration in $t$ and $y$ gives
  \[
    \int_{\Omega_T} \left(\left\langle U_j^{-1}\frac{\partial A_j}{\partial t}U_j,
      \psi\right\rangle+ \langle\widetilde F_j+\widetilde R_j,d_x\psi
      +[B_j\wedge\psi]\rangle\right)\,d\mu = 0.
  \]
  Since $\psi$ is bounded, \eqref{eq:strong-connection} implies
  $D_{x,B_j}\psi\rightarrow D_{x,B}\psi$ strongly in $L^2(\Omega_T)$. We
  apply~\eqref{eq:weak-conjugation} to $\frac{\partial A_j}{\partial t}$ and $F_j$.
  Passing to the limit using~\eqref{eq:error-term} and~\eqref{eq:vanish}, we obtain
  \begin{equation}\label{eq:radial-weak-1}
    \int_{\Omega_T} \left(\left\langle U^{-1}\frac{\partial A}{\partial t}U,\psi\right\rangle
      + \langle\widetilde F,D_{x,B}\psi\rangle\right)\,d\mu = 0.
  \end{equation}
  For every smooth spatial three-form $\eta$ compactly supported in $\Omega_T$,
  \[
    \int_{\Omega_T}\langle\widetilde F_j,D_{x,B_j}^*\eta\rangle\,d\mu = 0.
  \]
  The pointwise bound $|(D_{x,B_j}^*-D_{x,B}^*)\eta|\le C|B_j-B||\eta|$
  and~\eqref{eq:strong-connection} imply strong convergence of the tests in $L^2$.
  Equation~\eqref{eq:weak-conjugation} now gives
  \begin{equation}\label{eq:radial-weak-2}
    \int_{\Omega_T}\langle\widetilde F,D_{x,B}^*\eta\rangle\,d\mu = 0.
    \qedhere
  \end{equation}
\end{proof}

\Needspace{5\baselineskip}
\begin{lemma}\label{lem:weak-back}
  The two-form $F(t)$ in Lemma~\ref{lem:moments} is the distributional curvature of
  $A(t)$ for every $t\ge0$. In the original temporal gauge, the weak
  equation~\eqref{eq:weak-form} and the Bianchi identity holds.
\end{lemma}

\begin{proof}
  Both $U$ and $U^{-1}$ belong to $W^{1,2}(\Omega_T)\cap L^\infty(\Omega_T)$. In
  the relation $d_xU_j=U_jB_j-\alpha_jU_j$, the first product converges strongly in
  $L^2$ by~\eqref{eq:strong-connection} and dominated convergence. The second
  converges weakly by the argument for~\eqref{eq:weak-conjugation}. Hence
  \begin{equation}\label{eq:back-gauge}
    d_xU = UB-\alpha U,\qquad \alpha = UBU^{-1}-(d_xU)U^{-1}.
  \end{equation}
  We justify the curvature transformation at this regularity. Let
  \[
    \beta = UBU^{-1},\qquad \omega = (d_xU)U^{-1},
  \]
  so that $\alpha=\beta-\omega$ and $\beta,\omega\in L^2(\Omega_T)$. The product
  rule applied to $U^{-1}U=\operatorname{Id}$ gives
  $d_x(U^{-1})=-U^{-1}(d_xU)U^{-1}$. We claim that
  \begin{equation}\label{eq:transformed-1}
    \begin{aligned}
      d_x\beta  & = \omega\wedge\beta+U(d_xB)U^{-1}+\beta\wedge\omega, \\
      d_x\omega & = \omega\wedge\omega.
    \end{aligned}
  \end{equation}
  By local mollification, we obtain uniformly bounded smooth matrices $P_\nu$ and
  $Q_\nu$ converging to $U$ and $U^{-1}$, respectively, in $W^{1,2}_{\mathrm{loc}}$
  and almost everywhere along a subsequence. By the distributional product rule,
  \[
    d_x(P_\nu BQ_\nu) = (d_xP_\nu)\wedge BQ_\nu+P_\nu(d_xB)Q_\nu -P_\nu B\wedge d_xQ_\nu.
  \]
  The middle term converges in $L^1$ by dominated convergence, since $d_xB\in L^1$.
  Each of the other two terms is a product of strongly convergent $L^2$ factors.
  Passing to the limit and using the derivative of $U^{-1}$ proves the first
  identity in~\eqref{eq:transformed-1}. Similarly,
  \[
    d_x((d_xP_\nu)Q_\nu) = -(d_xP_\nu)\wedge d_xQ_\nu \rightarrow
      -(d_xU)\wedge d_x(U^{-1}) = \omega\wedge\omega
  \]
  in $L^1$, which proves the second identity. Substitution into the curvature of
  $\alpha$ now gives
  \begin{equation}\label{eq:transformed-2}
    \begin{aligned}
      d_x\alpha+\alpha\wedge\alpha
      & = d_x\beta-d_x\omega+\beta\wedge\beta -\beta\wedge\omega-\omega\wedge\beta
         +\omega\wedge\omega \\
      & = U(d_xB+B\wedge B)U^{-1} = U\widetilde F U^{-1} = F.
    \end{aligned}
  \end{equation}
  Both sides of~\eqref{eq:transformed-2} are independent of $y$. Integrating in $y$
  against $\eta\in C_c^\infty(D)$ with $\int_D\eta(y)\,dy=1$ yields the curvature
  identity on $I\times D$.

  Equations~\eqref{eq:radial-weak-1} and~\eqref{eq:radial-weak-2} extend to
  bounded, compactly supported $W^{1,2}$ test forms. Componentwise mollification
  gives uniformly bounded smooth approximations converging in $W^{1,2}$ and almost
  everywhere along a subsequence. Since the metric is smooth, the derivative terms
  converge in $L^2$, while the terms involving $B$ pass to the limit by dominated
  convergence, as $|\widetilde F||B|\in L^1$.

  Choose $\chi\in C_c^\infty(D)$ with $\int_D\chi(y)\,dy=1$. For a smooth spatial
  one-form $\varphi$ compactly supported in $I\times D$, set
  \[
    \psi(t,x,y) = \chi(y)U(t,x,y)^{-1}\varphi(t,x)U(t,x,y).
  \]
  By~\eqref{eq:back-gauge} and the product rule,
  \[
    \frac{\partial}{\partial x^i}(U^{-1}\varphi_k U)+[B_i,U^{-1}\varphi_kU]
      = U^{-1}\left(\frac{\partial\varphi_k}{\partial x^i}+[\alpha_i,\varphi_k]\right)U.
  \]
  Antisymmetrizing in $i,k$ gives $D_{x,B}\psi=\chi U^{-1}(D_\alpha\varphi)U$.
  Substituting into~\eqref{eq:radial-weak-1}, using invariance of the inner product
  and integrating in $y$ yields
  \[
    \int_I\!\int_D\left(\left\langle \frac{\partial A}{\partial t},\varphi\right\rangle
      + \langle F,D_\alpha\varphi\rangle\right)\,dV_g\,dt = 0.
  \]
  For any smooth compactly supported spatial three-form $\eta$, the same
  calculation gives
  \[
    D_{x,B}^*(\chi U^{-1}\eta U) = \chi U^{-1}(D_\alpha^*\eta)U,
  \]
  since the Christoffel symbols and metric coefficients commute with conjugation by
  $U$. Substituting into~\eqref{eq:radial-weak-2} and integrating in $y$, we obtain
  \[
    \int_I\int_D\langle F,D_\alpha^*\eta\rangle\,dV_g\,dt = 0,
  \]
  which proves the local Bianchi identity. Choose finitely many such charts
  covering $M$ and take a diagonal subsequence over the charts and positive
  integers $T$. The forms in the original frames are restrictions of the global
  limits $A,\frac{\partial A}{\partial t},F$ of Lemma~\ref{lem:moments}.
  Thus~\eqref{eq:transformed-2} implies, with $a_*(t)=A(t)-A_*$,
  \[
    F = F_{A_*}+D_{A_*}a_*+a_*\wedge a_* \quad\text{in distributions on }M\times(0,\infty).
  \]
  To obtain the global evolution equation, take a subordinate smooth partition of
  unity $\{\chi_\ell\}$ and apply the local equations to $\chi_\ell\varphi$. The
  derivatives of the cutoffs cancel because
  \[
    \sum_\ell D_A(\chi_\ell\varphi) = \left(\sum_\ell\chi_\ell\right)D_A\varphi
      +d\left(\sum_\ell\chi_\ell\right)\wedge\varphi = D_A\varphi.
  \]
  Summing the local identities proves~\eqref{eq:weak-form} with $F$ in place of
  $F_A$. The same argument with $D_A^*$ proves the global Bianchi identity.

  For a smooth adjoint-valued two-form $h$ on $M$ consider
  \[
    \begin{aligned}
      f_h(t) = {} & (F_{A_*}-F(t),h)_{L^2} +(a_*(t),D_{A_*}^*h)_{L^2} \\
                  & +\int_M\langle a_*(t)\wedge a_*(t),h\rangle\,dV_g.
    \end{aligned}
  \]
  The first term is continuous by weak continuity of $F$. The second is continuous
  because $a_*$ is strongly continuous in $L^2(M)$. For the last term we use
  \[
    \begin{aligned}
      & \|a_*(t)\wedge a_*(t)-a_*(s)\wedge a_*(s)\|_{L^1(M)} \\
      & \qquad \le C\bigl(\|a_*(t)\|_{L^2(M)}+\|a_*(s)\|_{L^2(M)}\bigr)\|a_*(t)
         -a_*(s)\|_{L^2(M)}.
    \end{aligned}
  \]
  Thus $f_h$ is continuous on $[0,T]$. By the distributional identity just proved,
  it vanishes in distributions on $(0,T)$, so $f_h(t)=0$ for every $t\in[0,T]$.
  Since $h$ and $T$ are arbitrary, we conclude that
  \[
    F(t) = F_{A(t)}\qquad\text{for every }t \ge 0.
    \qedhere
  \]
\end{proof}

\Needspace{5\baselineskip}
\begin{lemma}\label{lem:envelope}
  There is a further subsequence such that
  $\mathrm{YM}_{\varepsilon_j}(A_j(t))\rightarrow E(t)$ for every $t\ge0$, where
  $E$ satisfies~\eqref{eq:envelope}. Both $A(t)$ and $F_{A(t)}$ converge strongly
  in $L^2(M)$ to their initial values as $t\rightarrow0$.
\end{lemma}

\begin{proof}
  The functions $t\mapsto\mathrm{YM}_{\varepsilon_j}(A_j(t))$ are nonnegative,
  uniformly bounded and nonincreasing. We give the subsequence argument explicitly,
  since convergence at the points of discontinuity of $E$ is also needed in
  Section~\ref{sec:stability}.

  By a diagonal argument, we extract a subsequence such that
  $\mathrm{YM}_{\varepsilon_j}(A_j(t))$ converges at every nonnegative rational
  time. By monotonicity, convergence holds at all but countably many times.
  Extracting a further diagonal subsequence at these exceptional times, we obtain
  \[
    \mathrm{YM}_{\varepsilon_j}(A_j(t)) \rightarrow E(t)\quad\text{for every }t \ge 0,
      \qquad E(0) = \mathrm{YM}(A_0).
  \]
  The limit $E$ is nonnegative and nonincreasing. Weak lower semicontinuity of the
  norm at time $t$ and on the interval $(s,t)$ gives, for every $0\le s\le t$,
  \[
    \begin{aligned}
      \mathrm{YM}(A(t))
      & \le \liminf_{j \rightarrow \infty}\tfrac12\|F_j(t)\|_{L^2(M)}^2 \le E(t), \\
      E(t)+\int_s^t\left\|\frac{\partial A}{\partial\tau}(\tau)\right\|_{L^2(M)}^2\,d\tau
      & \le \liminf_{j \rightarrow \infty} \left(\mathrm{YM}_{\varepsilon_j}(A_j(t))
         +\int_s^t\left\|\frac{\partial A_j}{\partial\tau}(\tau)\right\|_{L^2(M)}^2\,
         d\tau\right) \\
      & = \lim_{j \rightarrow \infty}\mathrm{YM}_{\varepsilon_j}(A_j(s)) = E(s).
    \end{aligned}
  \]
  This proves~\eqref{eq:envelope}. Taking $s=0$ yields~\eqref{eq:weak-energy}, and
  letting $t\rightarrow\infty$, we obtain
  \[
    \int_0^\infty \left\|\frac{\partial A}{\partial t}\right\|_{L^2(M)}^2\,dt
      \le \mathrm{YM}(A_0).
  \]
  For a positive starting time $s$, the argument provides the upper bound $E(s)$.

  Cauchy--Schwarz implies that
  \[
    \|A(t)-A_0\|_{L^2(M)} \le \sqrt{t\,\mathrm{YM}(A_0)}.
  \]
  Weak continuity of the curvature at zero and~\eqref{eq:weak-energy} give
  \[
    \|F_{A_0}\|_{L^2(M)} \le \liminf_{t \rightarrow 0}\|F_{A(t)}\|_{L^2(M)}
      \le \limsup_{t \rightarrow 0}\|F_{A(t)}\|_{L^2(M)} \le \|F_{A_0}\|_{L^2(M)}.
  \]
  Weak convergence and convergence of the norms imply strong convergence in
  $L^2(M)$, completing the proof.
\end{proof}

\papersubsection{stability}{Existence and stability for finite-energy initial data}
Finally, we prove Proposition~\ref{prop:compact} and Theorem~\ref{thm:weak}.
\begin{proof}[Proof of Proposition~\ref{prop:compact}]
  Lemmas~\ref{lem:moments}--\ref{lem:envelope} give us the required subsequence,
  the weak equations, the initial conditions and the energy inequalities. It
  remains to prove the stability assertion.

  Let $A_{0,k}$ be a sequence of smooth connections
  satisfying~\eqref{eq:initial-pair}. For each $k$, let $(A^{(k)},E_k)$ be a pair
  obtained by regularization with fixed initial connection $A_{0,k}$. By
  definition, there exist smooth flows $C_{k,j}$ with initial value $A_{0,k}$ and
  parameters $\varepsilon_{k,j}\rightarrow0$ as $j\rightarrow\infty$ such that
  \[
    \begin{aligned}
      \frac{\partial C_{k,j}}{\partial t}
      & \rightharpoonup \frac{\partial A^{(k)}}{\partial t}
        && \text{in }L^2(0,\infty;L^2(M)), \\
      (F_{C_{k,j}(t)},h)_{L^2}
      & \rightarrow (F_{A^{(k)}(t)},h)_{L^2}
        && \text{uniformly on }[0,T], \\
      \mathrm{YM}_{\varepsilon_{k,j}}(C_{k,j}(t))
      & \rightarrow E_k(t)
        && \text{for every }t \ge 0.
    \end{aligned}
  \]
  The second convergence holds for every finite $T>0$ and every fixed $L^2$
  two-form $h$.

  By~\eqref{eq:initial-pair}, the initial energies $E_k(0)=\mathrm{YM}(A_{0,k})$
  are uniformly bounded. Applying the selection argument in the proof of
  Lemma~\ref{lem:envelope} and passing to a subsequence, we have
  \[
    E_k(t) \rightarrow E(t) \qquad\text{for every }t \ge 0.
  \]
  Let $\{s_i\}_{i\ge1}$ enumerate the nonnegative rational numbers and all points
  of discontinuity of $E$. Choose countable dense families of smooth one-forms
  $\{\xi_i\}_{i\ge1}$ with compact time support in $L^2(0,\infty;L^2(M))$ and
  smooth two-forms $\{h_i\}_{i\ge1}$ in $L^2(M)$.

  For each $k$, choose $j(k)$ sufficiently large such that, setting
  $C_k=C_{k,j(k)}$ and $\varepsilon_k=\varepsilon_{k,j(k)}$, we have for every
  $1\le i\le k$,
  \begin{equation}\label{eq:diag}
    \begin{aligned}
      \varepsilon_k \left(1+\|F_{A_{0,k}}\|_{L^p(M)}^p\right)
      & \le k^{-1}, \\
      \left|\int_0^\infty \left(\frac{\partial C_k}{\partial t}
        -\frac{\partial A^{(k)}}{\partial t},\xi_i\right)_{L^2} \,dt\right|
      & \le k^{-1}, \\
      \sup_{0 \le t \le k} \left|(F_{C_k(t)}-F_{A^{(k)}(t)},h_i)_{L^2}\right|
      & \le k^{-1}, \\
      \left|\mathrm{YM}_{\varepsilon_k}(C_k(s_i))-E_k(s_i)\right|
      & \le k^{-1}.
    \end{aligned}
  \end{equation}
  Such a $j(k)$ exists by the preceding convergence results, since for each fixed
  $k$ only finitely many inequalities need to be satisfied simultaneously.

  The first inequality in~\eqref{eq:diag} allows us to apply the compactness
  assertion proved above to $C_k$. Thus, after passing to a subsequence, there
  exists a global weak solution $A$ such that
  \[
    \frac{\partial C_k}{\partial t} \rightharpoonup \frac{\partial A}{\partial t}
      \quad\text{in }L^2(0,\infty;L^2(M)).
  \]
  By~\eqref{eq:weak-energy}, \eqref{eq:compact-bounds} and~\eqref{eq:initial-pair},
  both sequences of time derivatives are uniformly bounded in
  $L^2(0,\infty;L^2(M))$. For every $\xi\in L^2(0,\infty;L^2(M))$ and $k\ge i$,
  \[
    \left|\int_0^\infty \left(\frac{\partial C_k}{\partial t}
      -\frac{\partial A^{(k)}}{\partial t},\xi\right)_{L^2} \,dt\right| \le k^{-1}
      +C\|\xi-\xi_i\|_{L^2(0,\infty;L^2(M))}.
  \]
  Letting $k\rightarrow\infty$ and using density, we obtain
  \[
    \frac{\partial A^{(k)}}{\partial t} \rightharpoonup \frac{\partial A}{\partial t}
      \quad\text{in }L^2(0,\infty;L^2(M)).
  \]
  Integrating in time as in Lemma~\ref{lem:moments} gives
  \[
    A^{(k)}-A_{0,k} \rightharpoonup A-A_0 \quad\text{in }W^{1,2}(0,T;L^2(M)).
  \]
  Similarly, for $k\ge\max\{i,T\}$, \eqref{eq:diag} and the uniform curvature
  bounds give
  \[
    \sup_{0 \le t \le T} \left|(F_{C_k(t)}-F_{A^{(k)}(t)},h)_{L^2}\right| \le k^{-1}
      +C\|h-h_i\|_{L^2(M)}.
  \]
  By density, we obtain
  \[
    \lim_{k \rightarrow \infty}\sup_{0 \le t \le T} \left|(F_{A^{(k)}(t)}
      -F_{A(t)},h)_{L^2}\right| = 0.
  \]

  Finally, by~\eqref{eq:diag},
  \[
    \mathrm{YM}_{\varepsilon_k}(C_k(s_i)) \rightarrow E(s_i) \qquad\text{for every }i \ge 1.
  \]
  At all other times $t>0$, the energy identity and continuity of $E$ yield
  \[
    \mathrm{YM}_{\varepsilon_k}(C_k(t)) \rightarrow E(t) \qquad\text{for every }t \ge 0.
  \]
  Hence the energy envelope of $C_k$ coincides with the pointwise limit of $E_k$,
  proving the stability assertion.
\end{proof}

\Needspace{15\baselineskip}
\begin{proof}[Proof of Theorem~\ref{thm:weak}]
  By Lemma~\ref{lem:smooth-initial}, there exists a sequence of smooth connections
  $A_{0,j}$ satisfying~\eqref{eq:initial-pair}. Set
  \[
    \varepsilon_j = \frac{1}{j\left(1+\|F_{A_{0,j}}\|_{L^p(M)}^p\right)}.
  \]
  Then
  \[
    \varepsilon_j \rightarrow 0,\qquad \varepsilon_j\|F_{A_{0,j}}\|_{L^p(M)}^p
      \le j^{-1} \rightarrow 0.
  \]
  By Theorem~\ref{thm:global}, the corresponding approximate Yang--Mills flows
  exist smoothly for all time. Proposition~\ref{prop:compact} therefore gives a
  global weak solution of~\eqref{eq:ym-flow} with initial value $A_0$.

  If $A_0$ is smooth, we may take $A_{0,j}=A_0$ and any sequence
  $\varepsilon_j\rightarrow0$ with $\varepsilon_j>0$. By
  Theorem~\ref{thm:comparison}, $A_j$ converges smoothly to the Yang--Mills flow on
  every compact subinterval of $[0,T_*)$. In particular,
  \[
    E(t) = \mathrm{YM}(A(t)),\qquad 0 \le t < T_*.
    \qedhere
  \]
\end{proof}
\medskip
\noindent{\bf AI Disclosure:}{  The problem formulation and motivation, the literature search,
the formulation of the key results, and the proof strategy were
undertaken without input from AI.  GPT-6.3 Astra was subsequently used
 to assist with proof verification,
suggest improvements to the arguments}.
\Needspace{12\baselineskip}
\phantomsection

\end{document}